\documentclass[11pt,a4paper]{amsart}
\usepackage[margin=1.13in,headheight=15pt]{geometry}
\usepackage{amsmath,amssymb,mathtools,booktabs,array,mathrsfs,microtype}
\usepackage[T1]{fontenc}
\usepackage{lmodern}
\usepackage{xcolor}
\usepackage[colorlinks=true,linkcolor=blue!55!black,citecolor=black,urlcolor=blue!55!black]{hyperref}
\newtheorem{theorem}{Theorem}[section]
\newtheorem{proposition}[theorem]{Proposition}
\newtheorem{squareprop}{Proposition}

\newtheorem{lemma}[theorem]{Lemma}
\newtheorem{corollary}[theorem]{Corollary}
\theoremstyle{definition}

\newtheorem{question}[theorem]{Question}
\theoremstyle{remark}
\newtheorem{remark}[theorem]{Remark}
\newcommand{\Z}{\mathbb Z}
\newcommand{\Q}{\mathbb Q}
\newcommand{\F}{\mathbb F}
\newcommand{\Kbar}{\overline K}
\newcommand{\Rd}{\mathscr R_{\mathrm d}}

\newcommand{\Jd}{J_{\mathrm d}}
\newcommand{\Jg}{J_{\mathrm g}}
\newcommand{\Fd}{F_{\mathrm d}}
\newcommand{\Fg}{F_{\mathrm g}}
\newcommand{\im}{\operatorname{im}}
\newcommand{\End}{\operatorname{End}}
\newcommand{\Hom}{\operatorname{Hom}}
\newcommand{\Sha}{\operatorname{Sha}}
\newcommand{\Gal}{\operatorname{Gal}}
\newcommand{\Ext}{\operatorname{Ext}}

\newcommand{\SL}{\operatorname{SL}}
\newcommand{\PSL}{\operatorname{PSL}}
\newcommand{\PGL}{\operatorname{PGL}}
\newcommand{\rank}{\operatorname{rank}}
\newcommand{\D}{\mathcal D_\delta}
\newcommand{\Feleven}{\F_{11}}
\newcommand{\Zeleven}{\Z_{11}}
\newcommand{\eps}{\varepsilon}
\newcommand{\ch}{\overline\chi_{11}}

\newcommand{\C}{\mathbb C}
\newcommand{\cR}{\mathscr R}
\newcommand{\cS}{\mathscr S}
\newcommand{\m}{\mathfrak m}
\newcommand{\cyc}[1]{\Q(\zeta_{#1})^+}
\newcommand{\Qp}{\Q_p}
\newcommand{\coeff}{\operatorname{coeff}}
\newcommand{\R}{\mathbb R}
\newcommand{\PP}{\mathbb P}
\newcommand{\La}{\Lambda}
\newcommand{\Jac}{\operatorname{Jac}}
\newcommand{\AJ}{\operatorname{AJ}}
\newcommand{\Res}{\operatorname{Res}}
\newcommand{\ord}{\operatorname{ord}}
\newcommand{\Ann}{\operatorname{Ann}}
\newcommand{\supp}{\operatorname{supp}}
\newcommand{\Tr}{\operatorname{Tr}}
\newcommand{\Nm}{\operatorname{Nm}}

\newcommand{\GL}{\operatorname{GL}}
\theoremstyle{definition}
\newtheorem{example}[theorem]{Example}
\theoremstyle{remark}
\numberwithin{equation}{section}

\title[Eisenstein congruences and period support]{Eisenstein Congruences and Period Support on Triangular Modular Curves}
\author{Devendra Tiwari}
\address{Statistics and Mathematics Department, Indian Statistical Institute, Bangalore 560059, India}
\email{devendra9.dev@gmail.com}
\date{December 22, 2026}
\hypersetup{pdftitle={Eisenstein Congruences and Period Support on Triangular Modular Curves},pdfauthor={Devendra Tiwari},pdfsubject={Cuspidal torsion, integral correspondences and Jacobian quotients}}
\begin{document}
\raggedbottom
\setlength{\emergencystretch}{2em}
\setlength{\parindent}{15pt}
\setlength{\parskip}{1pt}
\begin{abstract}
We study cuspidal classes in split Cartan-normalizer towers at $p\ge5$ with unramified coefficients,
full geometric projective special linear image and two primitive parabolics
among three branch values. Under the compact occurrence and detection
hypotheses, the normalized stabilizer of the sum of the pullback and incidence images gives
an exact congruence modulo $Q^2$ between boundary and quotient actions,
where $Q$ is the residue cardinality. In residue degree one, at level $p^2$,
the relative extension splits modulo $p$ over the full determinant-invariant
order but fails to split modulo $p^2$. Still in residue degree one, at level $p^3$ with third inertia of order prime to $p$, we compute the
saturation defect and the intersections of the augmentation kernels with
the marked cusp subgroup. At level $121$ for the minus marking
$(11,\alpha-3)$, where $\alpha=(\sqrt5-1)/2$, we determine the geometric types of the two augmentation kernels and distinguish three
rational classes of order eleven.

For a specified central decomposition, all geometric $p$-primary period
classes have least support exactly when the projectors are $p$-integral.
We give a simultaneous lift criterion for individual classes. At nonsplit
level eleven each proper nonempty sum of the anti-invariant factors meets
its complement in nonzero eleven-primary torsion, yet one integral lift selects a six-dimensional
quotient retaining the cusp of order eleven. It realizes the least
central support modulo integral homology. A split
refinement gives an example without least support. Using conjugate Pryms
we prove formal immersion at the marked point over $T=1/2$ modulo the
place above $3$ and isolate it in its residue disc among points with
torsion image. The rank of the six-dimensional quotient over $\mathbf Q(\sqrt5)$
and constrained rational division of the complete-fibre class at level $121$ remain open.
\end{abstract}
\maketitle

\section{Introduction and principal results}\label{c:intro}

\subsection{Triangular modular curves and arithmetic lifting problems}
Classical modular curves relate conditions on the torsion of elliptic curves to rational points on fixed algebraic curves. There is a related construction for families of abelian varieties with real multiplication: at a suitable coefficient prime, the rank-two projective torsion representation defines covers of the parameter line. A restriction on its image, such as the existence of an invariant line or an invariant unordered pair of complementary lines, becomes a lifting problem for the parameter. This is one of the motivations for the use of triangular modular curves in Darmon's programme for generalized Fermat equations \cite{Darmon}. For the wider context of the modular method, see the lectures in \cite{BennettEtAl26}. The resulting curves can also be studied independently of the Diophantine equations from which they arise.

Let $\Delta(a,b,c)$ denote the orientation-preserving hyperbolic triangle group, where $1/a+1/b+1/c<1$ and $1/\infty=0$. In the construction of Clark and Voight \cite{CV}, reduction of an associated quaternionic order at an admissible split place supplies a finite projective image of the triangle group. The inverse image of a subgroup of this finite group defines a congruence subgroup. Its compactified quotient of the upper half-plane is a triangular modular curve, with a map to the compact triangle quotient, a projective line with three marked values. The construction does not require the real triangle group to be arithmetic; modular embeddings give another perspective on such groups \cite{CW}. For Hecke triangle groups, the permutations of the sheets can be read from the cyclic orders of the edges at the vertices of a dessin \cite{HeckeDessins}. We use line stabilizers and the stabilizers of split and nonsplit Cartan configurations. The level, the coefficient place and the branch labels are part of the specification of the cover.

For the arithmetic interpretation, one must identify the cover with the actual torsion representation of the family. In the minus family of Tautz, Top and Verberkmoes, the quadratic change of parameter $s=4T(1-T)$ relates the torsion covers to those of the Hecke triangle group $\Delta(2,5,\infty)$ \cite{TiwariRM}. The cusp $s=0$ has two preimages, $T=0,1$. It is the difference of the reduced fibres over these two values that we study, with the markings of \cite[\S\S4.6--4.8, 12]{TMC}. By contrast, the hypergeometric families in \cite{DGms} have only one parabolic value and hence do not directly give such a pair of fibres. At a smooth parameter rational over the ground field, a Galois-stable line, or a Galois-stable unordered pair in the split case, gives a rational point of the corresponding arithmetic cover. At a branch value, rationality must instead be checked on the inertia orbits in the compact normalization. Neither the geometric projective image alone nor the branch partitions alone determine these arithmetic identifications. There are moreover two different abelian varieties involved: it is the torsion of the \emph{varying} abelian variety that defines the level cover, whereas the Jacobian of that fixed cover is the abelian variety on which we study divisors, correspondences and rational points.

\subsection{Cuspidal divisors and the arithmetic of Jacobian quotients}
The Manin--Drinfeld theorem \cite{Manin,Drinfeld} makes degree-zero cuspidal divisors torsion on classical congruence modular curves. Mazur's Eisenstein ideal \cite{Mazur} gives a much stronger relation between cuspidal arithmetic and the action of Hecke operators on the Jacobian. The winding quotient of Merel \cite{Merel} and its use in Diophantine problems by Darmon and Merel \cite{DarmonMerel} illustrate a further principle: a well-chosen quotient of a large Jacobian can suffice for the study of rational points, even when the arithmetic of the whole Jacobian is inaccessible. The rank of the quotient and the differential of the map from the curve are both important in these arguments.

For triangular modular curves the finite permutation representations at a fixed level give integral correspondences, as do the maps forgetting level and the incidence maps between line and pair covers. These operations are available without a prime-indexed arithmetic Hecke algebra. They lead to two questions. First, what can the action of correspondences on a Jacobian quotient tell us about its cuspidal subgroup, including division of a cusp class inside a specified finite kernel? Second, can the cuspidal or period data select a smaller quotient on which the arithmetic of the curve can be studied? The integral nature of both questions is essential: an isogeny decomposition over $\Q$ does not determine intersections of the factors, orders of points after projection, or divisibility in the relevant lattice.

A concrete reason for studying these questions comes from the rational-point problem at eleven. Let $B$ be the marked genus-three line curve of the minus Tautz--Top--Verberkmoes family over $K=\Q(\sqrt5)$, and $Y_s$ its genus-$21$ split Cartan-normalizer curve. Write $M_s:J(Y_s)\to J(B)$ for incidence. A rational point of $Y_s$ determines a rational effective divisor of degree two on $B$, with the multiplicities at the boundary given by normalized incidence. The identity $M_sM_s^t=[10]$ ensures that a nonzero differential from the line Jacobian pulls back nontrivially to the pair curve. In the arithmetic of \cite[Theorems~3.1--3.4 and \S11]{RP11}, the rank-two Mordell--Weil group of $J(B)$ is spanned over $\Q$ by cuspidal classes, and a restriction on the integral cusp index supplies the further information needed in the sieve. This gives the four rational points on the pair curve at the specified minus markings without a full rank computation for its Jacobian. Section~\ref{e:sec:points} explains the incidence identity and the hypotheses under which the point theorem gives information at higher levels.

In the reverse direction, the incidence image can be removed from the pair Jacobian. A complete-fibre difference may have finite order in this quotient even though an individual cusp difference on the original curve has infinite order. In \cite{TMC} we determine exact orders of complete-fibre classes and prove that one survives the removal of the preceding level and the upper line incidence at level $p^2$. In the present article we study the integral orders acting on that quotient, relative lifting and division, and the change in the integral image above the square. We then develop a selection criterion for a single period class, and use it to study a six-dimensional quotient of a \emph{different}, nonsplit level-eleven curve. These are distinct ways in which correspondences and cusp classes enter the arithmetic of triangular modular curves.

\subsection{Integral correspondence orders and Eisenstein congruences}
For the split-tower results of Part I, $p\ge5$, the coefficient ring $\mathcal O$ is unramified with residue cardinality $Q=p^f$, and the three-branch system has full geometric $\PSL_2(\mathcal O/p^n)$ and two marked primitive parabolic meridians. Let $Y_n,B_n$ be the complementary-pair and line covers; write $I_n=M_n^t$ for transpose incidence and let $A_n$ ($n\ge2$) be the quotient of $J(Y_n)$ by the images of $J(Y_{n-1})$ under pullback and $J(B_n)$ under transpose incidence. The word ``descended'' means the determinant-invariant order only when the actual marked arithmetic image is the full projective general linear group (or gives exactly that invariant order). Otherwise we work with the invariant suborder geometrically. Rationality of classes requires the corresponding arithmetic model and marked rational boundaries.

Write $D_{n,0},D_{n,1}$ for the reduced fibres above the marked parabolic values $0,1$, and $d_n=D_{n,0}-D_{n,1}$. Uniform cusp widths give
\[
 \operatorname{div}_{Y_n}(T/(T-1))=p^n d_n.
\]
At the square, with $\pi:Y_2\to Y_1$ the forgetful map, put
\[
 A=A_2=J(Y_2)/(\pi^*J(Y_1)+M_2^tJ(B_2)).
\]
The class of $d_2$ has order $p^2$, and its image $\delta$ in $A$ has exact order $p$ under the hypotheses of \cite[Theorem~15.1]{TMC}. Let $\epsilon$ be the scalar on the marked boundary and $\rho$ the induced action on $A$ of the normalized integral correspondences preserving the removed subvariety. Here normalization means coefficient one on each orbit in the product of the sheet sets. Put $\mathscr R=\im\rho$ and $J=\rho(\ker\epsilon)$. The relation $\rho(t)\delta=\epsilon(t)\delta$ only forces $p\mid\epsilon(t)$ if $\rho(t)=0$. The sharper assertion of \cite[Theorem~15.4]{TMC} is that the ambiguity in the boundary scalar is exactly $Q^2\Z$ for the specified orders, or equivalently
\[
 \mathscr R/J\simeq\Z/Q^2\Z.
\]
This is the Eisenstein-type congruence: it compares two actions of the finite-level correspondence order, not systems of arithmetic Hecke eigenvalues. The first problem of the present paper is to determine the structure of the compact order and to see to what extent the congruence persists when the previous level and the upper incidence image are removed at higher powers.
At the square, occurrence of the relevant representations in compact homology and detection of the correspondence action are separate steps \cite[Lemmas~15.2--15.3]{TMC}. At higher levels Section~\ref{e:sec:conductor} proves the occurrence needed for detection under the hypotheses there. For suborders the exact modulus uses the immediate-old operator.

\begin{theorem}[A: Integral correspondence orders and congruences]\label{e:thm:A}
At prime square, consider the action of the full normalized geometric order on the quotient given by Theorem~\ref{e:thm:stabil}. Both its compact image and that of the determinant-invariant order have local reduction at $p$. In residue degree one the radicals have exact nilpotence index $p-1$, and the determinant-invariant rational compact algebra is
\[
 (\Q(\zeta_p)^+)^2\times
 \prod_{a\mid(p-1)/2}\Q(\zeta_{pa})^+\times
 \prod_{a\mid(p+1)/2}\Q(\zeta_{pa})^+.
\]
For arbitrary unramified residue degree the radical length at the square is at most $f(p-1)$. At every compatible level $p^n$, $n\ge2$, the compact image of the normalized stabilizer of the immediate old-plus-incidence space has local reduction when nonzero, with boundary congruence quotient $\Z/Q^2\Z$. The same exact conductor holds for its unital suborders containing the immediate-old operator, with the compact occurrence and detection hypotheses of Section~\ref{e:sec:conductor}. The quotient attached to the boundary block is the entire $A_n$ for the specified local orders.
\end{theorem}

Sections~\ref{e:sec:genorder} and \ref{e:sec:conductor} separate two parts of the argument. The last congruence kernel and its character spaces describe the rational constituents. The integral column relations then constrain the operators acting as zero on the compact quotient; the immediate-old operator has boundary valency $Q^2$ and realizes the required modulus. The modular filtration of the compact order gives the radical bounds. Although the determinant-invariant rational algebra at the square has several field factors, the integral reduction at $p$ is local. Thus the quotient associated to the boundary block of this order need not be a proper quotient of $A_n$.

\subsection{Relative homology and division of cuspidal classes}
The congruence quotient does not decide whether a marked cusp class admits division inside the augmentation kernel. To see the additional information involved, let $\Sigma$ be the cusp set of a compact curve $X$. The relative homology sequence
\[
 0\longrightarrow H_1(X,\Z)\longrightarrow H_1(X,\Sigma;\Z)
 \xrightarrow{\partial}\operatorname{Div}^0(\Sigma)\longrightarrow0
\]
is the Betti realization of its cuspidal $1$-motive. It records paths with a specified divisor as boundary, together with their ambiguity by absolute cycles. This is the setting in which comparisons with mixed modular symbols and higher Eisenstein elements \cite{LecouturierMixed,Lecouturier} are useful.

Restrict to the boundary generated by $d_2$ and push out the absolute homology to $H_1(A,\Z)$. Write $L_0=H_1(A,\Z)$ and $L=L_0\otimes\Z_p$. Since $\delta$ has order $p$, it has a period representative $w=v/p$ with $v\in L_0\setminus pL_0$. Replacing the relative lift adds an integral period $\ell\in L_0$. The off-diagonal term of a correspondence $t$ is $(\rho(t)-\epsilon(t))w$. For the indicated order, splitting the extension modulo $p$ therefore requires one $\ell\in L$ with
\[
 J(w+\ell)\subseteq pL.
\]
The condition depends only on $\ell$ modulo $pL$, so a solution in $L$ may be represented by an element of $L_0$. For such an integral representative, $(w+\ell)/p$ gives a geometric $p$-division point of $\delta$ in the augmentation kernel. Conversely, a geometric division point in that kernel yields such a lift. It is not enough to solve the lifting problem for individual correspondences with different choices of $\ell$. Splitting over a specified suborder in residue degree one is proved in \cite[Theorem~15.9]{TMC}. We prove that a single lift works for the entire determinant-invariant order and determine the reduced-lift cusp module on which the geometric augmentation ideal acts trivially.

\begin{theorem}[B: Relative extensions and cusp modules]\label{e:thm:B}
In residue degree one at level $p^2$ the entire reduced-lift cusp module is annihilated by the geometric augmentation ideal. The marked complete-fibre class $\delta$ has exact order $p$ and admits a geometric division point of order $p^2$ in the determinant-invariant augmentation kernel. The corresponding relative extension splits modulo $p$ for this order and is nonsplit modulo $p^2$. Both third-inertia alternatives of \cite[Proposition 15.8]{TMC} are allowed. For an actual marked arithmetic realization with individually rational parabolic values and the cyclotomic branch action of Theorem~\ref{e:thm:cuspmodule}, the rational reduced-lift subgroup is determined by the permutation module and the indicated reduced-lift relations. Neither rational division of $\delta$ nor uniform nonsplitting for the full geometric order is asserted.
\end{theorem}

The proof in Section~\ref{e:sec:gensplit} uses the ordered lower-pair curve and the integral lift of a path between distinguished mixed branches. The closed one-coordinate chain modulo $p$ supplies a common correction; the computation with the stabilizing operators shows why that correction is simultaneous. The geometric annihilation of the reduced-lift module is a separate assertion. The distinction matters in the marked arithmetic examples: a geometric division point need not be defined over the coefficient field. Moreover, nonsplitting modulo $p^2$ is compatible with a splitting modulo $p$.

\subsection{Saturation and individual cusps beyond level \texorpdfstring{$p^2$}{p squared}}
The proof of the prime-square theorem in \cite{TMC} identifies the homology lattice of $A_2$ with the quotient by the sum of the integral transfer images at the coefficient prime. In higher levels the connected quotient must still use the saturation of that sum; the two lattices need no longer agree. Write $D_n$ for the finite quotient of the saturated lattice by the integral transfer image. To determine which periods remain nonzero on $A_n$ requires a calculation in the saturated lattice, rather than merely in the permutation module on sheets. The face relations in the compact cellular complex are particularly important for this distinction.

There is a second question about individual cusps. Over a primitive parabolic value the exact fixed line of the integral unipotent and a complementary line specify a distinguished mixed-pair branch. The difference between these branches above $0,1$ is not the complete-fibre difference $d_n$. Incidence relates this individual class to a line cusp difference, with a factor $p^n$ in residue degree one. We use $x_n$ for its image in $A_n$ and $y_n$ for its image in the connected incidence-only quotient $C_n^{\rm ab}=J(Y_n)/\im I_n$. Removing the preceding pair level as well can alter the arithmetic and the transition maps. In particular a norm relation on the incidence quotients cannot be read as a norm relation on the successive quotients $A_n$.
\par The geometric results proved here on the order of $y_n$ and the independence of the marked classes at the square and tame cube are used in \cite[Theorems~14.1 and~14.4]{RP11}. The arithmetic of the branches and the trace of the individual class at the cube are treated in \cite[\S\S16 and~21.4]{RP11}. At the square we also determine which of the marked classes admit division within the augmentation kernels over an algebraic closure.

\begin{theorem}[C: Saturation and control at higher levels]\label{e:thm:C}
In residue degree one, the old-plus-incidence image at level $p^n$ has saturation defect $D_n$ with
\[
 \dim_{\F_p}D_n[p]\ge 2p^{\lfloor(n-1)/2\rfloor}-3\qquad(n\ge3).
\]
At $n=3$ with third inertia prime to $p$ the defect is exactly $(\Z/p)^{2p-3}$ and the full normalized stabilizer acts on it through residual valency. The image $\Delta_3$ of the complete-fibre difference $d_3$ in $A_3$ has exact order $p$ and is annihilated by the augmentation ideal. Its relative extension is nonsplit modulo $p^2$.

Write $F_{\rm d},F_{\rm g}$ for the determinant-invariant and geometric augmentation kernels on the indicated compact quotient. Every determinant-invariant augmented stabilizing correspondence kills $p^{n-1}x_n$. At level $p^3$ with tame third inertia one has
\[
 H=\langle x_3,\Delta_3\rangle\simeq\Z/p^3\oplus\Z/p,
 \qquad F_{\mathrm d}\cap H=H[p],\quad F_{\mathrm g}\cap H=\langle\Delta_3\rangle.
\]
The geometric statement does not require an arithmetic realization.

The connected incidence quotients admit compatible norm and transfer, with composite $[p^2]$, and the homology lattice of $A_n$ and the connected norm-kernel lattice are related by the three exact sequences over $\Z_p$ of Proposition~\ref{e:prop:control}. The arithmetic kernel of the source isogeny has the untwisted divisor description of Theorem~\ref{e:thm:arithdefect} under the marked arithmetic hypotheses there. On the incidence-only quotients the individual cusp images $y_n$ have exact order $p^n$ at every compatible prime-field step and satisfy $\nu(y_{n+1})=y_n$, with the marked arithmetic hypotheses of Section~\ref{e:sec:mixed} for rationality; this order assertion does not require tame third inertia.
\end{theorem}

The arguments of Sections~\ref{e:sec:higher}--\ref{c:source-control} explain the change between square and cube. The cube assertions use the individual-cusp arguments of Section~\ref{e:sec:cubesur}, based on the saturation theorem, and the uniform stabilizer calculation of Section~\ref{e:subsec:cubemembership}. At level $p^3$ with tame third inertia one identifies the invariant face relations that contribute to saturation, and then detects the two marked classes after all the divided generators of the saturated lattice have been imposed. An affine obstruction for the individual class is needed in addition to the nonvanishing of the complete-fibre class. The determinant-invariant factorization gives the all-level annihilation assertion in the theorem; it does not determine the exact order of $x_n$ in $A_n$ at every level. The arithmetic description of the finite kernel of the source isogeny is needed to turn the saturation calculation into control sequences with Galois action. These results are distinct from the rational-point classifications: even when smooth parameters have been excluded by projection to a lower curve, the boundary branches at the upper level have to be determined arithmetically.

\subsection{The marked division problem at eleven}
At the marked split level $121$ over $K=\Q(\sqrt5)$, the quotient $A=A_2$ has dimension $3070$. Let $F_{\rm d}$ and $F_{\rm g}$ be the common kernels of the descended and geometric augmentation ideals on this quotient. Their geometric group structures determine how large a division problem can be, but rational solubility depends on their Galois action. The class of order $121$ supplied by the individual mixed cusp is particularly instructive: one may ask not just whether its multiple of order eleven belongs to an ideal kernel, but whether that multiple is divisible by eleven within the kernel. The marked complete-fibre class gives a different test of this divisibility.
Write $x_{\rm mix}=x_2$ for the individual mixed-cusp class. On the lower curve let $C_0$ be the mixed cusp above $0$ and $S_0$ the sum of the five affine-gap cusps there. Let $\eta$ be the class in $A$ of the reduced lift of $S_0-5C_0$, as in (10.4). Reduced lifting replaces each cusp by the sum of the points above it, each taken once, and extends linearly to divisors.
\par Proposition~\ref{ep:square} gives the subgroup at both minus primes above eleven. The full kernel and division assertions in the following theorem concern the indicated marking alone.

\begin{theorem}[D: Marked arithmetic at level $p^2$]\label{c:intro-marked-square}
For the minus Tautz--Top--Verberkmoes (TTV) marking $(11,\alpha-3)$, with $\alpha=(\sqrt5-1)/2$, at level $121$ over $K=\Q(\sqrt5)$, the descended and geometric augmentation kernels have geometric types
\[
 F_{\rm d}\simeq(\Z/11)^{1071}\oplus(\Z/121)^9,\qquad
 F_{\rm g}\simeq(\Z/11)^{564}.
\]
The rational classes $\delta,\eta,\xi=11x_{\rm mix}$ are independent of order eleven, where $x_{\rm mix}$ has order $121$. The point $x_{\rm mix}$ lies outside $F_{\rm d}$; the point $\xi$ lies in $F_{\rm d}(K)\setminus F_{\rm g}$ and not in $11F_{\rm d}(\overline K)$. On their three-dimensional subgroup the intersections with $F_{\rm g}$ and $11F_{\rm d}(\overline K)$ are respectively $\langle\delta,\eta\rangle$ and $\langle\delta\rangle$. The constrained division problem for $\delta$ over $K$ is soluble on $A$ if and only if it is soluble on the anti-invariant quotient of dimension $1940$. The marked division torsor has points at both real places. A signed subquotient and a two-covector criterion describe a sufficient local obstruction at a good finite place. Rational division over $K$ remains open. These assertions are distinct from the primal lattice indices computed in Section~\ref{e:sec:split}.
\end{theorem}

Sections~\ref{e:sec:mark}--\ref{e:sec:support} determine the finite kernels on the actual compact lattice; the primal coinvariant indices alone are not their elementary divisors. The three independent rational classes distinguish membership in the two kernels from divisibility inside the larger kernel. The fibre of multiplication by eleven over $\delta$ in $F_{\rm d}$ is a finite scheme whose rational points are to be determined. Its projection to an anti-invariant quotient of dimension $1940$ retains its rational solubility, and the signed Galois construction gives a local obstruction criterion. Neither the existence of a rational order-$121$ point outside $F_{\rm d}$ nor the solubility at the real places decides the rational division question. This leads naturally to a more general question about the choice of quotient.

\subsection{Integral summands and least period support}
Suppose that $A/F$ is an abelian variety and that a rational semisimple correspondence algebra acting up to isogeny gives specified central projectors $e_i$. If a field-defined sum $e_U$ preserves the actual Tate lattice $T_pA$, its decomposition is a direct sum at $p$. For an integral acting order commuting with the projectors and a Galois-stable subgroup of $p$-primary torsion, one can then discard the complementary summands on which the subgroup has zero coordinate. The equation for the complementary coordinate of a division point is simply $py'=0$, which always has its zero solution. Proposition~\ref{c:integralsummand} shows that the field-defined integral sums form a Boolean algebra and that the least such summand retaining the full marked subgroup preserves and reflects existence of a division point in the primary augmentation kernel over every extension of $F$. The entire division fibre need not be retained. This tests the actual Tate lattice, not the regular module of the correspondence order.

A smaller quotient may be found if one asks a different question, about a single marked divisor rather than all its primary coordinates in integral summands. For a divisor of degree zero, subtract the unique absolute real class with the same holomorphic periods from any relative lift of the divisor. The resulting zero-period relative class is independent of the lift; its rationality is equivalent to torsion of the divisor class. Hence a torsion class determines a rational period representative modulo the integral homology lattice, not a preferred vector. This distinction from the winding element attached to a prescribed path is important when the rational factors of a Jacobian have nontrivial intersections.

For a rational decomposition $V=\bigoplus_{i\in R}V_i$ and a full lattice $\Lambda$, write $e_i$ for its projectors and $\Lambda_I=\Lambda\cap V_I$, where $V_I=\bigoplus_{i\in I}V_i$. A point $x$ of $V_{\R}/\Lambda$ is represented by a coset $v+\Lambda$ in $V_{\R}$. We ask whether a single integral translation removes all projected components outside $I$. In other words, $x$ admits support $I$ if $v+\Lambda$ meets $V_{I,\R}$; for torsion classes one may take $v\in V$ and test rational representatives in $V_I$. Denote the associated real subtori by $T_I$. Two attainable supports need not have attainable intersection: the obstruction is the failure of the embedded sublattices to sum to the lattice of their union.

\begin{theorem}[Integral support]\label{w:intro:support}
The geometric intersection obstruction is the finite group
\[
 (T_I\cap T_J)/T_{I\cap J}\simeq
 \Lambda_{I\cup J}/(\Lambda_I+\Lambda_J).
\]
For a prime $p$, all geometric $p$-primary torsion classes have a least support if and only if all $e_i$ preserve $\Lambda\otimes\Z_p$. It suffices to test geometric classes of exact order $p$. For a specified class, put $S=\{i:e_iv\notin e_i\Lambda\}$. A least support exists if and only if there is a single $\lambda\in\Lambda$ with $e_{S^c}\lambda=e_{S^c}v$; in that case it is $S$.
\end{theorem}

Theorem~\ref{w:intro:support}, proved in Section~\ref{w:sec:general}, gives both a universal criterion and a simultaneous membership test for an individual point. For a torsion class, the related connected quotient must be tested separately for retention of its exact order: this holds precisely when none of the prime-order subgroups of its cyclic group is contained in the connected kernel (for the primes dividing the order). This explains why the selection of a period support does not automatically preserve the division problem of Proposition~\ref{c:integralsummand}. The comparison with Merel's construction \cite{Merel,DarmonMerel} concerns the annihilator of a period vector and its dependence on the integral ambiguity. We neither assume a classical arithmetic Hecke algebra nor obtain a central-value formula or a rank-zero theorem for the period-support quotient.

\subsection{The two triangular examples at eleven}
We use the minus Tautz--Top--Verberkmoes pencil of signature $(5,\infty,\infty)$, with coefficient marking $(11,\alpha-3)$, where $\alpha=(\sqrt5-1)/2$; see \cite{TTV,TiwariRM,TMC}. The nonsplit Cartan-normalizer curve $Y$ has genus $18$. Its involution quotient under the change $T\mapsto1-T$ has genus $5$. The difference of the complete reduced parabolic fibres is negated by the involution. Thus it is natural to begin with the anti-invariant quotient, of dimension thirteen. On the minus homology the specified descended correspondence algebra has three central factors of abelian dimensions $4,3,6$. Let $\delta_{\rm ns}$ be the class of the difference of the reduced parabolic fibres in $J(Y)$, and let $\delta_s$ be the corresponding class on the split-pair curve $Y_s$.
\par The involution alone gives the thirteen-dimensional quotient of \cite[Corollary~21.3]{TMC}. The exceptional norms constructed from the maps of \cite[\S\S6--8]{TMC} already detect the cusp in dimension six. To determine the least support one must also exhibit a single integral lift for which both other components vanish.

The question is whether the marked period coset can be represented on the exceptional factor alone. Every proper cut of the three-factor decomposition has eleven-primary gluing, so the integral-summand criterion cannot separate these factors at eleven. On the other hand, the exceptional maps between the marked split and nonsplit covers provide norm maps and relative paths that can be used to test an individual period. This leads to two different outcomes on the two curves.

\begin{theorem}[Marked level eleven]\label{w:intro:marked}
For the nonsplit curve, the complementary gluing groups on the anti-invariant translation lattice are respectively
\[
 (\Z/11)^6,\quad (\Z/3)^4\oplus(\Z/33)^2,
 \quad (\Z/3)^2\oplus(\Z/33)^4.
\]
The marked period coset nevertheless has a least support, the exceptional central factor of dimension six. Its connected-kernel quotient $q_6:\Jac(Y)\to Q_6$ is defined over $K$ and retains $\delta_{\rm ns}$ with exact order eleven.

On the split curve the exceptional Prym images have dimension three each and meet in $\langle\delta_s\rangle$, of order eleven. For the rational projector algebra selecting their sum along the polar complement, the sum is the least support of the split coset. For the algebra over $K'=K(\sqrt{-11})$ separating the two three-dimensional Prym images, there is no least support of that same coset.
\end{theorem}

For the nonsplit curve, the proof uses an integral relative chain with boundary $(12-11)d=d$ whose period has only the exceptional component. The two norm maps send the cusp class to a pair of classes of order eleven. Its image in the quotient therefore still has order eleven. This proves more than the existence of a six-dimensional norm quotient: it identifies a least attainable support for the specified decomposition. For the split curve two distinct one-factor supports become attainable after refining the projector algebra over $K'=K(\sqrt{-11})$; their intersection does not support the nonzero cusp class. Sections~\ref{w:sec:mark}--\ref{w:sec:examples} establish these assertions on the actual marked lattices. In particular the thirteen-dimensional least integral summand and the six-dimensional least period support on the nonsplit curve answer different arithmetic questions.

\subsection{Arithmetic of the six-dimensional quotient}
The selection of a quotient is only a first step in a rational-point argument. Its arithmetic must be accessible, and its map from the curve must have a nonzero differential at the points of interest. The exceptional maps of degree six from the split cover give two genus-four curves $W_1,W_2$ exchanged by $\Gal(K'/K)$. Each is a ramified double cover of a genus-one curve $E_i$. Let $P_i$ be its connected Prym, and let $n:P_2\to P_1$ and $m:P_1\to P_2$ be the transposed mixed incidence maps. The comparison of $Q_6$ with these conjugate Pryms allows the arithmetic to be formulated in terms of abelian varieties of dimension three over $K'$ rather than directly on the nonsplit Jacobian. The restricted polarizations and the integral comparison degree are needed for this reduction; a rational isogeny decomposition alone does not identify the finite kernels.

\begin{theorem}[The six-dimensional quotient]\label{w:intro:arith}
There is a $K$-isogeny $Q_6\to\Res_{K'/K}P_1$ of degree $2^{26}\cdot11$. The $P_i$ have polarization type $(1,1,2)$, are absolutely simple, and satisfy $\End^0_{\overline{K'}}(P_i)=\Q$. The variety $Q_6$ is $K$-simple with $\End^0_K(Q_6)=\Q(\sqrt3)$. The complementary maps satisfy $nm=[3]$, $mn=[3]$ and have degree $27$; their kernels have full $\GL_3(\F_3)$ Galois image. The rational $11$-primary torsion of $Q_6$ is the marked cyclic cusp group.
\end{theorem}

Sections~\ref{w:sec:pryms}--\ref{w:sec:arithmetic} use the marked fixed fields, the comparison of integral lattices, and exact good-reduction calculations. Frobenius at different good primes is used to determine geometric endomorphisms, not merely to prove absolute simplicity. The complementary degree-$27$ isogenies supply the finite Galois modules for a descent. The endomorphism algebra of $Q_6$ over $K$ has no proper rational idempotent; there is no smaller $K$-isogeny factor of this quotient to which the rank question can simply be transferred.

\subsection{Local isolation and further arithmetic applications}
There is a rational point $P_*$ on the nonsplit cover over $T=1/2$, fixed by the involution. It gives a natural base point for the map $\Phi_6(P)=q_6([P-P_*])$. At such a fixed point, invariant differentials from the involution quotient vanish on the tangent line, since the involution acts there by $-1$. This gives a local reason to investigate the anti-invariant quotient, beyond the order of its cusp class. The following result tests the map to the exceptional quotient itself.

\begin{theorem}[Isolation in the residue disc of the marked point]\label{w:intro:local}
At the unique place $v\mid3$ of $K$, the map $\Phi_6$ is a formal immersion at the reduction of $P_*$. For $P\in Y(K_v)$ in its residue disc, $\Phi_6(P)$ is torsion only if $P=P_*$.
\end{theorem}

The proof in Section~\ref{w:sec:local} combines a nonzero integral cotangent evaluation on the marked special fibre with a logarithm argument on the residue disc. In the classical rank-zero quotient method, the rational image is torsion, which allows this kind of local calculation to be applied to rational points. Here the theorem gives the local conclusion for points with torsion image; it does not establish rank zero. The complementary isogenies make the remaining rank problem precise: writing $c_n=\dim_{\F_3}\bigl(P_1(K')/nP_2(K')\bigr)$ for the descent index in this paragraph (where $n$ denotes the isogeny), we have
\[
 \operatorname{rank}Q_6(K)=2c_n.
\]
Appendix~\ref{w:sec:descent} develops the cohomological descent for this index and the local condition at $3$. The numerical Selmer calculation remains open. For positive rank, one instead needs differentials annihilating the logarithms of the actual global Mordell--Weil group. A simultaneous calculation at several places can furnish local isolation when the corresponding tangent and logarithm conditions are verified; isolation in specified discs is not a global point classification.

The point classifications in \cite[Theorems~3.1--3.2 and~14.3]{RP11} use arithmetic information of a different kind. Incidence sends a point of the split curve to a divisor on the line curve, where a descent and a sieve apply. Lifting the resulting boundary points requires the branch fields and the limiting curve at infinity. Section~\ref{e:sec:points} separates these inputs from the conclusions about the Jacobian quotients.

Section~\ref{e:sec:general} develops the common relative homology and lattice formalism. Part I treats the compact orders, their relative extensions and the marked arithmetic at higher levels. Proposition~\ref{c:integralsummand} links the division problem with the selection of integral summands. Part II develops least period support, proves the two marked support results and studies the arithmetic of the exceptional quotient. Appendices~\ref{e:sec:cert} and \ref{w:sec:verification} describe the exact finite calculations; Appendix~\ref{w:sec:descent} gives the theoretical complementary-isogeny descent.

\begingroup
\makeatletter
\renewcommand{\l@section}{\@tocline{1}{2pt}{1pc}{}{\bfseries}}
\makeatother
\setcounter{tocdepth}{1}
\small\tableofcontents
\endgroup

\section{Correspondences, relative periods and integral lattices}\label{e:sec:general}\label{e:sec:formal}
\subsection{The geometric quotient and congruence}
Use the hypotheses and notation of \cite[Theorem~15.1]{TMC}: an odd prime $p\geq5$, an unramified coefficient ring with residue field $k$ of order $Q=p^f$, full geometric projective $\PSL_2$ image at level $p^2$, three branch values, and two marked primitive parabolics. Let $Y_i$ denote the unordered complementary-pair cover at level $p^i$ and $B_i$ the line cover. Write $\pi:Y_2\to Y_1$ and $M_i:J(Y_i)\to J(B_i)$ for incidence. Define
\[
 \mathcal A=\pi^*J(Y_1)+\im M_2^t,\qquad A=J(Y_2)/\mathcal A.
\]
The saturation theorem of \cite[Theorem~15.1]{TMC} identifies the $p$-adic homology of this quotient with the quotient by the actual sum of transfer lattices. A distinguished complete-fibre class survives in $A[p]$ with order $p$. Arithmetic statements below require a marked arithmetic model and descent of the specified correspondence cycles; geometric monodromy by itself does not supply that model.
The joint order records the relation between boundary scalar and quotient action. The relative extension below turns this relation into a division question; the subsequent period lattices record the ambiguity of a path rather than the kernel of an ideal.

Let $G$ be the geometric reduction group and $X$ its upper complementary-pair set. The normalized integral orbital algebra is $\End_{\Z[G]}(\Z[X])$, acting by coefficient-one orbitals (with the covariant convention). Denote the joint boundary--compact order by $\mathscr T$, the valency by $\epsilon$, the compact action by $\rho$, and its image by $\mathscr R$. The ideal $J=\rho(\ker\epsilon)$ is two-sided. Under the conditions of \cite[Theorem~15.4]{TMC}, the congruence and joint order are
\begin{equation}\label{e:eq:cong}
 \mathscr R/J\simeq\Z/Q^2\Z,\qquad
 \mathscr T=\Z\times_{\Z/Q^2\Z}\mathscr R.
\end{equation}
The theorem applies to the normalized stabilizer and to the relevant unital suborders containing the old norm--pullback operator. The modulus comes from compact detection and the column decomposition into a function from the lower level and two line functions. For operators acting trivially on the homology of the compact quotient, the column sums are divisible by $Q^2$, and the old operator realizes equality. The cusp point alone forces only divisibility by $p$.

\subsection{Full stabilization}
The following is the stability lemma in \cite[\S15.8, pp.~54--55]{TMC}, immediately preceding Theorem~15.4 there. The lower transfer and transpose incidence define the same subvariety $\mathcal A$ as in Section~2.1. The two orbital actions are those of the geometric projective special linear group and the full projective linear group, respectively.
\begin{theorem}\label{e:thm:stabil}
Under the hypotheses of \cite[Theorem~15.1]{TMC}, the whole normalized geometric orbital order preserves $\mathcal A$. If $r_1$ is the number of geometric orbitals on the lower unordered-pair set, the kernel of the action on compact homology has rank $r_1+2$. For full arithmetic $\PGL_2$ orbitals, when this larger arithmetic action is established, the corresponding rank is $r_1^{\PGL}+1$.
\end{theorem}

Theorem~\ref{e:thm:stabil} removes the need to identify a smaller stabilizing suborder in the general prime-square theorem. The conclusion concerns the normalized orbital order, not the entire endomorphism ring of the quotient. At a marked arithmetic level, descent is a separate problem of Galois invariance of components of the ordinary fibre product. Taking invariants under an order-two determinant action commutes with equivariant images and kernels after completion at an odd prime; it need not commute with taking the square of an ideal. Accordingly the descended and geometric conormal modules must be distinguished.

\subsection{An intrinsic division obstruction}
For the marked square see \cite[Theorem~15.7 and (15.25)]{TMC} and the proposition on the intrinsic first obstruction in \cite[\S15.13]{TMC}. We give the criterion for a general order and a point killed by $p$.
Let $R$ be a finite free $\Z_p$-order acting on a finite free $\Z_p$-module $L$, and $J$ a two-sided ideal containing $p^a1$ for some $a>0$. For an abelian variety realization put $F_J=A[J]$; on geometric points it is the common kernel in $(L\otimes\Q_p)/L$. Write $L^*=\Hom_{\Z_p}(L,\Z_p)$, and define
\begin{equation}\label{e:eq:dual}
 D_J=L^*/\sum_{j\in J}j^t L^*,\qquad
 F_J(\overline K)=\Hom(D_J,\Q_p/\Z_p).
\end{equation}
The identification follows from the evaluation pairing: a functional represented by $x\in (L\otimes\Q_p)/L$ kills $j^tL^*$ exactly when $jx=0$. It is an identification of finite geometric groups in Betti coordinates. The arithmetic action requires the étale comparison and is not determined by the Betti presentation alone.

\begin{proposition}\label{e:prop:ob}
For $\delta=w\bmod L\in F_J[p]$ with $w\in p^{-1}L$, the map $d_w:j\mapsto jw\bmod pL$ defines a canonical obstruction
\[
 o_J(\delta)\in\Ext^1_R(R/J,L/pL).
\]
Its vanishing is equivalent to $\delta\in pF_J(\overline K)$. It is compatible with restriction to suborders with compatible ideals. In the boundary congruence setting \eqref{e:eq:cong}, with $a=2f$, it detects splitting modulo $p$ of the marked relative extension.
\end{proposition}
\begin{proof}
Since $Jw\subset L$, $d_w$ is a left $R$-linear homomorphism from $J$ to $L/pL$. Replacing $w$ by $w+\ell$ changes it by evaluation on $\ell\bmod pL$. Applying $\Hom_R(-,L/pL)$ to $0\to J\to R\to R/J\to0$ identifies the cokernel of evaluation with the displayed extension group. Thus the class vanishes exactly when one can choose $\ell\in L$ so that $J(w+\ell)\subset pL$. In that case $(w+\ell)/p\bmod L$ is an ideal-annihilated division point, and all such points arise this way. Restriction is induced by restricting the homomorphism on the ideal. The obstruction is additive in $\delta$ and its kernel on $F_J[p]$ is $F_J[p]\cap pF_J$.

For the joint order the relative cocycle is $(\rho(t)-\epsilon(t))w$. Operators acting trivially on compact homology have valency divisible by $p^a$, so their action on the extension becomes zero modulo $p$ when $a\geq2$. The reduced extension thus has an $R$-action. Pull it back along $R/J\to\F_p$. Evaluating a lift on $J$ gives precisely $d_w$. An annihilated lift of the boundary generator splits the original reduced extension, since it is killed additively by $p$. This proves the equivalence.
\end{proof}

For computations one may use an additive generating family $j_i$ of $J$. If $w=v/p$ the equations are
\begin{equation}\label{e:eq:simul}
 j_i\ell=-j_i v/p\pmod {pL}\quad\text{for all }i.
\end{equation}
A negative certificate consists of dual functionals $a_i$ with $\sum_i j_i^t a_i=0$ on $L/pL$ and $\sum_i a_i(j_iv/p)\ne0$. This tests every correction, not just a particular attempted lift. The same obstruction may vanish after restriction from a larger order to a smaller one.

\subsection{Conormal evaluation and the cusp isogeny}
The following index calculation specializes at the marked square to \cite[Proposition~15.10]{TMC}.
Write $L^+=L+\Z_p w$ when $\delta$ has order $p$. The evaluation on the conormal sends $j\bmod J^2$ to $jw\bmod JL$. Its image is $JL^+/JL$, killed by $p$. Indeed $Jw\subset L$, so $J^2w\subset JL$ and $pJw\subset JL$. It follows that
\begin{equation}\label{e:eq:indices}
 \#(JL^+/JL)=\frac{p[L:JL]}{[L^+:JL^+]}.
\end{equation}
This gives an integral invariant of the marked relative class. Vanishing of its reduction modulo $p$ does not suffice for simultaneous splitting. The dual group $D_J$ in \eqref{e:eq:dual} uses transpose images and is not in general $L/JL$.

\subsection{Relative periods and integral ambiguity}
Fix an embedding of a number field \(F\) into \(\C\). Let \(Y/F\) be smooth, projective and geometrically connected and \(D\) a nonempty finite set of geometric points. Put \(H=H_1(Y(\C),\Z)\), \(H_D=H_1(Y(\C),D;\Z)\), and \(W=H^0(Y_\C,\Omega^1)^*\). We use the complex-linear dual, regarded also as a real vector space. Integration \(P:H_\R\to W\) is a real isomorphism by Hodge decomposition and de Rham duality. Write \(P_D\) for integration on relative classes. The homology sequence gives
\[
 0\longrightarrow H\longrightarrow H_D\xrightarrow{\partial}
 \widetilde H_0(D,\Z)\longrightarrow0 .
\]
For an integral degree-zero divisor \(d\) supported on \(D\), and \(\partial\gamma=d\), set \(v_\gamma=P^{-1}P_D(\gamma)\). Then \(v_{\gamma+h}=v_\gamma+h\). Its image in \(H_\R/H=J(Y)(\C)\) is \(\AJ(d)\), by Abel's theorem. A geodesic or cellular path specifies a particular relative class, hence a particular vector in this coset.

The period argument for parabolic cusps in \cite[Proposition~5.1 and \S16.1]{TMC} applies to any nonempty finite set $D$ of marked points.
\begin{proposition}\label{w:reference}
There is a unique real relative class \(E_d\) with boundary \(d\) and zero holomorphic periods. It lies in \(H_D\otimes\Q\) precisely when \(\AJ(d)\) is torsion. In that case \(v_\gamma=\gamma-E_d\) is rational and its exact denominator with respect to \(H\) is the order of \(\AJ(d)\).
\end{proposition}
\begin{proof}
The isomorphism $P$ gives the unique solution $E_d=\gamma-v_\gamma$. Since $H$ is saturated in $H_D$, for every positive integer $N$ we have $NE_d\in H_D$ precisely when $Nv_\gamma\in H$, equivalently $N\AJ(d)=0$.
\end{proof}

A chain representative of \(E_d\) need not be unique. An arbitrary rational reference of boundary \(d\) always exists. Subtracting it computes a rational cycle even for a nontorsion divisor, but shifts the period functional by that reference's periods. Only an integral shift preserves the resulting absolute coset. Equivalently, for a torsion divisor of order \(N\), \(NE_d\) is integral: \(H\) is saturated in \(H_D\) by the sequence. One practical construction takes a full transfer of a path from a genus-zero base, with boundary \(N d\). Its periods vanish by trace down to the base. Uniform cusp widths can give this identity for the reduced full-fibre difference. Neither rationality nor the minimality of \(N\) is a consequence of a passport alone.

For a morphism of marked pairs, pushforward of chains and pullback of forms are adjoint under integration. For finite maps use the relative transfer with the full inverse boundary and ramification multiplicities, by lifting off the branch locus and taking the limit at endpoints. Trace is adjoint to this transfer. Consequently both operations carry the zero-period reference to the one for the transformed divisor. A finite correspondence \(q_*p^!\) has this property when its two legs have the required marked boundaries. Compact action alone need not define an action on a prescribed relative pair. Rational correspondences act on rational homology; denominators must be cleared or integral lattices checked before claiming an induced map on cosets. Integral maps carrying one ambiguity lattice into the other give maps on classes. A given lift set maps into the target lift set, with equality only when the image supplies all the target ambiguity. Reversal negates the vector and preserves its support tests. Transport of the marking by an isomorphism transports the divisor, lattice and algebra. Altering any one of them can alter the answer.

\subsection{The minus lattice}
For an involution \(\iota\), put \(L^- = H\cap H_\Q^-\), \(M=(1-\iota)H\), and \(e^-=(1-\iota)/2\). Then
\[
 2L^-\subset M\subset L^-,\qquad e^-H=\tfrac12 M .
\]
The coset of antisymmetrized lifts is \((1-\iota)v_\gamma+M\). Multiplication by two carries the projected coset \(e^-v_\gamma+e^-H\) onto the antisymmetrized coset \((1-\iota)v_\gamma+M\). In the embedded minus subvariety, whose actual lattice is \(L^-\), its image is \((1-\iota)\AJ(d)\), equal to \(2\AJ(d)\) if \(\iota d=-d\). The covering \(H^-_\R/M\to H^-_\R/L^-\) has elementary 2-kernel. At odd primes it induces an isomorphism on primary torsion, compatible with the subtori from the same rational subspaces. At 2 both the isogeny kernel and the multiplication by two matter. The projected coset has order dividing \(\ord(\AJ(d))\) when the latter is finite. These statements involve three specific lattices. For example if \(\iota=-1\) then \(M=2H\), so replacing \(M\) by \(H\) can kill the image of a nonzero original 2-torsion class. Full Abel--Jacobi torsion is necessary for rationality before projection; after applying an operator it is torsion of the projected point in the target torus that is necessary and sufficient.

\subsection{Finite kernels from saturated images}\label{w:sec:finite-kernels}
There is a common Tate-module description of the finite groups in the intersection formula and the saturation of images of correspondences.

\begin{proposition}\label{w:prop:tate-kernel}
Let $f:P\to A$ be a homomorphism of abelian varieties over $F$, $P'=P/(\ker f)^0$, and $B=\im f$. Write $\bar f:P'\to B$ for the induced isogeny, and $D=\ker\bar f$. Then, for a prime $p$,
\[
 D[p^\infty](\overline F)\simeq T_pB/\bar f_*T_pP'
\]
as finite Galois modules. Over a finite field $k$ of good reduction for the isogeny, with $\operatorname{char} k\ne p$, the $p$-primary part of $B(k)/\bar f P'(k)$ identifies with $D[p^\infty]/(\mathrm{Fr}-1)D[p^\infty]$, using the reduced kernel. Over a number field, $B(F)/\bar f P'(F)$ identifies with the kernel of $H^1(F,D)\to H^1(F,P')$. The latter assertion concerns the induced isogeny; a connected kernel alone does not imply that $P(F)\to P'(F)$ is surjective.
\end{proposition}
\begin{proof}
The isogeny $\bar f$ identifies the rational Tate spaces of $P'$ and $B$. In this common space the kernel on $p$-primary torsion is the quotient of $T_pB$ by $\bar f_*T_pP'$. All maps are Galois-equivariant. The exact cohomology sequence of $0\to D\to P'\xrightarrow{\bar f}B\to0$ gives the assertion over a number field. Over a finite field Lang's theorem gives $H^1(k,P')=0$. On the reduced $p$-primary kernel, which is finite \'etale in characteristic different from $p$, the first cohomology group is the Frobenius coinvariant quotient. The prime-to-$p$ part does not contribute to this primary cokernel. The full kernel sequence uses flat cohomology when the residue characteristic divides its order.
\end{proof}

The compact congruence of an order, the actual finite kernel of a source isogeny, and the transpose presentation \eqref{e:eq:dual} are different invariants. A dual isogeny replaces its finite kernel by its Cartier dual, with the corresponding arithmetic action.

\part{Eisenstein congruences and arithmetic descent}

\section{Compact correspondence orders at level \texorpdfstring{$p^2$}{p squared}}\label{e:sec:genorder}

We first identify which characteristic-zero constituents survive in compact homology. Integral column relations then give the image order, and a modular filtration determines its radical. These are separate steps: the rational decomposition alone does not determine the integral order.
Let \(p\geq5\) and \(R=\Z/p^2\Z\). Assume the three-branch marked system of \cite[Theorem 15.1]{TMC}, with two primitive projective unipotent meridians and full geometric group \(G=\PSL_2(R)\). At level \(p^i\) write \(X_i\) for the sheets of unordered complementary pairs and \(\mathcal B_i\) for the line sheets. Write \(Y_i,B_i\) for the corresponding compact curves. Let \(V=\Q[X_2]\), let \(U\) be the sum of the old and line-incidence images on sheets, and put \(W=V/U\). On curves use the connected quotient
\[
 A=J(Y_2)/\big(\pi^*J(Y_1)+M_2^t J(B_2)\big).
\]
The normalized orbital basis consists of matrices with coefficient one on one orbit of pairs of sheets, using columns for the input. We also use this basis for \(\widetilde G=\PGL_2(R)\). It gives the descended order when there is an actual marked arithmetic model with this arithmetic image. In its absence the results for \(\widetilde G\) refer to the corresponding determinant-invariant sheet and compact orders.

Write \(\cS_{\mathrm g},\cS_{\mathrm d}\) for the integral orders on sheets and \(\cR_{\mathrm g},\cR_{\mathrm d}\) for their images on \(A\). Write \(d\) for sheet valency. In the joint boundary--compact image, let \(J\) be the compact image of the boundary augmentation ideal. By \cite[Theorem 15.4]{TMC}, \(d\bmod p^2\) descends and \(\cR/J=\Z/p^2\Z\). All reduction and completion of \(\cR\) below concern this image order.

\begin{theorem}\label{e:gen:thm:main}
In the above setting the following hold.
\begin{enumerate}
\item Both compact orders have a basis given by a subset of normalized orbitals. The kernel of the orbital action is the integral lattice of reference columns in \(U\), described explicitly in Section~\ref{e:gen:sec:integral}.
\item The rational determinant-invariant algebra is the commutative product
\[
 \cR_{\mathrm d}\otimes\Q\simeq
 (\cyc{p})^2
 \times\prod_{a\mid(p-1)/2}\cyc{pa}
 \times\prod_{a\mid(p+1)/2}\cyc{pa}.
\]
Its dimension is \((p-1)(p+2)/2\). Here the plus superscript denotes the maximal real subfield.
\item For either compact order, let \(S=\cR/p\cR\) and \(\m=\ker(\bar\chi:S\to\F_p)\), where \(\bar\chi\) is residual valency. Then \(S\) is local with residue field \(\F_p\), and
\[
 \m^{p-1}=0,\qquad \m^{p-2}\ne0,\qquad x^p=\bar\chi(x)1\quad(x\in S).
\]
The completed order has one block. The quotient attached to that boundary block is \(A\).
\item There is a natural isomorphism \(\m/\m^2\simeq (J/J^2)/p(J/J^2)\). The conormal \(J/J^2\) is killed by \(p^2\).
\end{enumerate}
\end{theorem}

\subsection{Constituents in characteristic zero}

Let \(K_0=\ker(G\to\PSL_2(\F_p))\). In both groups the last kernel identifies with the additive \(\mathfrak{sl}_2(\F_p)\). An element \(1+pX\) has character \(\zeta_p^{\operatorname{tr}(ZX)}\) for \(Z\in\mathfrak{sl}_2(\F_p)\). Over each residual pair \(\{i,j\}\) the lifts form one regular orbit of \(K_0/K_{ij}\), where \(K_{ij}\) is the trace-zero diagonal line in the basis \(i,j\). Thus each weight contributes one dimension on precisely the residual pairs in whose basis \(Z\) is off-diagonal. The zero-weight space equals the old space.

If \(Z\ne0\) is nilpotent, the contributing pairs contain its unique kernel line \(i\), with \(p\) choices of partner. The residual centralizer is a unipotent group of order \(p\) acting regularly on these partners. In the upper line module the weight occurs once, at \(i\): the trace annihilator of the line stabilizer in \(K_0\) is the nilpotent line with kernel \(i\). Its incidence image is a nonzero line meeting each pair summand. This line gives a character of the full weight stabilizer extending the given weight. Dividing the action on the weight space by this extension gives the regular residual centralizer module. The incidence line is its trivial summand. Removing it leaves \(p-1\) distinct characters, each once. There is one nonzero nilpotent orbit in \(\PGL_2(\F_p)\) and two in \(\PSL_2(\F_p)\). The residual centralizer lies in \(\PSL_2(\F_p)\), so the weight action just described is the same for each geometric orbit.

For semisimple \(Z\), contributing pairs are the two-cycles of the nontrivial projective involution \([Z]\). Put \(m_-=(p-1)/2\), \(m_+=(p+1)/2\). There are \(m_-\) pairs in the split case and \(m_+\) in the nonsplit case. The residual centralizer \(T\) is cyclic of order \(2m_\pm\), regular on the nonfixed lines, and acts transitively on these pairs with order-two stabilizer \(\langle[Z]\rangle\). The full weight stabilizer has a Teichm\"uller torus complement to \(K_0\), obtained from the split torus or from the units of the unramified quadratic algebra modulo scalars. Extend the weight trivially on this complement, which fixes it under conjugation. The order-two element of the complement fixes an upper pair lifting the specified residual pair. Indeed, choose a lift of one member and take its image under that element as the other. Its action on the resulting Fourier vector is trivial. Thus, after division by the extension, the weight module is the permutation module on \(T/\langle[Z]\rangle\). It contains each character of that cyclic quotient once.

For the geometric stabilizer the torus is the index-two subgroup \(T^0\) of square determinant. If \([Z]\notin T^0\), restriction gives the regular module of \(T^0\). If \([Z]\in T^0\), restriction gives two copies of the regular module of \(T^0/\langle[Z]\rangle\). These cases occur when \(m_\pm\) is odd and even, respectively. For each type there are \((p-1)/2\) determinant values and one conjugacy orbit for each such value, in either projective group. The centralizer admits a nonsquare determinant element, which allows adjustment of a \(\PGL\) conjugator to a \(\PSL\) conjugator.

Preservation of \(U\) follows from Theorem~\ref{e:thm:stabil} and the sheet calculation in the proof of the stability lemma in \cite[\S15.8]{TMC}. Over \(\Q\) the compact detection lemma \cite[Lemmas 15.2 and 15.3]{TMC} identifies the compact quotient map with the restriction of the sheet algebra to \(W\). Full occurrence of the constituents nontrivial on the kernel of reduction to the preceding level in the compact regular cover is the input here. Semisimplicity lets every equivariant endomorphism of \(W\) extend to the sheets. Consequently the geometric and determinant-invariant rational algebras are \(\End_G(W)\) and \(\End_{\widetilde G}(W)\).

Clifford induction from the weight stabilizer identifies the absolute constituents with the stated weight characters. This assertion follows directly by decomposing the weight sum: an equivariant submodule is determined by its component at a chosen weight, stable under the weight stabilizer, and induction reconstructs the submodule. In the descended case the quotient is multiplicity-free. Its commutant over \(\C\) is a product of \(\C\)'s with \(p-1\) nilpotent factors, \(m_-^2\) split factors and \(m_-m_+\) nonsplit factors. This gives the dimension in Theorem~\ref{e:gen:thm:main}.

\subsection*{Fields of the descended factors}

Take \(Z=e_{12}\) in the nilpotent orbit. The incidence extension is trivial on \(u(1)\): this element fixes every lift of the kernel line at level \(p^2\). Index the characters of the residual unipotent by \(u(1)\mapsto\zeta_p^b\), with \(b\ne0\) after removing incidence. Under \(\zeta_p\mapsto\zeta_p^a\) the weight becomes \(aZ\). Conjugation by the lift of \(\operatorname{diag}(a,1)\) moves \(Z\) to \(aZ\) and \(u(1)\) to \(u(a)\) modulo the last kernel. Pulling back the conjugated weight representation to \(Z\) sends \(b\) to \(a^2b\). The character on \(u(p)\) is trivial, so the choice of lift of \(a\) in this formula is immaterial. The two square-class orbits each have stabilizer \(a=\pm1\), giving the two fields \(\cyc{p}\).

For a semisimple type fix a trace-zero generator \(Z_0\) of its centralizer line. Label a constituent by a pair \((z,\psi)\), where \(Z=zZ_0\) and \(\psi\) is a character of \(T/\langle[Z]\rangle\). The normalizer conjugating \(Z\) to \(-Z\) inverts the torus. The label equivalence is \((z,\psi)\sim(-z,\psi^{-1})\). The chosen trivial extension over the torus is compatible with this conjugation. For \(\psi\) of exact order \(a\mid m_\pm\), the cyclotomic Galois action is \((z,\psi)\mapsto(u z,\psi^v)\) for \(u\in(\Z/p)^\times\), \(v\in(\Z/a)^\times\). There is one orbit of this type for each \(a\). The stabilizer in \(\operatorname{Gal}(\Q(\zeta_p,\zeta_a)/\Q)\) is generated by simultaneous inversion, giving \(\cyc{pa}\). The induced representations can be realized over the cyclotomic splitting fields by inducing one-dimensional characters. The rational commutant is finite \'etale, since it is a product of fields after extension to \(\C\). Its rational factors are the Galois orbits of these absolute summands, with the stated fields. This calculation does not require a Schur index assumption about an arbitrary irreducible representation. The eight factors of degrees \(5,5,5,5,5,10,10,20\) at \(p=11\) follow directly.

\subsection{Integral columns and an orbital basis}\label{e:gen:sec:integral}

Fix an upper reference pair \(b\) and denote its stabilizer by \(H\), in the chosen group. Evaluation on the column at \(b\) identifies the full integral orbital order additively with \(\Z[X_2]^H\). For each lower line \(i\), choose a reference lift \(a_i\). On the fibre over \(\{i,j\}\) an element of \(U\) has the form
\[
 F_{ij}(a,b')=c_{ij}+u_i(a)+u_j(b'),\qquad u_i(a_i)=0 .
\]
The partner-independent functions are uniquely determined. An integral input yields integral coefficients, by evaluating at anchors and varying one argument. Hence the integral old-plus-incidence sheet module is primitive. The lattice of operators acting trivially on compact homology is exactly \(U\cap\Z[X_2]^H\) by transitivity of sheets and characteristic-zero compact detection.

The following explicit generators form a basis of that relation lattice. Include one old indicator for each \(H\)-orbit of lower pairs. The quotient of \(U\cap\Z[X_2]\) by the old part is the sum, over lower lines, of integral functions on the line-lift fibre modulo constants. For one line representative in each \(H\)-orbit, any invariant class has an invariant representative: translating the representative changes it by a constant, and a homomorphism from its finite stabilizer to \(\Z\) is zero. Extend that representative by equivariance to the line orbit. Thus one can lift a basis of invariant classes using all but one of the line-stabilizer orbit indicators for each representative.

Only the two lines of the residual reference pair give nonzero invariant classes. On each other line the last diagonal stabilizer of \(b\) acts transitively by translations. The reference lines form one orbit and their lift stabilizer has the anchor and one nonzero orbit (arithmetic) or two square-class orbits (geometric). Use their nonzero orbit indicators, with the anchor omitted, and apply incidence. This proves the advertised kernel generators, with one or two incidence relations respectively.

They furnish an integral elimination. Choose one orbital above each lower \(H\)-orbit, using the identity for the residual reference pair, and choose the one-coordinate change orbitals above that pair, one for each nonzero line-lift class. In the old relations the first choices have coefficient one and disjoint support by lower orbit. In the incidence relations the identity has coefficient zero, and the chosen change orbitals read the one or two nonzero orbit indicators with the identity matrix. Ordering the other old pivots first gives a unimodular pivot minor. Removing these orbitals leaves an integral basis of the actual compact image. This argument applies to both groups without passing to a saturated overorder.

\subsection{The modular augmentation filtration}

Set \(k=\F_p\), \(V_k=k[X_2]\), and let \(\mathfrak a\) be the augmentation ideal of \(k[K_0]\). On the summand for a residual pair \(b_0\) the module is the regular representation of \(K_0/K_{b_0}\), with its augmentation filtration \(k[X,Y]/(X^p,Y^p)\). Two distinct residual pairs have distinct stabilizer lines \(K_{b_0}\), since a nonzero trace-zero diagonal matrix has those two eigenspaces. An off-diagonal block of a \(K_0\)-equivariant operator sends the source generator into the target invariants of the nontrivial image of \(K_{b_0}\). Those invariants are the multiples of a cyclic norm \((t-1)^{p-1}\). This follows from choosing that translation as one of the two generators of the target regular module. In particular the block has zero augmentation and shifts the filtration by at least \(p-1\).

On the same residual fibre the diagonal block is multiplication by a convolution element in \(k[K_0/K_{b_0}]\). It is fixed by the torus stabilizing an upper pair in that fibre. A determinant-one diagonal of nontrivial square ratio multiplies the two tangent coordinates by inverse nontrivial scalars, so its action on augmentation degree one has no invariants. Even in the geometric group such a ratio exists for \(p\geq5\). The convolution constant in augmentation degree zero equals \(d(T)\bmod p\), since all off-diagonal blocks have zero augmentation. Hence for every normalized linear combination \(T\) one has
\[
 (T-d(T)1)\mathfrak a^jV_k\ \subseteq\ \mathfrak a^{j+2}V_k.
\]
The filtration goes to zero in degree \(2p-1\). Its degree \(2p-2\) part is the sum of the fibre norm lines, the old functions. Products of \(p\) augmented elements vanish in the reduced sheet algebra, since the coefficient-one orbital basis embeds that reduction in \(\End_k(V_k)\).

For a product of \(p-1\) augmented elements its column at \(b\) reduces to an \(H\)-invariant old function. It lifts to an integral \(H\)-invariant old function by taking the same coefficients on lower \(H\)-orbit indicators. The orbital having that lifted column acts trivially on compact homology. Subtracting it leaves an orbital combination with all coefficients divisible by \(p\). This step proves \(\m^{p-1}=0\) in the reduction of the compact order itself. The image of the sheet augmentation span is all of \(\m\) after reduction, by the boundary character.

For sharpness use the same-residual-fibre normalized \(\PGL\)-orbital whose shifts in the two coordinates are \((r,t/r)\), \(r\in k^\times\), for fixed \(t\ne0\). The stabilizer acts by reciprocal rescalings and by exchanging the two coordinates with compatible signs, and preserves their product. This orbital is also an integral sum of geometric orbitals. Its augmented operator \(j\) has lowest term \(-tXY\) in the group algebra of the fibre. Indeed the sum of the mixed coefficients is \(\sum_{r\ne0}t=-t\), while the pure quadratic sums vanish for \(p\geq5\). Then \(j^{p-2}\) has the nonzero leading term \((-t)^{p-2}X^{p-2}Y^{p-2}\) modulo \((X^{p-1},Y^{p-1})\). In that fibre the reduction of \(U\) lies in \((X^{p-1},Y^{p-1})\), since a one-coordinate function is a norm in the other coordinate. Thus the column cannot be a sum of a column of an integral operator acting trivially on compact homology and a column divisible by \(p\). This proves \(\m^{p-2}\ne0\) in each compact order.

A nilpotent augmentation kernel with field quotient \(\F_p\) gives locality, also for the geometric order. For \(x=\lambda 1+y\) with \(y\in\m\) the scalar commutes with \(y\), so \(x^p=\lambda1\). An idempotent of the completed order reducing to zero belongs to every power of \(p\) and vanishes. For reduction one apply this to its complement. The residual boundary character thus selects \(e_\partial=1\). All rational central idempotents meet it. The quotient removing their complementary support is \(A\). The finite augmentation kernel is \(A[J]\subset A[p^2]\). A quotient retaining only a marked point or torsor has a different preservation requirement.

\subsection*{Conormal comparison}

Write \(\chi:\cR\to\Z/p^2\) for valency on the compact order. Since \(J\cap p\cR=pJ+p^2\cR\), one has
\[
 \m/\m^2=J/(J^2+pJ+p^2\cR).
\]
The row operator \(s\) satisfies \(s^2=ps\) and \(s-2p1\in J\) by \cite[Section~15]{TMC}. With \(a=s-2p1\), the identity \(a^2=-3pa-2p^2 1\) puts \(p^2 1\) in \(J^2+pJ\). Hence the \(p^2\cR\) term may be omitted. Also \(p^2J\subset J^2\), which gives the conormal bound. The resulting identification concerns the cotangent space. The whole filtered radical algebra and the order-\(p^2\) parts of the conormal require other information. At \(p=5\) the exact control gives radical dimensions \(14,13,5,1,0\) in the descended case and \(22,21,12,2,0\) in the geometric case. The corresponding conormal dimensions over \(\F_p\) are \(8\) and \(9\), respectively.

\subsection{Unramified residue extensions}

For an unramified residue field of size \(Q=p^f\), the same last-kernel fibre argument at level two has \(2f\) augmentation variables over \(\F_p\). A distinct-pair stabilizer has translation image of rank \(f\) in the target, giving degree \(f(p-1)\). The torus still has no fixed vectors in degree one. The old-column lifting therefore proves locality and the bound \(\m^{f(p-1)}=0\) in the actual compact orders with full geometric \(\PSL\) or marked arithmetic \(\PGL\) as above. The assertion of sharpness made here uses \(f=1\). The characteristic-zero weight and dimension arguments also extend with \(Q\) in place of \(p\): for nilpotents use the character of the incidence line to divide out the extension and obtain the regular additive centralizer module, and for semisimple weights use the cyclic tori. The explicit rational field formula uses \(f=1\).

\subsection{Rational factors of the boundary block}
\begin{proposition}\label{e:prop:block}
Suppose $A$ and the correspondence order $\mathscr R$ are defined over a field of characteristic zero and the boundary character gives $\mathscr R/J\simeq\Z/p^a\Z$. Let $e$ be the primitive central idempotent of $\mathscr R\otimes\Z_p$ selected by the residual character. Let $c$ be the sum of primitive rational central idempotents $c_i$ of $\mathscr R\otimes\Q$ with $c_i e\ne0$. Then the quotient
\[
 B_\partial=A/\im(1-c)
\]
by the connected image of an integral multiple of $1-c$ preserves the selected $p$-adic Tate block, $F_J$ and its marked division fibres. It is the smallest quotient by a rational central complement preserving that entire block. Its dimension is positive if $F_J\ne0$, but the quotient need not be proper.
\end{proposition}
\begin{proof}
The centre of the completed finite order is a product of complete local rings; the residual character selects one factor. Its idempotent maps to $1$ in the local ring $\Z/p^a\Z$ and acts as identity on $F_J$. The connected subvariety removed in the definition has rational Tate module $(1-c)V_pA$, and integral Tate module the intersection with $T_pA$. Since $e(1-c)=0$, exactness of the Tate-module sequence for the connected quotient gives $eT_pA\simeq eT_pB_\partial$. This yields the isomorphisms on finite kernels and division fibres. Removing any rational central factor meeting $e$ removes part of the selected rationalized Tate block, which proves the stated minimality. Descent holds over the field of definition of the algebra; if Galois stabilizes a geometric order and its character, it also fixes the selected central sum and the resulting quotient descends.
\end{proof}

The finite scheme $F_J$ is the elementary arithmetic object attached to the congruence. The connected quotient $A/JA$ is zero, since $J$ contains $p^a1$ and multiplication by $p^a$ is surjective. Proposition~\ref{e:prop:block} is a different construction: it preserves a specified block. It makes no claim of minimality among all quotients preserving just one arithmetic class.

\subsection{Comparison with existing constructions}

The little-group method is standard in representation theory over finite local rings \cite{Stasinski}. Here the permutation weights, the removal of line incidence and the rational fields of the compact commutant are specified. Hanaki's locality theorem \cite{Hanaki} concerns schemes of prime-power cardinality. The complementary-pair action at level \(p^2\) has \(p^3(p+1)/2\) sheets. The filtration above supplies locality and the sharp compact nilpotence length for this action. Chen and Salari Sharif \cite{ChenSharif} use normalized double cosets for Cartan isogenies at prime level. The compact integral quotient and its block calculation here take place at conductor \(p^2\). The occurrence and saturation inputs come from \cite{TMC}. The present theorems do not require an auxiliary-prime arithmetic Hecke algebra.

\section{Relative extensions and reduced cuspidal classes}\label{e:sec:gensplit}

Assume \cite[Theorem 15.1]{TMC} with \(p\geq5\) and residue field \(\F_p\). Thus the system has three marked branch values, primitive parabolic meridians at the first two, and geometric image \(\PSL_2(\Z/p^2\Z)\). Let
\[
 A=J(Y_2)/(\pi^*J(Y_1)+M_2^tJ(B_2)),\qquad
 L=H_1(A,\Z_p).
\]
Write \(\delta\) for the image of the difference of the two complete reduced parabolic fibres, of exact order \(p\). Let \(J_{\mathrm d}\) be the augmentation ideal in the compact image of the full determinant-invariant normalized order. If the system has a marked number-field model with arithmetic projective image \(\PGL_2(\Z/p^2\Z)\), this is its descended order.

\begin{theorem}\label{e:spl:thm:split}
The marked relative extension splits modulo \(p\) over the full determinant-invariant normalized order. In particular
\[
 \delta\in pA[J_{\mathrm d}](\overline K)
\]
for a compatible marked arithmetic model over \(K\), and the Betti statement also holds for the geometric system with the indicated invariant suborder. The result holds for both third-inertia alternatives of \cite[Proposition 15.8]{TMC}. The extension remains nonsplit modulo \(p^2\).
\end{theorem}
Write $\delta=w\bmod L$ with $w=v/p$ in the primary period lattice. Splitting modulo $p$ asks
for one $\ell\in L$ such that $J_{\rm d}(w+\ell)\subset pL$.
Equivalently we seek a single numerator $v'\equiv v\bmod pL$
with $J_{\rm d}v'\subset p^2L$. We start from the ordered path
between the lower mixed cusps of \cite[Section~15]{TMC}. See Proposition~\ref{e:prop:ob} for the common-lift criterion. Applying the sum of
the two coordinate norms, with the correction below, gives a
closed chain representing the candidate numerator. For the three
types of residual source and target pairs we compute the divided
augmented action on that same chain. The lower boundary relation
$\sigma_0-\sigma_1$ kills the residual transfer terms when needed.

Use the cellular complex in \cite[\S13.4, (13.7)]{TMC}, with the orientation of \cite[Appendix~C]{TMC}. Edges over the oriented base arc run from the second parabolic vertex to the first. Vertices are coinvariants under the two meridians and the third face boundary is \(1-a_0\) on the \(a_1a_0\)-invariants. All normalized orbital maps commute with the meridians and act on these complexes. Compact homology is the absolute edge cycles modulo faces. The saturation theorem \cite[Theorem~15.1]{TMC} identifies \(L\) with its quotient by the integral saturated compact image of the old transfer \(P=\pi^!\) and the upper line incidence. The two source maps preserve closed chains. Vertex action in the argument uses these cellular maps including ramification multiplicities. Theorem~\ref{e:thm:stabil} proves full orbital stabilization, so all operations on \(L\) are defined.

Let \(I_1=M_1^t\) denote the lower incidence on chains. In the lower parabolic vertex block \(j\), let \(d_j\) be the sum of all pair cusps and \(m_j\) its mixed cusp, and write
\[
 \sigma_j=2d_j-m_j.
\]
The common reduced-lift relation in \cite[Proposition~15.8]{TMC} is the vanishing of the reduced lift of \(\sigma_0-\sigma_1\) in \(A[p]\). Also \(\sigma_j\) is the image under \(I_1\) of the moving lower line vertex. For one moving affine line there is one pair with the fixed line, and the two orientations of each nonzero affine difference give two contributions on the other cusps.

\begin{lemma}\label{e:spl:lem:boundary}
For a lower edge chain \(q\) modulo \(p\), the upper chain \(\pi^!q\bmod p\) is closed. Its class in \(L/pL\) is the negative of the numerator of the reduced lift of \(\partial q\) in \(A[p]\). In particular it vanishes if \(\partial q\) is a multiple of \(\sigma_0-\sigma_1\) modulo \(p\).
\end{lemma}
\begin{proof}
Each upper parabolic orbit meets each edge of its lower orbit \(p\) times, giving closure. Take an integral lift of \(q\) and an upper path with boundary the reduced lift of \(\partial q\). The absolute chain \(p\widehat q-\pi^!q\) represents the numerator of that reduced-lift point by the old trace comparison in \cite[Proposition~15.8]{TMC}. Reduction gives the asserted sign. For the face relations and saturation of the sum of the two compact transfer images, see \cite[\S15, Theorem~15.1]{TMC}. If \(q\) is a closed lower chain, its transfer already belongs to the old image.
\end{proof}

\subsection*{The common numerator}

Choose an integral path in the ordered lower pair graph between the mixed cusps, placing the inertia-fixed line first at each endpoint. Such a path exists since the ordered pair graph is connected. Let \(\alpha_{ij}\) be its coefficient on \((i,j)\). Write \(g_{\{i,j\}}=\alpha_{ij}+\alpha_{ji}\) for its unordered pushdown. Thus \(\partial g=m_0-m_1\). Fix one reference lift \(a_i\) for each lower line, and set on upper pairs
\[
 y(a,b)=\alpha_{ij}\,1_{a=a_i}+\alpha_{ji}\,1_{b=a_j},
 \qquad (a,b)\ \text{over }(i,j).
\]
At each upper parabolic vertex a term whose first residual line moves visits all \(p\) lifts of that line, once per lower edge. A term with fixed first line contributes a multiple of \(p\). The ordered endpoints have first line fixed, so the sums of all the moving-first terms vanish modulo \(p\). This is the closure argument of \cite[Theorem 15.9]{TMC}. It uses residue degree one.

Let \(S\) be the sum of the two coordinate norms on each residual pair fibre. As integral sheet identities on this path one has
\[
 S y=p y+\pi^!g,\qquad \pi_*y=p g .
\]
Choose an integral closed upper chain \(x\equiv-y/2\bmod p\), using a spanning tree or the torsion-free \(H_0\) of the graph. Then \(h=\pi_*x/p\) is integral and closed downstairs. Put
\[
 z'=(S+p)x,\qquad v'=[z']\in L .
\]
By Lemma~\ref{e:spl:lem:boundary} and \(m_0-m_1\equiv 2(d_0-d_1)\) under reduced lifting, \(v'\) reduces to the numerator of \(\delta\). We prove \(j z'\) has class zero modulo \(p^2L\) for each augmented orbital \(j=T-d\,1\), \(d\) its valency. Integral products and congruences below are on edge chains. In each case \(jz'\) is divisible by \(p\) on edges. Its integral quotient is closed and we compute its class modulo \(pL\).

\subsection*{Same residual pair}

On a single residual fibre the orbital is a translation convolution. The stabilizer of a reference upper pair in \(\PGL\) makes the marginal count of each nonzero shift a constant \(r\) in either coordinate. The two constants agree by exchange. The zero shift marginal is \(d-(p-1)r\). On one-coordinate functions the augmented action is \(r\) times the coordinate norm minus \(pr\) times the original function. Applying this to \(S\) and to \(y\) gives
\[
 jS=-prS+2rP_{\mathrm{old}},\qquad
 jy\equiv r\pi^!g\pmod p,\qquad
 P_{\mathrm{old}}=\pi^!\pi_* .
\]
It follows that
\[
 jz'/p=(j-rS)x+2r\pi^!h.
\]
The first term is zero on edges modulo \(p\), and the second is an old transfer of a closed chain.

\subsection*{One shared residual line}

Let \(B_{\mathrm{sh}}\) be the lower orbital joining pairs with one common line, of valency \(2(p-1)\). Fix a target upper pair over \(\{i,j\}\) and a source residual pair \(\{i,k\}\), where \(k\notin\{i,j\}\). The lower diagonal stabilizer acts regularly on the possible third lines. The residual stabilizer of these two pairs is therefore trivial inside the pair stabilizer. The vertical part of the upper pair stabilizer fixes every lift of \(i\) and translates the lifts of \(k\) freely. For one descended orbital there is exactly one allowed lift of the common line and there are all \(p\) lifts of the other line. This description holds also with \(i,j\) exchanged. Thus \(d=p\,2(p-1)\) and, by summing each of the two marginal norms,
\[
 TS=pT+\pi^! B_{\mathrm{sh}}\pi_*.
\]
Let \(\mu_i=\sum_{k\ne i}\alpha_{ki}\), the chain from the second-line projection of the ordered path. At the target fibre, the terms of \(Ty\) whose indicator uses the common line occur \(p\) times. The other indicators sum to
\(\sum_{k\ne i,j}(\alpha_{ki}+\alpha_{kj})=\mu_i+\mu_j-g_{ij}\).
It follows that
\[
 Ty\equiv\pi^!(I_1\mu-g)\pmod p.
\]
Dividing the augmented action on \(z'\) by \(p\) gives
\[
 jz'/p=2Tx+\pi^!B_{\mathrm{sh}}h-2(p-1)Sx-dx
 \equiv\pi^!(B_{\mathrm{sh}}h-I_1\mu)\pmod p.
\]
Here the coefficient of \(g\) is \(1+(p-1)=p\). Both endpoints of \(\mu\) are moving line vertices. Hence the nonclosed lower term has boundary \(-\sigma_0+\sigma_1\), which dies by Lemma~\ref{e:spl:lem:boundary}.

\subsection*{Disjoint residual pairs}

For a fixed target lift and each disjoint source residual pair, the vertical stabilizer orbits allowed in the source are affine lines of length \(p\) with both coordinate slopes nonzero. This follows because the infinitesimal diagonal fixes only the two target residual lines. Let \(\Gamma\) be the lower orbital matrix whose entry counts the allowed lines. It is equivariant under \(\PGL_2(\F_p)\) by transport, and \(d=p\,d_0\) with \(d_0=\deg\Gamma\). A diagonal orbit sees one instance of each lift in either coordinate, giving integral identities
\[
 TS=2\pi^!\Gamma\pi_*,\qquad Ty=\pi^!\Gamma g .
\]
It follows that
\[
 jz'/p\equiv \pi^!\big(2\Gamma h-\tfrac12(\Gamma-d_0)g\big)\pmod p .
\]
On the lower parabolic vertex modules \(\Gamma d_j=d_0d_j\), since the fibres have common width and valency \(d_0\). For a fixed lower line, its stabilizer in \(\PGL_2(\F_p)\) is transitive on pairs containing it and on pairs excluding it. For the latter statement use the affine group on the other \(p\) lines, which is two-transitive. Consequently \(\Gamma I_1\) on edges is \(a I_1\) plus a multiple of the all-ones line-to-pair map, for a single scalar \(a\). The latter map is zero on vertices modulo \(p\) since all lower pair orbits at the parabolics have length \(p\). Thus \(\Gamma\sigma_j\equiv a\sigma_j\bmod p\) at both parabolics. The lower boundary in the last displayed congruence is a multiple of \(\sigma_0-\sigma_1\), as required.

\begin{proof}[Completion of the proof of Theorem~\ref{e:spl:thm:split}]
The three cases exhaust the normalized descended orbital basis. In every case the class of \(jz'/p\) is zero modulo \(pL\). The augmented basis spans \(J_{\mathrm d}\) additively. Thus \(v'/p^2\bmod L\) divides \(\delta\) in the common ideal kernel. The joint extension criterion is \cite[Theorem 15.7]{TMC}. The operator \(P_{\mathrm{old}}\) has valency \(p^2\) and acts trivially on compact homology. It gives the nonzero relative term \(-pv'\bmod p^2L\) and no correction changes it. This proves nonsplitting at the second modulus. The common reduced-lift relation used here holds whether or not the third inertia has a \(p\)-part.
\end{proof}

\subsection{The geometric correction space}

Write $R_0$ for the completed compact order and put $M=L/pL$. For $w=v/p$, Proposition~\ref{e:prop:ob} identifies the obstruction with the class of $j\mapsto jw\bmod pL$ modulo evaluations on $M$. It vanishes precisely when one $\ell\in M$ corrects all $j\in J$. The kernel of the action on compact homology has valency divisible by $p^2$, so it acts trivially on the relative extension modulo $p$. The class is therefore the pullback of this reduced extension along $R_0/J\to\F_p$. Restriction to a suborder restricts the simultaneous evaluations.

The determinant involution \(\tau\) acts on the operators. Since \(2\) is a unit, averaging commutes with the integral image and with the augmentation kernel after completion. Thus \(J_{\mathrm g}=J_+\oplus J_-\) over \(\Z_p\), with \(J_+=J_{\mathrm d}\). Set \(E_\pm=\Hom_{\Z_p}(J_\pm,M)\) and write \(\Theta_\pm:M\to E_\pm\) for evaluations. There is an exact sequence
\[
 0\longrightarrow E_-/\Theta_-(\ker\Theta_+)
 \longrightarrow (E_+\oplus E_-)/(\Theta_+,\Theta_-)(M)
 \longrightarrow E_+/\Theta_+(M)\longrightarrow0 .
\]
Indeed a class over zero on the right has a representative with first component zero, with the displayed remaining ambiguity. The intrinsic obstruction maps into this additive system, and evaluation on an additive basis gives the usual dual witness criterion. Once a descended correction has been chosen, the residual geometric obstruction is precisely the anti-invariant operator evaluation modulo \(\Theta_-(M[J_{\mathrm d}])\). This conclusion retains all possible descended corrections. It separates operator directions and does not impose a sign on the whole Galois action on \(M\).

\subsection*{Exact geometric checks}

For \(p=5\) take \(a_0=u(1)\), \(a_1=\ell(a)\) over \(\Z/25\). In the three marked systems in the table, the two primitive root groups generate the full geometric projective image. The two wild cases distinguish whether the third residual fixed line has a fixed lift. The finite matrix constructions need no arithmetic descent assumption.

\begin{center}
\begin{tabular}{ccccc}
\hline
\(a\)& third order & fixed lift when unipotent & \(\operatorname{rank}L\) & dual value\\
\hline
24&3& &208&2\\
21&25&yes&312&1\\
1&25&no&308&1\\
\hline
\end{tabular}
\end{center}

In each case a dual witness uses only the two determinant-conjugate one-coordinate row orbitals, both of valency four. In the ordering of the accompanying verification data they have indices 3 and 4; see Appendix~\ref{e:app:general-data}. The verifier uses cochains modulo 25 annihilating the faces and the closed old and line-incidence source bases, hence inducing functionals on the actual compact quotient. The sum of the two transposed augmented cochains is a vertex coboundary modulo 5. Its value on the marked numerator, divided by 5 and reduced modulo 5, is the last column. For any additional numerator correction \(5\ell\) the change in the paired value is zero modulo 25, so these certificates prove geometric nonsplitting for each supplied marking. A separate primal verifier checks the full 19-orbital lift for the determinant-invariant order. The tame and two unipotent cases test distinct local assumptions at one prime. The level-121 eight-orbital certificate remains a separate input. Uniform geometric nonsplitting is left open.

The middle marking also has the standard Legendre realization over \(\Q\). The projective \(\Gamma(2)\) meridians of the two width-two cusps are \(u(2)\) and \(\ell(-2)\). A diagonal change of frame over \(\Z/25\) gives \(u(1)\) and \(\ell(-4)\). The Legendre elliptic curve gives the projective \(25\)-torsion cover, with cyclotomic determinant by the Weil pairing. Its nonsquare determinant coset occurs over \(\Q\). Thus the middle computation applies to both orbital orders of an actual marked arithmetic model as well.

\subsection{Signed maps and the arithmetic obstruction}

Suppose the determinant action of the actual arithmetic model is the quadratic character \(\varepsilon:G_K\to\{\pm1\}\). Let \(b\in J_-\) be an anti-invariant orbital difference. On \(F_{\mathrm d}=A[J_{\mathrm d}](\overline K)\) one has
\[
 b(\sigma x)=\varepsilon(\sigma)\,\sigma(bx).
\]
If \(b'\in J_-\), then \(b'b\in J_+\) and hence \(b'bx=0\) for \(x\in F_{\mathrm d}\). This puts \(bF_{\mathrm d}\) in the common kernel of the anti-invariant operator directions. To place it in \(F_{\mathrm g}\) one also needs \(J_+bF_{\mathrm d}=0\). No general equality \(\ker(b|_{F_{\mathrm d}})=F_{\mathrm g}\) is used.

For \(E=[p]^{-1}\langle\delta\rangle\cap F_{\mathrm d}\), the image \(bE\) is killed by \(p\) because \(\delta\in F_{\mathrm g}\). The quotient \(bE/b(F_{\mathrm d}[p])\) has dimension at most one. It is a sign line when \(b\) alone obstructs killing the chosen division fibre over the descended order, since it is then identified through \(b\) with the constant marked line with the indicated twist. This gives a signed pushout of the constrained Kummer problem. To deduce rational solubility from a rational point on the pushout, one must still show that the point lifts to the original division fibre.

The constrained arithmetic class of the descended division fibre belongs to \(H^1(K,F_{\mathrm d}[p])\) from multiplication by \(p\) on \(F_{\mathrm d}\). Its image under inclusion in \(A[p]\) is the ordinary Kummer class of \(\delta\). The geometric theorem supplies an origin over \(\overline K\). Rational division requires a fixed point of the resulting affine Galois action. The \(324\)-dimensional signed target at level 121 of Section~\ref{e:sec:arithmetic} is a specialized refinement and requires actual arithmetic Frobenius for its finite-place test.

For the cusp-isogeny lattice \(L^+=L+\Z_p w\), the splitting theorem puts its conormal evaluation image \(JL^+/JL\) inside \(p(L/JL)\): change \(w\) by the common correction and then \(Jw\subset pL\). This argument supplies the vanishing of the reduced evaluation. The stronger integral equality \(JL^+=JL\) is proved for the marked example in Section~\ref{e:sec:split}.

\subsection*{Relation to the literature}

The marked compact relative extension and the ordered-path suborder are those of \cite[Theorem~15.9]{TMC}. The present proof extends that path to the whole determinant-invariant order by the shared- and disjoint-pair boundary identities. Lecouturier's higher Eisenstein elements \cite{Lecouturier} concern classical weight-two Hecke modules of prime level and recursions with auxiliary-prime Hecke operators. The present theorem concerns normalized correspondences of one finite cover and a simultaneous lift in its compact period lattice.

\subsection{Reduced cusp modules and arithmetic descent}\label{e:sec:cuspmodule}
The common lift concerns the complete-fibre class. A different argument gives annihilation of the whole reduced-lift module, whether or not its other classes admit division inside the invariant-order kernel. The relevant arithmetic permutation action is the one on normalized cusp branches, not an action assigned to complex homology paths.
We prove the geometric containment first. For the arithmetic decomposition we specialize the branch calculation of \cite[\S16 and Proposition~20.1]{RP11} to the square.

\begin{theorem}\label{e:thm:cuspmodule}
Assume the hypotheses at the prime-field square. Let $U_{\rm cusp}\subset A[p]$ be the reduced-lift image of degree-zero divisors on the two lower parabolic fibres. Then
\[
 U_{\rm cusp}\subset F_{\rm g}\subset F_{\rm d}.
\]
Suppose additionally that an actual marked arithmetic model has individually rational parabolic values, with the marked cyclotomic branch action described in Appendix~\ref{e:app:arith-input}. Write $h_0=(p-1)/2$, $D=\operatorname{im}(\overline\chi_p\bmod\{\pm1\})$, $r=|D|$, and $a=h_0/r$. If $r_0=1$ or $2$ according as the relation space in \cite[Proposition 15.8]{TMC} has dimension one or two, then as an $\F_p[G_K]$-module
\[
 U_{\rm cusp}\simeq \F_p^{1+2a-r_0}\oplus \operatorname{Aug}(\F_p[D])^{2a},\qquad
 \dim U_{\rm cusp}(K)=1+2a-r_0.
\]
Its geometric dimension is $p-1$ or $p-2$, respectively. In the first case it is a sum of $2a$ regular modules.
\end{theorem}
\begin{proof}
For a lower path $q$ with degree-zero parabolic boundary, the numerator of its reduced lift in $L/pL$ is represented, up to sign, by $\pi^!q$; this is the reduced-lift calculation of \cite[Proposition 15.8]{TMC} and Lemma~\ref{e:spl:lem:boundary}. On different residual source and target pairs the stabilizer in the last congruence kernel of the target translates at least one source coordinate nontrivially. Every vertical orbit has length $p$. Thus on old functions, which are constant on each residual fibre, off-diagonal coefficients vanish modulo $p$. The diagonal coefficient is the valency modulo $p$. Consequently $(T-\epsilon(T))\pi^!q=0\bmod p$ on edges for every normalized geometric orbital $T$. The augmented orbitals generate the ideal additively, proving the containment.

At each lower parabolic the mixed cusp $C_j$ is rational and the affine gaps form $a$ free $D$-orbits. Write $S_j$ for the sum of the gap cusps and $\sigma_j=C_j+2S_j$. Passing from $\F_p^2\oplus\F_p[D]^{2a}$ to degree zero removes one trivial constituent. By \cite[Proposition~15.8]{TMC} one then factors out $\sigma_0-\sigma_1$, or both $\sigma_0,\sigma_1$ when the third inertia has nonidentity unipotent reduction and no invariant free-line lift at the square. These $r_0$ relations are invariant, and taking invariants is exact since $p\nmid r$.
\end{proof}
If $D$ is full, in the first case the rational generators are
\[
 \delta=[\widehat{C_0+S_0-C_1-S_1}],\qquad
 \eta=[\widehat{S_0-h_0 C_0}].
\]
The second is represented modulo $p$ by $\sigma_0/2$, which has zero per-fibre degree modulo $p$ and survives the single relation. The first has nonzero per-fibre degrees $\pm(h_0+1)$; hence they are independent. In the second relation case $\eta=0$ and $\delta$ spans the rational part. The dimensions describe only the reduced-lift image. Uniform indivisibility of $\eta$ is not asserted. The marked computation in Section~\ref{e:sec:kernels} determines that intersection at $p=11$.

\section{Higher congruence levels and integral defects}\label{e:sec:higher}
\subsection{Removing the pullback and incidence images}
Let \(\mathcal O/\mathbb Z_p\) be unramified with residue cardinality \(Q\), \(p\ge5\). Consider a compatible marked projective tower with three branch values, two primitive unipotent meridians, and full geometric \(\mathrm{PSL}_2(\mathcal O/p^n)\) at the level under consideration. On unordered complementary-pair covers \(Y_i\) and line covers \(B_i\), let \(\pi:Y_n\to Y_{n-1}\), \(b:B_n\to B_{n-1}\), and \(I_i=M_i^t\). Write \(b_{n,1}:B_n\to B_1\) for reduction to the first level. Define \[
 \mathcal A_n=\pi^*J(Y_{n-1})+I_nJ(B_n),\qquad A_n=J(Y_n)/\mathcal A_n.
\] The quotient $A_n$ removes the image from the immediately preceding level and the upper incidence image. The removed image is a connected abelian subvariety. Replacing its unsaturated homology image by its saturation is necessary when taking the period lattice of this quotient.
There are two distinct indices to determine: the boundary-scalar ambiguity for operators on the rational quotient, and the index of the actual integral source image in its saturation. The former is controlled by the compact detection argument; the latter requires an integral calculation.

On compact homology the degrees and sheet counts give \begin{gather*}
 \pi_*\pi^!=Q^2,\qquad b_*b^!=Q,\\
 I_nb^!=\pi^!I_{n-1},\qquad \pi_*I_n=Q I_{n-1}b_*,\\
 M_n I_n=Q^n1-b_{n,1}^!(b_{n,1})_* .
\end{gather*} In the last equality the all-ones correspondence on sheets has vanished on compact homology. For a fixed upper line its complementary partners are all \(Q^n\) lines of distinct residual line. Two different upper lines determine one pair exactly when their residues differ. This proves the last formula with the full-fibre term before passing to compact homology.

Write \(F_H(x,y)=\pi^!x+I_ny\), \(D_H(u)=(-I_{n-1}u,b^!u)\). Rationally split \(y=b^!u+y_0\) with \(b_*y_0=0\), apply \(\pi_*\), and then use \(M_n I_n=Q^n\) on \(\ker b_*\). This proves \(\ker(F_H\otimes\mathbb Q)=\im(D_H\otimes\mathbb Q)\). The rational overlap remains the lower line Jacobian, and the image rank is \(2(g(Y_{n-1})+g(B_n)-g(B_{n-1}))\). Intermediate incidence images indexed by lower levels already factor through the immediate old term. They do not change that rational span.

For the integral defect we work throughout with the $p$-adic lattices. In residue degree one, \(b\) has degree \(p\) and is ramified at the affine parabolic orbit of width \(p^{n-1}\), whose upper width is \(p^n\). The pullback \(b^*:J(B_{n-1})\to J(B_n)\) is injective. Any nonzero element of its kernel is a \(p\)-torsion line bundle and its trivialization upstairs factors \(b\) through a connected cyclic étale cover of degree \(p\). Equality of degrees would force \(b\) to be étale. Thus \(b^!\) on homology is primitive, and the diagonal \(D_H\) is primitive by its second component. The rational kernel and this primitivity identify the exact integral kernel of \(F_H\) with \(\im D_H\).

\subsection{Compact detection and exact conductor at every level}\label{e:sec:conductor}
Let \(U_n\subset\mathbb Q[X_n]\) be the rational old-plus-incidence image on sheets, and let the order be the full integral normalized orbital stabilizer of \(U_n\). The condition is equivalent to preservation of \(\mathcal A_n\) on curves, as follows.

The last kernel of \(\mathrm{PSL}_2(\mathcal O/p^n)\to\mathrm{PSL}_2(\mathcal O/p^{n-1})\) is the additive \(\mathfrak{sl}_2(\mathbb F_Q)\). It is transitive independently in the two lift coordinates of each lower pair, so all its invariants on sheets are old. Its nonzero weights in an irreducible form a single adjoint orbit. The compact occurrence argument of \cite[Lemma~15.2]{TMC} works at the new level. A nonidentity residual projective element fixes at most a fraction \(h=1/(Q+1)\) of a weight orbit: for nilpotents use kernel lines, and for semisimple weights use fixed determinant on a trace-zero centralizing line. The third residual element is nonidentity. Its moving cycles have length at least two. For \(f>1\) each parabolic has moving cycles of length \(p\). The sum of the three invariant fractions is at most \(1/2+2/p+(5/2-2/p)/(Q+1)<1\). For \(f=1\) use \(a_j^{p^{n-1}}\), a nonzero last-layer nilpotent. A contributing nilpotent weight must fix the corresponding eigenline. A nonsplit weight cannot contribute, and a split weight with that eigenline is counted in cycles of length \(p\), giving at most \(1/(p+1)\) in either case. The sum bound is \(1/2+5/(2(p+1))<1\). The three-branch equivariant Euler characteristic is \(\dim W'-\sum_j\dim(W')^{I_j}\) on every nontrivial irreducible \(W'\). These strict bounds prove occurrence of every irreducible nontrivial on the kernel of reduction to the preceding level and its dual.

Exactness of the rational invariant-tensor functor with compact homology of the regular cover now proves compact detection as in \cite[Lemma~15.3]{TMC}. Preservation of the abelian image is equivalent to stabilizing \(U_n\), and an element of the stabilizer acts trivially on compact homology exactly when all its columns lie in \(U_n\). This reasoning uses only the rational image of the removed abelian subvariety.

Choose a reference upper lift of each level-\(n-1\) line. An integral column in \(U_n\) has the anchored expression \(c_{ij}+u_i(a)+u_j(b')\) with integral entries, with \(i,j\) complementary lower lines and \(a,b'\) their upper lifts. Summing gives \(Q^2\sum c_{ij}+Q^n\sum u_i(a)\), divisible by \(Q^2\). An upper line has \(Q^n\) complementary partners. The immediate-old operator \(\pi^!\pi_*\) acts trivially on compact homology and has valency \(Q^2\). For the chosen order let \(J_\partial=\rho(\ker\epsilon)\), denoted by \(J\) in Section~2.1. Thus the exact joint conductor is \[
 \epsilon(\ker\rho)=Q^2\mathbb Z,\qquad
 \mathscr R/J_\partial\simeq\mathbb Z/Q^2\mathbb Z,\qquad
 \mathscr T=\mathbb Z\times_{\mathbb Z/Q^2\mathbb Z}\mathscr R.
\] The formula holds for any unital normalized suborder of the stabilizer containing this old operator. In particular it holds after actual compatible descent. The theorem concerns the quotient $A_n$. Removing the pullback from a fixed initial level instead would give a different zero relation and a different compact detection problem. Locality for the nonzero compact stabilizer image follows from the next paragraph.

\subsection{Locality at compatible higher levels}
For any higher \(n\ge2\) use the full kernel of reduction to level one, a finite \(p\)-group acting transitively on each fibre over the residual pair. A last-layer diagonal subgroup in the stabilizer of an upper pair acts freely on the lifts of a different residual pair in the sense that all its orbits have size \(Q\). Thus off-diagonal fibre counts vanish modulo \(p\), and the action on coinvariants under the full kernel is scalar residual valency. All augmented operators lower the resulting finite filtration, since the augmentation ideal of a finite \(p\)-group algebra in characteristic \(p\) is nilpotent. This proves locality on sheets. The full geometric or arithmetic orbital stabilizer of the rational removed subspace is a primitive additive sublattice of the full orbital order, being defined by rational linear conditions. Its reduction embeds in the sheet-order reduction and inherits nilpotence of its augmentation kernel. Its compact image, when nonzero, also has local reduction. The exact modulus was established above; the separate obstruction to saturation is treated next.

\subsection{The defect lower bound at arbitrary prime-field levels}\label{e:sec:lowerbound}
Assume now \(Q=p\). This proof uses compact faces as well as parabolic vertex maps.

Use the cellular convention of \cite[Section~15]{TMC}. On a permutation module of edges \(V\) the compact complex is \[
 V^t\xrightarrow{1-a_0} V \xrightarrow{\partial} V_{a_0}\oplus V_{a_1},\qquad t=a_1a_0.
\] Work modulo \(p\). The source complex for \(F\) is the direct sum for \(Y_{n-1}\) and \(B_n\). The diagonal comes from \(B_{n-1}\). On edges one has the exact sequence through the middle \[
 0\longrightarrow \mathbb F_p[\mathcal B_{n-1}]
   \xrightarrow{D=(-I_{n-1},\,b^!)}
 \mathbb F_p[X_{n-1}]\oplus\mathbb F_p[\mathcal B_n]
   \xrightarrow{F=(\pi^!,\,I_n)}
 \mathbb F_p[X_n].
\] Here \(X_i,\mathcal B_i\) are pair and line sheets. For the edge kernel, an equality \(x_{ij}+y(a)+y(b')=0\) for every pair of lifts forces \(y\) to be constant on each line-lift fibre, by varying one lift with its partner held fixed. Then \(x\) is its negative lower incidence. The top class of the target is lifted by the sum of all lower pair sheets under \(\pi^!\).

At \(n=3\), choose a parabolic chart for \(u(1)\). The lower lines near its fixed residue are \([1:z]\) with \(z\in p(\mathbb Z/p^2)\). Each of the \(p-1\) nonzero values \(z=pa\) is a fixed lower line and defines a lower vertex of width one. Its upper lifts form one orbit of length \(p\) because translation sends \(z\) to \(z/(1+z)\) and \(a\ne0\). The second component \(b^!\) of \(D\) sends this lower vertex to \(p\) times the upper orbit. The first component \(I_2\) sends it to \(p^2\) times the mixed pair orbit, obtained by choosing each affine partner once. Both vanish modulo \(p\). There are \(2(p-1)\) such vertices over the two parabolics.

Take any degree-zero divisor \(d\) over \(\mathbb F_p\) supported on these vertices and choose a lower line edge path \(u\) with \(\partial u=d\). Then \(D u\) is a closed mod-\(p\) source chain and \(F D u=0\). Its class modulo the genuine compact diagonal is independent of the chosen path. This construction injects the entire degree-zero divisor space. To prove injectivity, suppose \(D(u-z)=\partial_2 w\) for a closed lower chain \(z\) and a source face \(w\). The class \(Fw\) is in the target top cycle line. Subtract its old top lift from \(w\). This leaves \(\partial_2 w\) unchanged and gives \(Fw=0\). The edge-kernel identity gives \(w=Dw_0\), and \(w_0\) is \(t\)-invariant because \(w\) is and \(D\) is injective. Thus \(w_0\) is a lower face even when \(t\) has \(p\)-power order or a \(p\)-part. Injectivity on edges gives \(u-z=\partial_2w_0\), forcing \(d=0\).

Let \(S_n=\im F_H\subset H_1(Y_n,\mathbb Z_p)\), and \(N_n\) be its saturation. The primitive compact diagonal and the rational kernel identify the mod-\(p\) relation space modulo the image of $D_H$ with \((N_n/S_n)[p]\) by the elementary divisors of the resulting injective map of lattices. Compact \(H_1\) reduces faithfully in this argument since the cellular \(H_0\) is torsion-free. We have proved \[
 \dim_{\mathbb F_p}(N_3/S_3)[p]\ \ge\ 2p-3.
\] In particular the source quotient by the diagonal image from $J(B_2)$ is only isogenous to \(\mathcal A_3\). The extra relations come from relative lower line chains whose boundary is invisible to both diagonal vertex maps. The actual saturated quotient lattice is \(H_1(Y_3,\mathbb Z_p)/N_3\).

The same proof gives a bound at any \(n\ge3\) with \(Q=p\). A lower near-fixed line with \(v_p(z)=s\) for \(1\le s\le\lfloor(n-1)/2\rfloor\) has lower width \(p^{n-1-2s}\) and upper width \(p^{n-2s}\). The line transfer coefficient is \(p\) on its single relative orbit. The incidence coefficient in any participating lower pair cusp is \(p^{2s}\), obtained by counting affine partners in that orbit with one specified lower line. There are \((p-1)p^{s-1}\) such lower line orbits at each parabolic. Hence the same diagonal classes give \[
 \dim_{\mathbb F_p}(N_n/S_n)[p]\ \ge\ 2p^{\lfloor(n-1)/2\rfloor}-3 .
\] At level $p^3$ the vertex computations verify these coefficients in a tame \(p=5\) system. The injection and bound are theoretical and require no large compact matrix.

The lower bound uses only the kernel of the map on invariant faces. To compute the full defect one must also compare the images. If \(J_e\) is the image of the edge map \(F\), the cokernel of \(F(V_1^t)\subset J_e^t\) identifies with the kernel of \(H^1(\langle t\rangle,V_0)\to H^1(\langle t\rangle,V_1)\). It is zero for tame third inertia, and the \(p\)-part can introduce additional liftability conditions. The bound alone does not determine the elementary divisors or cusp survival. The tame prime-cube refinement below gives both.

\section{Saturation at level \texorpdfstring{$p^3$}{p cubed} with tame third inertia}\label{e:sec:cubesat}

Let \(p\geq5\). Work with compatible three-branch covers of
\(\mathbf P^1\) in characteristic zero with projective image
\(G_i=\PSL_2(\mathbf Z/p^i)\) and primitive parabolic meridians \(a_0,a_1\).
Use the split-pair cover \(Y_i\) and the line cover \(B_i\). Let
\(H_i=H_1(Y_i,\Z_p)\), \(V_i=H_1(B_i,\Z_p)\), and write \(\pi,b\) for
the forgetful maps on pairs and lines. With \(I_i\) transpose incidence put
\begin{align*}
 F_i(x,y)&=\pi^!x+I_iy,& d_i(u)&=(-I_{i-1}u,b^!u),\\
 S_i&=\im F_i,& N_i&=(S_i\otimes\Qp)\cap H_i,\qquad D_i=N_i/S_i .
\end{align*}
The lattice of the connected quotient Jacobian is \(H_i/N_i\).
At level $p^3$ with tame third inertia, the quotient lattice is $H_3/N_3$, whereas the
transfer and incidence maps supply $S_3$. We first compute
the extra relations modulo $p$ after dividing out the genuine
diagonal. Their sources are lower relative paths whose boundaries
are killed by both diagonal vertex maps modulo $p$. Tameness
allows the required lifts of invariant faces. The contrast of
two upper fixed vertices excludes the additional invariant edge
class from the compact relation kernel. This determines $D_3[p]$, but not yet the exponent of $D_3$.

To determine $D_3$ itself, we divide the corresponding integral
relations by $p$ and test the resulting classes modulo
$S_3+pH_3$. This second calculation shows that these divided
classes generate the saturation over $S_3$ and have order $p$
there. We can therefore test cusp survival in the actual quotient
lattice in Section~\ref{e:sec:cubesur}.

\begin{theorem}\label{e:sat:theorem:main}
Suppose the order of \(t=a_1a_0\) in \(G_3\) is prime to \(p\).
At each parabolic use a chart with fixed residual line \([1:0]\).
Let \(\mathcal H\) consist of the \(2(p-1)\) lower line vertices
\([1:pa]\) with \(a\in\F_p^\times\), one set at each parabolic.
The degree-zero subspace of \(\F_p[\mathcal H]\) maps isomorphically
to \(D_3\) by the divided path construction below. In particular
\(D_3\simeq(\mathbf Z/p)^{2p-3}\). The nonzero elementary divisors
of \(F_3\) after taking out the image of $d_3$ are units and
\(2p-3\) copies of \(p\).
\end{theorem}

We use the overlap identities of \cite[Section 15]{TMC} in the form
recorded in Section~\ref{e:sec:higher}:
\[
 \pi_*\pi^!=p^2,\qquad b_*b^!=p,\qquad
 I_i b^!=\pi^!I_{i-1},\qquad \pi_* I_i=p I_{i-1} b_*.
\]
If \(M_i\) is incidence in the opposite direction, on compact line
homology \(M_iI_i=p^i-b_{i,1}^!(b_{i,1})_*\), where \(b_{i,1}\)
forgets to level one. The eigenvalues are \(p^i\) on the complement
of the level-one image and \(p^i-p^{i-1}\) on that image.
Hence \(I_i\) is rationally injective. Applying \(\pi_*\) to
\(F_i(x,y)=0\) and taking \(u=b_*y/p\) gives \(x=-I_{i-1}u\) and
\(y=b^!u\) rationally. The line cover \(b\) of degree \(p\) is ramified
at the affine parabolic orbit. A nonzero line bundle in \(\ker b^*\)
would have order \(p\) and factor \(b\) through the connected cyclic
\'etale cover associated to its trivialization upstairs. Equality of
degrees would make \(b\) \'etale. Thus \(b^*\) is injective, so \(b^!\)
is primitive on homology. The second component of \(d_i\) makes the
compact diagonal primitive and the whole integral kernel.

\subsection{The compact relation space modulo \texorpdfstring{\(p\)}{p}}

Edges point from the \(a_1\) vertex to the \(a_0\) vertex. For a
permutation edge module \(C\), the compact complex is
\[
 C^t\xrightarrow{\,1-a_0\,}C\xrightarrow{\,\partial\,}
 C_{a_0}\oplus C_{a_1},
 \qquad \partial(e)=([e]_{a_0},-[e]_{a_1}).
\]
It is obtained by lifting the oriented arc and filling the third
faces. The image of \(\partial\) consists of degree-zero vertex
chains with this sign convention. Since \(H_0\) is free, reduction
computes compact homology modulo \(p\).
Let \(X_i,U_i\) be pair and line sheets. Over \(k=\F_p\) put
\[
 A=k[U_2],\qquad B=k[X_2]\oplus k[U_3],\qquad C=k[X_3],
 \qquad A\xrightarrow{D}B\xrightarrow{F} C ,
\]
with \(D=(-I_2,b^!)\), \(F=(\pi^!,I_3)\). Write \(D_0,F_0\) for the
maps on vertices. On a lift \(\{a,b\}\) of a complementary pair
\(\{i,j\}\), \(F(x,y)(a,b)=x_{\{i,j\}}+y(a)+y(b)\).
Varying either lift with its partner held fixed shows \(\ker F=\im D\)
and \(D\) is injective. This holds over \(\Z_p\) too. Using values at
reference lifts and their one-coordinate differences gives integral
coefficients for every integral function in the rational span. Thus
the image on edges over \(\Z_p\) is primitive. Over \(k\) write
\(J_e=\im F\) and \(W=C/J_e\).

\begin{lemma}[Tame face test]\label{e:sat:lemma:face}
If \(t\) is tame, a class \(q\in W^{G_3}\) lifts to \(c\in C^t\).
Take \(b_q\in B\) with \(F b_q=(1-a_0)c\). Then
\[
 \Theta(q)=[\partial b_q]\in\ker(F_0)/D_0(\partial A)
\]
is well defined. There is an exact sequence
\[
 0\longrightarrow\ker D_0\cap\partial A\longrightarrow
 D_3[p]\longrightarrow\ker\Theta\longrightarrow0.
\]
For arbitrary \(b\in B\) with \(Fb\) an upper face boundary,
\(\partial b\) represents a class in \(\im\Theta\).
\end{lemma}

\begin{proof}
Averaging over \(\langle t\rangle\) gives surjections \(C^t\to W^t\)
and \(B^t\to J_e^t\). Changing \(c\) changes \(b_q\) by a source face
boundary and a chain \(D u\). Changing a lift with \(c\) fixed
only adds a chain \(D u\). If \(F b=(1-a_0)c\), then \([c]\) is fixed
by \(a_0,t\), hence by \(G_3\). Two such faces for the same \(Fb\)
differ by a constant, which lifts from the sum of the old sheets.
If \(\Theta(q)=0\), subtract \(D u\) so that \(b_q\) is closed.
If \(q=0\) for an existing cycle, invariant lifting gives
\(b=D u\) up to a source face boundary, with \(D_0\partial u=0\).

To verify that a lower relative path gives an injective class,
suppose \(D(u-z)=(1-a_0)w\) for a closed \(z\in A\) and \(w\in B^t\).
Then \(Fw\) is constant. Subtract its old top lift from \(w\).
Now \(w=D w_0\) with \(w_0\in A^t\), so \(\partial u=0\).
Finally, the primitive compact diagonal identifies the kernel of the
reduced compact map modulo the image of $d_3$ with \(D_3[p]\).
For a source cycle whose image is divisible by \(p\), the
identification sends its class to the quotient of that image by \(p\)
modulo \(S_3\).
\end{proof}

\subsection{The invariant edge class and its vertex contrast}

\begin{lemma}\label{e:sat:lemma:edge}
The space \(W^{G_3}\) is one-dimensional and \(\Theta\) is injective.
\end{lemma}
\begin{proof}
For a lower line \(i\), let \(Q_i\) be the functions on its \(p\) lifts
modulo constants. Restricting to the pair rectangles and taking
each quotient by its row and column functions gives an exact sequence
\[
 0\longrightarrow
 \bigoplus_i(k^{\mathcal J_i}/k\mathbf1)\otimes Q_i
 \longrightarrow W
 \longrightarrow \bigoplus_{\{i,j\}}Q_i\otimes Q_j
 \longrightarrow0 ,
\]
where \(\mathcal J_i\) is the set of lower partners of \(i\).
For the kernel, assign row functions to the directed pairs and
then quotient by the common row function for every partner of
a given \(i\). The sequence is equivariant.

The last kernel \(K=\ker(G_3\to G_2)\) acts by translations on the
lift coordinates. Its parameters on complementary lines are
independent, as is seen at \(0,\infty\) from the two off-diagonal
entries of a trace-zero matrix. In \(Q_i\) the translation-invariant
line is the class of the linear coordinate \(u\), since an invariant
function has constant difference under unit translation. Thus a
\(K\)-invariant mixed component on a rectangle is a multiple of
the class of \(uv\). At \(i=\infty\) use \(z=p^2u\) for its lifts
and \(x+p^2v\) for the lifts of an affine partner \(x\). Affine
translations act transitively on the partners with multiplier one
on both coordinates. A \(G_3\)-invariant class therefore has a common
mixed scalar \(\kappa\) on these rectangles. The element
\(\operatorname{diag}(1+p^2,(1+p^2)^{-1})\) fixes \(u\) and shifts
\(v\) by \(2\bar x\). For a representative with mixed term \(\kappa uv\),
its action difference has row class \(\pm 2\kappa\bar x u\) at \(i\).
For this difference to lie in \(J_e\), that row class must be
independent of the partner. Hence \(\kappa=0\). Transitivity on
lower lines eliminates the mixed components everywhere.

In the left term \(K\)-invariance places the \(Q_i\) factor in its
linear-coordinate line. At \(i=\infty\), \(u(1)\) fixes its lifts.
The coefficient function \(f\) on partners must satisfy that
\(f(x+1)-f(x)\) is constant. Thus \(f\) is a scalar times
\(\bar x\) modulo constants, giving dimension at most one.

For existence choose \(g_i\in\operatorname{SL}_2(\mathbf Z/p^3)\)
carrying \(\infty\) to a reference lift of \(i\). For a lift \(a\)
write \(g_i^{-1}a=[1:p^2u_i(a)]\), and let \(x_{ij}\in k\) be the
affine residue coordinate of \(g_i^{-1}j\). Put
\[
 q_0(a,b)=u_i(a)x_{ij}+u_j(b)x_{ji}.
\]
Upon applying \(g\in G_3\), the chart transition
\(g_{gi}^{-1}gg_i\) is upper triangular modulo \(p^2\). The coordinates
transform by \(u\mapsto h^{-2}u+r\), \(x\mapsto h^2x+s\), where
\(h\in k^\times\) and \(r,s\) depend on the line chart but not on its
partner. The difference of the products is a common lift function
plus a lower pair function, so \([q_0]\) is invariant in \(W\).
At \(\infty\) the row \(u\bar x\) is nonzero modulo a common row.

For the vertex test use \(a_0=u(\lambda)\) with \(\lambda\) a unit.
For a lower near-fixed line \([1:pa]\) choose reference lift \(pa\)
and write its upper coordinate \(z=pa+p^2u\). On mixed pairs
with affine partner \(x\) the function \(q_0\) is \(u\bar x\).
Under the inverse parabolic the two factors become
\(u+\bar\lambda a^2\) and \(\bar x-\bar\lambda\), respectively.
Thus on mixed pairs
\[
 (1-a_0)q_0=\bar\lambda u-\bar\lambda a^2(\bar x-\bar\lambda).
\]
For an affine pair with lower coordinates \(x,y\), use
\(g_x=\left(\begin{smallmatrix}x&-1\\1&0\end{smallmatrix}\right)\)
with fixed integer representatives and the corresponding chart for
\(y\). Then \(q_0=(v_y-v_x)/(\bar x-\bar y)\). Under the inverse
parabolic the top coordinates acquire carries depending only on
\(x,y\). It follows that \((1-a_0)q_0\) has a source lift with upper
line component \(\bar\lambda u\) near the fixed residue and zero
at affine lines. The other terms are old pair functions.

Take the contrast
\(\omega=\operatorname{coeff}_{[1:p^2]}-\operatorname{coeff}_{[1:0]}\)
on the upper line head vertices, extended by zero to other vertices.
The two fixed vertices have the same lower parent, so
\(\omega D_0=0\). The indicated source lift has contrast
\(\bar\lambda\) on its boundary. Replacing \(q_0\) by its tame
\(t\)-average changes it by \(F w\) for some \(w\in B\).
The lift changes by \((1-a_0)w\) and a diagonal chain. The first
has zero head projection and the second has zero contrast.
Therefore \(\omega\Theta([q_0])=\bar\lambda\ne0\).
\end{proof}

\begin{corollary}[Fixed-line test]\label{e:sat:cor:test}
If \(F b\) is a face boundary and \(\omega(\partial b)=0\),
then \(\partial b\in D_0(\partial A)\).
\end{corollary}

\subsection{Integral generators and elementary divisors}

At each parabolic the lower line vertices are one affine orbit and
the \(p\) fixed vertices \([1:pa]\). For \(a\ne0\), all \(p\) lifts of
the lower fixed vertex form a single upper orbit. The line transfer
coefficient is \(p\). Lower incidence has coefficient \(p^2\) at its
mixed pair cusp. These vertices are in \(\ker D_0\) modulo \(p\).
The lower vertex \([1:0]\) transfers to \(p\) distinct upper fixed
vertices with coefficient one at each. The lower affine line vertex
has incidence coefficient \(2\) at any affine-affine pair cusp.
The two partners at a specified affine line are the translates by
\(d\) and by \(-d\) for the unit difference \(d\) of that pair cusp.
The near-fixed vertices have no coefficient at an affine-affine pair.
Hence \(\ker D_0=k[\mathcal H]\). Lemmas~\ref{e:sat:lemma:face}
and~\ref{e:sat:lemma:edge} give \(\dim_k D_3[p]=2p-3\).

Lift a degree-zero divisor on \(\mathcal H\) to an integral
degree-zero divisor \(d\) on the same vertices, and take a lower
line chain \(u\) with \(\partial u=d\). Choose an integral source
chain \(\beta\) with \(\partial\beta=D_0d/p\), now using integral
vertex maps. The divided boundary has degree zero in each component
because the original maps have constant total multiplicity.
Define the upper compact class
\[
 n_d=-F\beta=\frac{F(Du-p\beta)}{p}\in H_3 .
\]
Here \(Du-p\beta\) is closed. Changing \(\beta\) with its boundary
fixed adds a source cycle. If \(d\) changes by \(p\partial w\), one
can use \(\beta+D w\), which has the same image under \(F\).
Thus the class is independent of the choices modulo \(S_3\).

Suppose \(n_d\) lies in \(S_3+pH_3\). Then modulo \(p\) the chain
\(F(\beta+b')\) is an upper face boundary for a closed source
chain \(b'\). The upper line component of \(\partial\beta\)
is supported on the length-\(p\) lift orbits of the nonzero
labels in \(\mathcal H\), where it has coefficients \(d\).
It has zero fixed contrast. Corollary~\ref{e:sat:cor:test} implies
\(\partial\beta\in D_0(\partial A)\) modulo \(p\). On each such
length-\(p\) orbit the image of \(D_0\) has coefficient zero
modulo \(p\) because transfer from its only lower parent has
multiplicity \(p\). Therefore \(d=0\) modulo \(p\).

Adjoining \(2p-3\) divided generators to \(S_3\) now gives a span
whose rank modulo \(p\) equals the rational rank. A unit minor
makes it primitive in \(H_3\), so it equals \(N_3\).
The divided generators are killed by \(p\) modulo \(S_3\). Equivalently, for a saturated sublattice $N\subset H$ containing $S$, one has $N\cap(S+pH)=S+pN$. The kernel of $D[p]\to H/(S+pH)$, $D=N/S$, is $D[p]\cap pD$. The independence just proved makes this kernel zero, excluding elementary divisors of valuation at least two.
This proves Theorem~\ref{e:sat:theorem:main}. If \(t\) has a \(p\)-part,
\(J_e^t/F(B^t)\) is measured by the kernel of
\(H^1(\langle t\rangle,A)\to H^1(\langle t\rangle,B)\).
The argument with \(\Theta\) then requires new liftability tests.

\subsection{The marked level-125 calculation}

The meridians \(u(1),\ell(-1)\) reduce to the certified level-\(25\)
marking. Their powers generate both root subgroups over
\(\mathbf Z/125\). Local row reduction gives the full projective
image. The product has projective order three and its residual
characteristic polynomial is irreducible at \(5\), so it has no
fixed line. An element of order three cannot fix an unordered
pair without fixing both lines. Thus all third cycles have length
three. Each parabolic pair orbit has width \(25\) at level two
and \(125\) at level three.

The exact cellular controls are
\[
\begin{array}{c|r|r|r|r}
 &\text{sheets}&\text{parabolic vertices}&\text{faces}&
       \text{compact rank}\\ \hline
 B_2&30&12&10&10\\
 Y_2&375&30&125&222\\
 B_3&150&20&50&82\\
 Y_3&9375&150&3125&6102
\end{array}
\]
The compact diagonal has rank \(10\). The compact source after
taking it out has rank \(294\) and \(H_3/N_3\) has rank \(5808\).
In particular \(\dim A_3=2904\). The exact calculation removes a
primal tree in the cycle presentation and a disjoint dual tree
in the face presentation. The primal tree gives an integral cycle
basis indexed by its complementary edges. A face potential along
the dual tree then clears those dual-tree edges with unit pivots.
The only relation between face columns is the constant potential.
The remaining \(6102\) coordinates form the compact basis. The
pair transfer sums all lifts and incidence sums the two line values
at each pair. These descriptions fix the input matrices.

The image rank modulo \(5\) is \(287\) and increases to \(294\)
when the seven divided classes are added. A single exact division
step gives a primitive basis of the rational image. The nonzero
\(5\)-primary elementary divisors are \(287\) units and seven \(5\)'s.
A separate cellular reconstruction and unit-minor checker give
the same result. The data, scripts and execution records are described in Appendix~\ref{e:app:general-data}.

\section{Survival of complete-fibre and individual cusp classes}\label{e:sec:cubesur}

Use the setting and oriented complexes of Section~\ref{e:sec:cubesat}. In particular
\(p\geq5\), the image is \(\operatorname{PSL}_2(\mathbf Z/p^i)\),
and \(a_1a_0\) has order prime to \(p\) at level three. Write
\(C_i\) for the difference of the complete reduced parabolic
fibres of \(Y_i\), with the head positive. Let \(\delta_i=[C_i]\)
in \(J(Y_i)\). The pair widths are \(p^i\) at each parabolic.
The map \(Y_3\to Y_2\) has degree \(p^2\) and the ramification
index at every parabolic preimage is \(p\). Consequently
\(\pi^*C_2=pC_3\) on divisors. The order of \(\delta_3\) before
quotienting is \(p^3\) by \cite[Theorem 10.5]{TMC}.

We use two closed numerators: one for the complete-fibre difference and another for the individual mixed-cusp class. The first test is nonvanishing in the saturated quotient; the second must also distinguish the individual class from the complete-fibre direction.
Choose integral relative chains \(\gamma_i\) with boundary \(C_i\).
Transfer sums the \(p^2\) lifts of each edge, and on vertices
its coefficients are the ramification multiplicities.
Therefore
\[
 z=p\gamma_3-\pi^!\gamma_2
\]
is an absolute cycle. Integration over a transferred path is the
dual of tracing differentials and places the period vector of
\(\pi^!\gamma_2\) in the tangent space of the old Jacobian.
Thus the Abel--Jacobi representative of the image of \(\delta_3\)
in the quotient \(A_3\) is the class of \(z/p\) with respect to
the saturated lattice \(L_3=H_3/N_3\). A change of either path
changes \(z\) by \(pH_3+\pi^!H_2\). The cusp image has order
dividing \(p\) and is nonzero exactly when \(z\notin N_3+pH_3\).

\subsection{Two vertex contrasts}

\begin{theorem}
In the stated tame residue-degree-one system the image of
\(\delta_3\) in \(A_3\) has exact order \(p\).
In the marked geometric system \(p=5\), \(a_0=u(1)\),
\(a_1=\ell(-1)\), the result is also certified by a compact
cochain modulo five.
\end{theorem}
\begin{proof}
Use \(A,B,C,D,F\) for the mod-\(p\) edge modules and maps of
Section~\ref{e:sec:cubesat}. There the saturated lattice is generated by compact
source cycles and the classes \(-F\beta\) from divided lower
line paths. Their source boundary is \(D_0d/p\) computed before
reduction, for an integral degree-zero divisor \(d\) supported
on the nonzero near-fixed lower line vertices. Its \(Y_2\)
component is a multiple of \(p\), since the lower mixed pair
incidence coefficients are \(p^2\). Its \(B_3\) component has
no coefficient at the upper fixed near-line vertices.

Suppose that \(z\in N_3+pH_3\). Since \(z\equiv-\pi^!\gamma_2\)
on edges modulo \(p\), there is a source chain
\(b=(\gamma_2,0)+b'+\beta'\) with \(Fb\) an upper face boundary.
Here \(b'\) is closed and \(\beta'\) is a combination of the
divided path corrections, with signs absorbed into their
coefficients. The contrast of \(\partial b\) between the
two upper fixed line vertices \([1:p^2]\) and \([1:0]\) at
the head is zero. By the fixed-line test of Section~\ref{e:sec:cubesat},
\(\partial b\in D_0(\partial A)\).

In the same head chart take the individual lower mixed pair cusp
\(m\) of \(\{\infty,0\}\) and the individual lower affine-affine
pair cusp \(a\) of \(\{0,1\}\). Define \(\mu=2\coeff_m-\coeff_a\)
on the lower pair head vertices and extend it by zero elsewhere.
Incidence of the lower affine orbit gives coefficient one at
\(m\) and two at \(a\). Incidence of a lower near-fixed line can
contribute to a mixed cusp only with coefficient \(p^2\),
and it contributes nothing to \(a\). Thus \(\mu D_0=0\) modulo
\(p\). Also \(\mu(\partial\beta')=0\). Both selected cusps
have coefficient one in \(C_2\), so \(\mu(\partial b)=1\).
This contradiction proves the claim. The functional uses two
individual vertex coordinates. The total lower parabolic
augmentation vanishes on the complete fibre modulo \(p\).

For the marked \(p=5\) certificate, \texttt{prime\_cube\_data.npz}
records the full numerator on oriented edges, its compact
projection, and a compact functional with value \(2\) on the
projection. The lifted edge cochain has zero sum on every
compact face and evaluates to zero on all columns of the
old and incidence images and on all seven divided generators.
Thus it annihilates \(N_3\) modulo \(5\). An independent
presentation gives value \(1\) with its own functional on the
same marked cusp numerator. The scripts and both checks are described in Appendix~\ref{e:app:general-data}.
\end{proof}

\subsection{Augmentation and the first-order test}

For a normalized orbital operator \(T\) in the rational
old-plus-incidence stabilizer, write \(\epsilon(T)\) for its
valency. The constant edge vector maps to \(\epsilon(T)\)
times itself. At either parabolic its image in coinvariants
is \(p^3\) times the reduced total fibre. The vertex lattice
is torsion-free, so that fibre is an \(\epsilon(T)\)-eigenvector.
The same correspondence identity holds for divisors. Hence
the surviving marked class is annihilated by the compact
boundary augmentation ideal \(J\). The compact conductor
\(p^2\) is the theorem of Section~\ref{e:sec:conductor}.

In the integral marked relative extension for the joint order,
the off-diagonal term of \(T\) on the lift of the marked boundary
is \((\rho(T)-\epsilon(T))z/p\). Multiplication by \(p\) makes
this a coboundary. The old operator has compact action zero and
boundary valency \(p^2\), so its off-diagonal term is \(-pz\).
This is nonzero modulo \(p^2L_3\) by the survival theorem.
Changing the relative lift changes that term by a multiple of
\(p^2\). Therefore the integral relative class has exact order
\(p\), and the marked extension modulo \(p^2\) is nonsplit.

A finite module for the geometric first-order problem is available
without listing the orbitals. The integral row sum \(S\) is the sum
of the two operators keeping one upper line and varying the other
over the lifts of its lower line. It has valency \(2p\).
It preserves incidence because on a line function its operator
there is \(p\,1+b^!b_*\). On sheets
\[
 S^2=pS+2P_{\rm old}.
\]
Its compact action \(s\) satisfies \(s^2=ps\).
The sheet action is central in the commutant. Over a splitting
field the last-kernel characters on a pair lift rectangle are
indexed by the two translation coordinates. The row eigenvalues
are \(2p,p,0\), according as the number of nonzero characters is
\(0,1,2\). Under the trace pairing with \(\mathfrak{sl}_2(\F_p)\),
these cases give the zero weight, a nonzero nilpotent, and a
nonzero determinant, respectively. Every equivariant operator
preserves the individual last-kernel weight spaces, proving the
centrality and hence centrality after quotienting.

With \(L=L_3\), let \(j=s-2p\) and \(M=L/jL\). The identity
\(j(s+p)=-2p^2\) gives \(p^2M=0\), and
\([x]\mapsto j^{-1}x\bmod L\) identifies \(M\) with the
\(p\)-primary geometric kernel of \(j\). Multiplication by \(p\) in this
identification is
\[
 \beta:M\longrightarrow L/pL,\qquad
 \beta([x])=-\tfrac12 s x\bmod p .
\]
In particular \(\ker\beta=M[p]\). Division by \(p\) inside
\(A_3[J]\) is equivalent to \(\bar z\in\beta(M[J])\).
By Proposition~\ref{e:prop:ob} the equivalent test on the saturated lattice is the vanishing of the class of $j'\mapsto j'(z/p)\bmod pL$ modulo evaluations on $L/pL$. Indeed the marked lift has period $z/p$, and operators acting trivially on compact homology have valency divisible by $p^2$. Thus this class is the pullback of the reduced relative extension along $\mathcal R/J\to\F_p$, where $\mathcal R$ is the compact image order.
Whether the prime-square ordered-path lift gives a common
solution at level $p^3$ remains open.

\subsection{The individual mixed-cusp numerator and fixed-line profiles}\label{e:subsec:individualcube}
The boundary profile and independence proved below are used in \cite[Lemma~21.1 and Theorem~21.2]{RP11}. We shall also need the profile on the saturated source for the two ideal intersections.

The complete reduced fibres used above should be distinguished from the individual mixed branches. At each primitive parabolic value $i=0,1$ write $Q_{n,i}$ for the line cusp at the exact inertia axis, and $C_{n,i}$ for the unique complementary-pair cusp consisting of that axis and an affine partner. These labels refer to normalized branches. Put $c_n=[C_{n,0}-C_{n,1}]$ and for $n\ge2$ let $x_n$ be its image in $A_n$. Write $\Delta_3$ for the image of the complete reduced fibre difference $C_3$ used in this section (thus represented by $z/p$). Choose line and pair paths $\gamma_n^{\rm line},\beta_n$ with boundaries $Q_{n,0}-Q_{n,1}$ and $C_{n,0}-C_{n,1}$, respectively. The exact normalized incidence relation is $I_n Q_{n,i}=p^n C_{n,i}$: the $p^n$ complements of the exact axis form one translation orbit. Hence
\begin{equation}\label{e:eq:individualnum}
 v_n=p^n\beta_n-I_n\gamma_n^{\rm line}
\end{equation}
is closed. Tracing holomorphic differentials to the line cover shows that the period of $I_n\gamma_n^{\rm line}$ is killed in $A_n$. Thus $v_n/p^n$ represents $x_n$ modulo $L_n$ (with projection to $L_n$ understood). In particular $p^nx_n=0$ for $n\ge2$. A change of paths changes $v_n$ by $p^n H_n+I_nV_n$. The analogous representative holds in the incidence-only quotient.

The following fixed-vertex calculation proves the individual cusp result and will also be used for the geometric augmentation obstruction. It uses only the invariant edge quotient and the divided generators already established in Section~\ref{e:sec:cubesat}.
\begin{lemma}[Affine boundary profile]\label{e:lem:affineprofile}
At level $p^3$ with tame third inertia let $k=\F_p$, $F=(\pi^!,I_3)$ be the source map on edges, and take $a_0=u(\lambda)$ in the chart of the head exact axis. Put $l_u=[1:p^2u]$, $u\in k$. If $F(f,g)=(1-a_0)c$ with $c\in k[X_3]^t$, $t=a_1a_0$, then the head upper-line boundary profile of $(f,g)$ on these vertices is an affine-linear function of $u$. Every divided source path in Section~\ref{e:sec:cubesat} has zero line boundary on this family.
\end{lemma}
\begin{proof}
The class of $c$ in the edge quotient $W$ is fixed by $t$ and $a_0$, hence by $G_3$. By Lemma~\ref{e:sat:lemma:edge} write $c=\kappa q_0+Fw$ on edges, using the generator $q_0$ constructed there. Fix an affine partner $X$ and subtract the equations at $\{l_u,X\}$ and $\{l_0,X\}$. The old-pair term and the common partner term cancel, leaving $g_{l_u}-g_{l_0}$. The difference for $F(1-a_0)w$ is zero, since the two fixed lines have the same lower parent and each is fixed by $a_0$. In the identity chart of the exact axis the difference for $q_0$ is $u\bar X$; for its translate by $a_0$ it is $u(\bar X-\bar\lambda)$. Consequently the boundary difference is $\kappa\bar\lambda u$, since each $l_u$ is a singleton inertia orbit. The divided source paths have line boundary supported over the nonzero lower slopes $pa$, $a\ne0$, by the construction in Section~\ref{e:sec:cubesat}. None lies over the exact lower axis. This proves both assertions.
\end{proof}

\begin{proposition}[Individual cusp at level $p^3$ with tame third inertia]\label{e:prop:individualcube}
In the tame prime-cube system the images of $v_3,z$ in $L_3/pL_3$ are independent. Thus $x_3$ has exact order $p^3$ and
\[
 H_{\rm cusp}=\langle x_3,\Delta_3\rangle\simeq\Z/p^3\Z\oplus\Z/p\Z.
\]
\end{proposition}
\begin{proof}
Suppose $a[v_3]+b[z]\in N_3+pH_3$ for $a,b\in k$ (lift the coefficients integrally). Represent the saturated term using closed source chains and the divided generators $-F\beta_d$ of Section~\ref{e:sec:cubesat}. Reducing the compact relation modulo $p$ gives, up to a common sign, a face relation for the image under $F$ of a source with old-pair path $b\gamma_2$, line path $a\gamma_3^{\rm line}$, and these closed and divided corrections. Its head line profile on the $l_u$ is $a\mathbf 1_{u=0}$. By Lemma~\ref{e:lem:affineprofile} it must be affine-linear. Its values at $1,2$ force the affine coefficients to vanish; its value at zero then gives $a=0$. The complete-fibre survival theorem gives $b=0$. Therefore the two order-$p$ period classes are independent. The numerator formula gives the exact order $p^3$; multiplying a possible relation by $p$ and using that order reduces the remaining relation to the two independent order-$p$ classes.
\end{proof}
The preceding individual-cusp argument supplies the input for the ideal-action theorem in the next section. It is not a second proof of saturation. In particular, the proof does not replace the saturated lattice by the actual integral image in compact homology.

\section{Correspondence actions on individual cusp classes}\label{e:sec:control}
To determine the intersection of the marked cusp subgroup with an augmentation kernel, one needs more than the action on the rational quotient. We first show that the actual integral image in compact homology is stable, then compute the action on the individual class. At level $p^3$ the boundary coefficients at the fixed lifts test this action against the entire saturated image, including the divided generators.
\subsection{The integral source image and its saturation defect}
In the full residue-degree-one setting of Section~\ref{e:sec:cubesat}, let \(C\) be the integral upper pair edge module, \(B\) the sum of the lower pair and upper line edge modules, and \(A\) the lower line edge module. Write \(D=(-I_{n-1},b^!)\) and \(F=(\pi^!,I_n)\) on edges. The kernel of \(F\) is \(D A\), and \(J_e=F B\) is the intersection of the rational old-plus-incidence sheet space with \(C\). The integral anchoring proof uses one reference lift of each lower line. Evaluation at the reference pairs and one-coordinate differences recovers the coefficients in \(F\).

\begin{proposition}\label{e:prop:stability} Every integral normalized sheet operator \(T\) stabilizing the rational old-plus-incidence space preserves the actual integral image in compact homology \(S_n\). The exact sequence \[
0\longrightarrow D_n\longrightarrow H_n/S_n\longrightarrow L_n\longrightarrow0
\] is equivariant for the full normalized orbital stabilizer. If \(n=3\) and the third inertia is tame, this stabilizer acts on \(D_3\) through its residual valency character.

\end{proposition}
\begin{proof} The operator is equivariant for \(G_n\). On the old component of \(B\), lift \(T\) by its restriction to the last-kernel invariants. This is an integral operator on the lower pair sheets in the fibre-sum basis. On the upper line component, \(TI_n\) has image in \(J_e\). Let \(H\) be the stabilizer of one upper line. For this line the image is an \(H\)-fixed element of \(J_e\). The exact sequence \(0\to A\to B\to J_e\to0\) surjects on \(H\)-fixed points at \(J_e\), since \(H^1(H,A)=0\). Indeed, the restriction of \(A\) to \(H\) is a permutation lattice, and Shapiro reduces this vanishing to \(\operatorname{Hom}(H',\mathbb Z_p)=0\) for its finite orbit stabilizers \(H'\). An invariant lift extends equivariantly to all the upper line sheets. This gives a source operator \(\widetilde T\) with \(F\widetilde T=TF\). It preserves \(D A\), where it induces a unique lower line operator \(\sigma_T\) for the chosen lift. All maps commute with the marked permutations, hence respect the face and vertex maps. The compact identity implies \(T S_n\subset S_n\), and integral preservation of \(N_n\) follows by saturation. The target actions and the exact sequence are independent of the source lift.

For the character assertion, let \(x_T,y_T\) be the two blocks lifting the upper line operator into \(B\). Write \(x_T\mathbf1=c\mathbf1\) and \(y_T\mathbf1=d\mathbf1\). The block \(x_T\) factors through upper line pushforward because the last kernel is transitive on each line lift fibre and acts trivially on the lower pair module. Therefore \(p\mid c\). From \(TI_n\mathbf1=2\epsilon(T)\mathbf1\) we get \(c+2d=2\epsilon(T)\). Applying \(\widetilde T\) to \(D\mathbf1=(-2\mathbf1,\mathbf1)\) shows \(\sigma_T\mathbf1=d\mathbf1\). In particular the valency of \(\sigma_T\) is \(\epsilon(T)\) modulo \(p\).

At level $p^3$ the diagonal vertex kernel is exactly the span of \([1:pa]\), \(a\ne0\), at each parabolic. The equivariance of \(D\) makes this span stable under \(\sigma_T\) modulo \(p\). Within the fixed residual line fibre at level two, the monodromy element \(1+pE_{21}\) in a parabolic chart translates the \(p\) labels \([1:pa]\), including \(a=0\). The restricted coefficient matrix of \(\sigma_T\) depends only on the difference of the labels. Every off-diagonal coefficient vanishes, since otherwise a nonzero label could map with nonzero coefficient to \(a=0\), outside the vertex kernel. Thus each vertex indexed by $[1:pa]$ with $a\ne0$ maps to a scalar multiple of itself. The total vertex augmentation identifies the scalar with the valency of \(\sigma_T\). This gives the residual valency action on the degree-zero marked path space and hence on \(D_3\). One can see the last compatibility on relation classes: a source cycle with image divisible by \(p\) is sent by \(\widetilde T\) to a source cycle whose divided image is the \(T\)-translate. This proves the claim.

\end{proof}
Since the compact boundary character modulo \(p\) is well defined by the exact conductor \(p^2\), the action on this tame \(D_3\) factors through the residual compact character. The boundary augmentation ideal acts by zero. The whole unsaturated quotient \(H_n/S_n\) has its full sheet stabilizer action. The compact image order on \(L_n\) need not act on that unsaturated quotient.

\subsection{An integral formula for the full determinant-invariant stabilizer}\label{e:subsec:cubemembership}
All operators in this section are on sheets unless a compact action is specified. Take $n\ge2$ and use the parent level $n-1$ in every transfer. The argument uses the prime-field hypotheses of Section~\ref{e:sec:higher} and the edge presentation of Proposition~\ref{e:prop:stability}. Put $R_n=\Z/p^n\Z$, $E_n=\Z_p[U_n]$ and $P_n=\Z_p[X_n]$, where $U_n$ and $X_n$ are the line and complementary-pair sheet sets. On the sheet modules, write $d(T)=\epsilon(T)$. For the geometric stabilizer or its determinant-invariant suborder the augmentation kernel at level $n$ means $A_n[J]$; it suffices to test the augmented operators $j_T=\rho(T)-d(T)1$. We use the notation $u=p^2x_3$, $H_{\rm cusp}=\langle x_3,\Delta_3\rangle$ at the cube.

\begin{lemma}\label{e:lem:individualfactor}
For each determinant-invariant stabilizing $T$ there is a scalar $\lambda\in\Z_p$ and an equivariant integral map $Z:E_{n-1}\to P_{n-1}$ with
\[
 TI_n=\lambda I_n+\pi^!Z b_*,\qquad \lambda\equiv d(T)\pmod p .
\]
The scalar is the action on the incidence image modulo old sheets.
\end{lemma}
\begin{proof}
The edge image $J_e$ of $F=(\pi^!,I_n):P_{n-1}\oplus E_n\to P_n$ is saturated and its kernel is the lower line module embedded by $(-I_{n-1},b^!)$ (Section~\ref{e:sec:conductor} and Proposition~\ref{e:prop:stability}). Thus $TI_n E_n\subset J_e$. To lift equivariantly for $G=\PGL_2(R_n)$, lift the image of a single line fixed by its stabilizer $H_0$. The obstruction to an $H_0$-fixed lift lies in $H^1(H_0,E_{n-1})=0$: restriction decomposes this permutation lattice into orbit modules, and Shapiro gives continuous homomorphisms from finite groups to $(\Z_p,+)$, all zero. Transport this lift on the transitive line set. This yields integral $G$-maps $X,Y$ with $TI_n=\pi^!X+I_n Y$. The reduction kernel acts transitively on each last line fibre (in an axis chart use lower unipotents of depth $n-1$) and trivially on $P_{n-1}$. Hence $X=X' b_*$ for a lower equivariant map $X'$.

The $G$-orbits on ordered pairs of lines are classified by the valuation of the determinant of primitive representatives, assigning value $n$ on the diagonal. Indeed the stabilizer of $[1:0]$ is transitive on the affine chart by translations. For a near-axis line $[1:y]$, diagonal unit ratios give every $y'$ with the same valuation. It follows that $Y_{ab}$ depends only on that valuation. Write $y_s$ for its value at depth $s$, $0\le s\le n$. Put $\lambda=y_n-y_{n-1}$. Then $Y-\lambda 1$ is constant on each product of two parent fibres, including a fibre with itself. In particular
\[
 Y=\lambda 1+b^!Y' b_*
\]
for an integral equivariant lower line operator $Y'$. The identity $I_n b^!=\pi^! I_{n-1}$ gives the assertion with $Z=X'+I_{n-1}Y'$. The incidence image modulo old is nonzero and torsion-free as a submodule of $P_n/\pi^!P_{n-1}$: a line indicator changes across its lift fibre against a fixed complementary partner. Thus the scalar is intrinsic. Finally apply the formula to the all-ones line vector. Since $I_n\mathbf 1=2\mathbf 1$ and $b_*\mathbf 1=p\mathbf 1$, it gives $2(d(T)-\lambda)\mathbf 1=p\pi^!Z\mathbf 1$, proving the congruence.
\end{proof}

\begin{lemma}\label{e:lem:individualboundary}
For the individual path numerator one has the stronger compact relation
\[
 (T-\lambda)v_n\in\pi^!H_{n-1}+p^{n-1}H_n .
\]
In particular $\rho(T)(p x_n)=\lambda(p x_n)$ and $j_T(p^{n-1}x_n)=0$.
\end{lemma}
\begin{proof}
Put $q=Z b_*\gamma_n^{\rm line}$, a lower pair edge chain. At either endpoint the line pushforward gives the single lower exact-axis vertex with coefficient $+1$ or $-1$. Its representative is a fixed sheet of the corresponding parabolic. The column of $Z$ at that sheet is invariant under that parabolic, so is constant on each lower pair orbit. All these orbits are free of width $p^{n-1}$: a pair contains an affine member in an axis chart, a translation fixing that member is trivial, and odd-order inertia cannot exchange the two members. Passing the column to vertex coinvariants therefore multiplies each orbit coefficient by $p^{n-1}$. This accounts for every vertex at both endpoints and gives $\partial q\in p^{n-1} C_0(Y_{n-1},\Z_p)$. The divided boundary has degree zero. Connectedness gives a lower edge chain $k$ with $p^{n-1}\partial k=\partial q$. Set $h=q-p^{n-1}k$, a closed lower chain. On the original upper edges,
\[
 (T-\lambda)v_n+\pi^! h
 =p^{n-1}\bigl[p(T-\lambda)\beta_n-\pi^!k\bigr].
\]
The bracket is closed since its multiple is closed and the vertex lattice is torsion-free. Passage to compact homology gives the displayed relation, already using only integral cycles transferred from the lower level. Multiplication by $p$ on the period $v_n/p^n$ gives the scalar assertion on $p x_n$. Multiplying further by $p^{n-2}$ and using Lemma~\ref{e:lem:individualfactor} and $p^n x_n=0$ proves the augmentation assertion.
\end{proof}

At the cube, the remaining line boundary of $(T-d(T))I_3\gamma_3^{\rm line}$ after factoring off the old term is $(\lambda-d(T))(Q_{3,0}-Q_{3,1})$ in the line source, hence zero modulo $p$ on all fixed lifts. Lemma~\ref{e:lem:individualboundary} supplies the actual compact relation as well. The factorization quantifies over every integral stabilizing matrix, including combinations involving different lower pairs. For orbitals supported above a common lower pair, the explicit marginal computation below also identifies this scalar.

\begin{lemma}[Row and marginal action on individual cusps]\label{e:lem:individualrow}
Let $n\ge2$ in the prime-field system, and write $S$ for the immediate row sum (Section~\ref{e:sec:cubesur}), with compact action $s$. Then
\begin{equation}\label{e:eq:individualrow}
 (s-2p)(p x_n)=-p^2x_n.
\end{equation}
For a coefficient-one determinant-invariant orbital $T$ supported above a common immediate lower pair, there is an integer $r$ such that, on the marked divisors, $T c_n=(d(T)-pr)c_n+r\widehat c_{n-1}$, where the hat denotes the operation of replacing each branch by the sum of all branches above it, each taken once, and extending linearly. In the quotient $A_n$ $(\rho(T)-d(T))(p x_n)=-rp^2x_n$.
\end{lemma}
\begin{proof}
Use the axis chart at either parabolic and represent its mixed branch by $\{[1:0],[0:1]\}$. Holding the axis fixed, the $p$ lifts of the affine partner give the same normalized mixed branch by translation. Holding the affine partner fixed, the $p$ lifts of the lower axis are $[1:p^{n-1}u]$, $u\in\F_p$, giving each distinct child of the lower zero mixed label once. Thus $S c_n=p c_n+\widehat c_{n-1}$; the unchanged input has been counted in both coordinate norms. Since $p\widehat c_{n-1}=\pi^*c_{n-1}$, multiplication by $p$ followed by the projection to $A_n$ proves \eqref{e:eq:individualrow}.

For the orbital assertion use the two lift coordinates $(u,v)$ in the rectangle above a lower pair. The diagonal stabilizer acts by $(h^{-1}u,hv)$ for $h\in\F_p^\times$ (interchanging the coordinate conventions has no effect). Thus for each nonzero $u$ there is a common count $r$ of allowed $v$; exchange gives the same marginal in the other coordinate. There are $d(T)-(p-1)r$ outputs with $u=0$. Translation normalizing the affine member to zero leaves the top slope unchanged. Applying this count to the two mixed branches gives the stated identity. On each rectangle the incoming marginal is the same, since the transpose negates both translation shifts. Consequently $TI_n=I_n((d(T)-pr)1+r b^!b_*)$ on incidence functions and the orbital preserves the old fibre sums. This also verifies stabilization. The formula follows after removing the old image.
\end{proof}
The calculation for a common lower pair alone does not cover the full stabilizer. Lemma~\ref{e:lem:individualfactor} supplies that stronger assertion without enumerating its orbitals.

\subsection{A square-class witness in the geometric order}
Write $k=\F_p$, $r=(p-1)/2$. At the reference upper line $o=[1:0]$ select the $r$ neighbours $[1:p^2s]$ with $s\in(k^\times)^2$. At a general upper line $a$, transport this set by any $g\in\PSL_2(R_3)$ with $go=a$, and call the result $D_+(a)$. An axis stabilizer represented in $\mathrm{SL}_2$ by an upper triangular matrix with diagonal $e,e^{-1}$ acts on the top slope by $s\mapsto e^{-2}s$ in $k$. This proves independence of the transport. Define $D_-(a)$ using the other coset. Each set consists of siblings of $a$ with that same immediate parent. A nonsquare-determinant projectivity interchanges the two constructions: modulo $\PSL$ one may use a diagonal representative, which scales the reference slopes by a nonsquare.

Use the column convention and set
\[
 Y_+ e_a=\sum_{a'\in D_+(a)} e_{a'},\qquad
 T_+ e_{\{a,b\}}=
 \sum_{a'\in D_+(a)} e_{\{a',b\}}
 +\sum_{b'\in D_+(b)} e_{\{a,b'\}} .
\]
The complementary condition is preserved and the formula is symmetric in the two input members. This is an integral coefficient-one union of geometric orbitals, by equivariance and the absence of repeated outputs. The column valencies of $Y_+$ and $T_+$ are $r$ and $2r$. Transitivity makes their incoming valencies equal to the same counts. The operator $T_+$ preserves old sheets, acting by $2r$ on each parent fibre sum, since each predecessor has the same parent and there are $2r$ predecessors of each target. On incidence it satisfies exactly
\[
 T_+ I_3= I_3(Y_++r1).
\]
Indeed, when summing over predecessor pairs of a target $\{a,b\}$, changing the first member contributes $(Y_+ g)_a+r g_b$ and changing the second contributes $(Y_+g)_b+r g_a$. Thus $T_+$ is in the required rational stabilizer, preserves both integral images of the source homology groups, and acts on their saturation. Define $T_-$ and $Y_-$ by changing the coset. One has $T_++T_-=S-2\,1$ since the two coordinate norms of $S$ each include the input. In particular the sum of their augmentations is $S-2p\,1$.

\begin{lemma}\label{e:lem:individualwitness}
For $j_+=T_+-2r\,1$ one has $j_+v_3\notin N_3+pH_3$ in compact homology.
\end{lemma}
\begin{proof}
On the original edges modulo $p$,
\[
 j_+v_3\equiv -I_3 (Y_+-r1)\gamma_3^{\rm line} .
\]
Suppose that its class were in $N_3+pH_3$. By the tame cube saturation theorem (Theorem~\ref{e:sat:theorem:main} and its divided generators), every element of $N_3$ is a sum of images of closed source chains and of classes $-F\beta_d$. The latter are the divided source paths indexed by degree-zero data on the two sets of lower nonzero valuation-one line vertices. Consequently a source chain with upper line part $(Y_+-r1)\gamma_3^{\rm line}$, corrected by closed source chains and a linear combination of the $\beta_d$ with arbitrary coefficients, has image a compact face boundary modulo $p$. Indeed one obtains this equality by moving the saturated terms to the left and reducing a representative of the compact homology equality. The $pH_3$ term vanishes, and the face has the form $(1-a_0)c$, $c\in k[X_3]^t$.

At the head, use the fixed lines $l_s=[1:p^2s]$. Each is a singleton inertia orbit. The source old-pair component has no line boundary, the closed source line has zero boundary, and the line boundary of every $\beta_d$ vanishes at all $l_s$: its upper support lies over the lower vertices $[1:pa]$ with $a\ne0$. The upper-line head profile is therefore, up to a common sign,
\[
 P(s)=\mathbf 1_{s\in D}-r\mathbf 1_{s=0},
\]
where $D$ is the nonzero square coset selected in the head chart. This follows by applying the vertex action to the single exact-axis head of $\gamma_3^{\rm line}$. A chart of nonsquare determinant exchanges the cosets. At the tail the same computation gives the negative profile in its marked axis chart, with the transported coset there.

Lemma~\ref{e:lem:affineprofile} applies to every source chain whose image is a compact face boundary, allowing any lower-pair source. It requires this head profile to be affine-linear on $k$. For emphasis, if $s_1,s_2$ are distinct elements of the omitted nonzero coset, the functional
\[
 f\longmapsto (s_2-s_1) f(0)-s_2 f(s_1)+s_1 f(s_2)
\]
kills every such affine profile. There exist two such elements because $p\ge5$. Its value on $P$ is $-r(s_2-s_1)\ne0$. This contradicts the compact relation with all saturation corrections included. The functional is used on the source profiles of proposed relations; the contradiction does not require extending a functional from line vertices to all upper pair sheets.
\end{proof}

\begin{theorem}[Exact intersections with the marked cusp subgroup]\label{e:thm:cubemembership}
Under the tame prime-cube hypotheses, for the determinant-invariant and geometric stabilizers, respectively, one has on geometric points
\[
 F_{\mathrm d}\cap H_{\rm cusp}=\langle u,\Delta_3\rangle=H_{\rm cusp}[p],
 \qquad F_{\mathrm g}\cap H_{\rm cusp}=\langle\Delta_3\rangle.
\]
\end{theorem}
\begin{proof}
The complete-fibre class is killed by both ideals (Section~\ref{e:sec:cubesur}). The immediate-old operator has compact augmentation $-p^2$, so any element $ax_3+b\Delta_3$ of either intersection must have $p\mid a$ by Proposition~\ref{e:prop:individualcube}. The row relation \eqref{e:eq:individualrow} then forces $p^2\mid a$. Lemma~\ref{e:lem:individualboundary} gives $u\in F_{\rm d}$, and Lemma~\ref{e:lem:individualwitness} gives $u\notin F_{\rm g}$. This proves the two equalities. The two geometric augmented operators take opposite nonzero values on $u$, since their sum is the augmented row and \eqref{e:eq:individualrow} kills $u$.
\end{proof}

\subsection{The two marked minus towers at eleven}
Use $K=\Q(\sqrt5)$, $\alpha=(\sqrt5-1)/2$ and the embeddings at $(11,\alpha-3)$ and $(11,\alpha-7)$. At each embedding the actual meridians are $u(1),\ell(-(2+\alpha))$. The lower parameter is a unit, so the two sets of powers give the elementary root groups, and the third projective order is five. Assume the marked arithmetic realization and rational parabolic values and inertia axes of Appendix~\ref{e:app:arith-input}; the two divisor classes defining $H_{\rm cusp}$ are then rational, and the preceding results give its type $(1331,11)$. The determinant square class is the quadratic cyclotomic character modulo eleven: the square class depends only on reduction modulo eleven, as every principal unit at odd $p$ is a square. It is full over $K$. Thus $F_{\rm d}$ here is the actual descended kernel. Inside $H_{\rm cusp}$ it contains two independent rational order-eleven directions, whereas the intersection with the geometric kernel is exactly the complete-fibre line. The argument applies separately to each real-multiplication embedding. The two marked torsion constructions are exchanged by the conjugation of the coefficient field (Appendix~\ref{e:app:arith-input}).

In either marking $w=\rho(j_+)u$ is a nonzero point of order eleven. Since $u$ is rational, a square-determinant arithmetic element fixes $w$ and a nonsquare one sends it to $\rho(j_-)u=-w$. The line it spans realizes the quadratic determinant character in $A_3[11]$ and the point has field of definition $K(\sqrt{-11})$. This uses only the Galois action on the operators applied to the specified rational point. The intersection theorem does not determine the full finite kernels or any division torsor. The proof is on labelled sheets and requires no numerical reconstruction at level 1331.

\section{Arithmetic source kernels and transitions in incidence quotients}\label{c:source-control}
Throughout this section we work in the compatible prime-field system ($Q=p$, $p\ge5$), with the full image and marked primitive parabolics of Section~\ref{e:sec:general}. Lattices and saturation quotients in the control sequences are taken over $\Z_p$; the homomorphisms of Jacobians are the actual geometric correspondences. Arithmetic statements additionally require their indicated marked descent.
The quotient $A_n$ removes both the old and incidence images. The connected incidence-only quotient $C_n^{\rm ab}$ removes only the latter; the norm and transfer denoted by $\nu$ and $P$ below are maps between these incidence-only quotients. The finite source kernel measures the defect before passing to $A_n$.
\subsection{The source isogeny}
The embedded diagonal on source Jacobians is
\[(-I_{n-1},b^*)J(B_{n-1}).\]
Let \[
P_n^{\rm ab}
 =\big(J(Y_{n-1})\times J(B_n)\big)/
       (-I_{n-1},b^*)J(B_{n-1}).
\] The combined map from \(P_n^{\rm ab}\) to the removed connected subvariety of \(J(Y_n)\) is an isogeny. Its \(p\)-primary geometric kernel is \(D_n\) under the period lattice identification, since the source lattice maps to \(S_n\) and the target lattice is \(N_n\). This identifies the defect independently of any polarization. If the marked covers, incidence and forgetful maps descend to a number field, the isogeny and its \(p\)-primary kernel are defined over that field. The marked level-\(125\) calculation uses only the geometric system.

\subsection{Compatible incidence quotients}
First divide out only the connected incidence image. Write \begin{gather*}
 C_n^{\rm ab}=J(Y_n)/I_nJ(B_n),\qquad R_n=\operatorname{sat}_{H_n}(I_nV_n),\\
 \Lambda_n=H_n/R_n,\qquad E_n=R_n/I_nV_n .
\end{gather*} The transfer and norm descend to \(P:C_{n-1}^{\rm ab}\to C_n^{\rm ab}\) and \(\nu:C_n^{\rm ab}\to C_{n-1}^{\rm ab}\). On lattices \(P=\pi^!\) and \(\nu=\pi_*\) in the induced quotient. This follows from \[
 \pi^! I_{n-1}=I_nb^!,\qquad
 \pi_* I_n=pI_{n-1}b_*,\qquad \nu P=p^2 .
\] Both maps respect the saturated incidence lattices by intersecting the rational image with the integral lattices. The full pair norm has connected kernel by \cite[Theorem~10.5]{TMC} and is surjective on compact homology. The descended norm is also surjective on compact homology and has connected kernel.

\subsection{The arithmetic kernel of the source isogeny}\label{e:sec:arithdefect}
For the arithmetic action on the branches we use \cite[Theorem~14.2 and \S16]{RP11}. The nonzero slope labels here carry the inverse cyclotomic action without identifying opposite signs, unlike the gap labels in Section~\ref{e:sec:cuspmodule}.

The geometric lattice defect in Theorem~\ref{e:thm:C} is the primary kernel of an isogeny onto the subvariety removed in forming $A_3$. To determine its arithmetic structure it is not enough to assign a Galois action to the complex cellular presentation. Instead, the divided paths admit a divisor realization, which makes their descent intrinsic.

\begin{theorem}\label{e:thm:arithdefect}
In addition to the tame prime-cube hypotheses, suppose that the marked tower is defined over a number field $F$, the two primitive parabolic values are individually rational, the normalized flag correspondences and degeneracy maps descend, and the projective inertia axes have the marked cyclotomic action described in Appendix~\ref{e:app:arith-input}. Write $D_3^{\rm ab}$ for the $p$-primary kernel of the source isogeny at the beginning of this section. Let $\mathcal H$ be the two sets of nonzero valuation-one lower line vertices. There is an isomorphism of finite étale Galois modules
\[
 D_3^{\rm ab}(\overline F)\simeq
 \ker\bigl(\F_p[\mathcal H]\xrightarrow{\deg}\F_p\bigr).
\]
If $h=|\operatorname{im}(\overline\chi_p:G_F\to\F_p^\times)|$, then
\[
 \dim_{\F_p}D_3^{\rm ab}(F)=\frac{2(p-1)}h-1.
\]
The isomorphism is for the primal isogeny kernel, with no Tate twist.
\end{theorem}
\begin{proof}
Represent a degree-zero residue divisor on $\mathcal H$ by an integral degree-zero divisor $d$ on those same branches. Adjusting one coefficient by a multiple of $p$ makes this possible. The diagonal divisor map $d^{\rm div}=(-I_2,b^*)$ has coefficients divisible by $p$ on these branches: the upper line has one child of multiplicity $p$, and the lower pair contribution has multiplicity $p^2$. Thus each component of $d^{\rm div}d/p$ is an integral degree-zero divisor. Changing the lift by $pe$ adds the diagonal image of $e$, and therefore the resulting class in the source abelian quotient $P_3^{\rm ab}$ is well defined and killed by $p$.

The normalized flag correspondence uses the ramification multiplicities for line pullback and degree one for geometric-point pushforward. The commuting transfer identity $I_3b^*=\pi^*I_2$ holds on these divisors; equivalently, apply the commuting edge map to a path with the given boundary. The source isogeny consequently kills the class just constructed. To prove that the resulting map is bijective, choose an integral source path $\beta$ with boundary $d^{\rm div}d/p$. Its image is the period $F\beta=-n_d$ of the divided path construction of Section~\ref{e:sec:cubesat}. In the period-lattice description of the kernel of an isogeny this is its class modulo the source image. Those $n_d$ give precisely the isomorphism with $N_3/S_3$ proved there. A path change alters it by an image source period; the common sign has no effect on bijectivity. The divisor construction, unlike the auxiliary path computation, commutes with arithmetic Galois action, including the coefficientwise integral division. This proves the asserted Galois identification.

In a chart at the actual integral inertia axis, a normalizing Galois element acts on the near-axis coordinate by $y\mapsto y/(s+by)$, with $s\equiv\chi_p(\sigma)\pmod p$. At $y=pa\bmod p^2$ this gives $a\mapsto s^{-1}a$. Changing the lift by inertia does not change the branch. Each set of $p-1$ nonzero labels therefore has $(p-1)/h$ orbits of length $h$. Invariants commute with the degree-zero kernel since $p\nmid h$; the degree map on invariant orbit sums is onto. The dimension is as claimed. The Cartier dual of the kernel is a different Galois module.
\end{proof}

\begin{corollary}\label{e:cor:minusdefect}
Under the marked arithmetic hypotheses of Appendix~\ref{e:app:arith-input}, for either of the two marked minus TTV eleven-power towers over $K=\Q(\sqrt5)$, the geometric prime-cube defect is $(\Z/11)^{19}$ and
\[
 D_3^{\rm ab}(K)\simeq\Z/11.
\]
The surviving complete-fibre class in $A_3(K)$ has exact order $11$ and is killed by the compact augmentation ideal.
\end{corollary}
\begin{proof}
We use the arithmetic realization, rational primitive parabolic values and inertia axes specified as inputs in Appendix~\ref{e:app:arith-input}; the prime-level construction is described in \cite{TiwariRM}. In this tower the third projective inertia has order five. Since $K\cap\Q(\zeta_{11})=\Q$ (the unique quadratic subfield of the latter is $\Q(\sqrt{-11})$), $h=10$. The difference of the two complete nonzero-label orbit sums represents the rational line. The assertion on $A_3$ follows separately from the survival and augmentation results of Section~\ref{e:sec:cubesur}, since the complete fibres descend. No level-$1331$ matrix computation is required for these conclusions.
\end{proof}
The first group in Corollary~\ref{e:cor:minusdefect} belongs to the source isogeny; it is not a computation of the full rational torsion of $A_3$.

\begin{corollary}[Finite-field lifting obstruction]\label{e:cor:finitefielddefect}
Suppose the source isogeny has good reduction over a finite field $k_0$ of characteristic different from $p$, with its identified étale primary kernel, and the two marked parabolic values remain individually defined. Write $q_0=|k_0|$. The $p$-primary part of the cokernel on rational points is elementary of dimension
\[
 \frac{2(p-1)}{\operatorname{ord}_{\F_p^\times}(q_0)}-1.
\]
\end{corollary}
\begin{proof}
By Proposition~\ref{w:prop:tate-kernel}, the primary part of the point cokernel is the quotient of the reduced $D_3^{\rm ab}$ by Frobenius minus one. Coinvariant and invariant dimensions coincide. On the two sets of nonzero labels the Frobenius permutation is multiplication by $q_0^{-1}$, giving the formula. Over number fields or completions the actual local connecting images must be determined; the finite-field assertion alone gives no Selmer dimension.
\end{proof}

\subsection{Integral control sequences}

\begin{proposition}[Integral control sequences]\label{e:prop:control} Put \(O_n=\operatorname{sat}_{\Lambda_n}(P\Lambda_{n-1})\) and \(K_n=\ker(\nu:\Lambda_n\to\Lambda_{n-1})\). Then \(L_n=\Lambda_n/O_n\) and \[
\begin{aligned}
0&\longrightarrow K_n\longrightarrow L_n\longrightarrow
        \Lambda_{n-1}/\nu O_n\longrightarrow0,\\
0&\longrightarrow O_n/P\Lambda_{n-1}
  \xrightarrow{\ \nu\ }\Lambda_{n-1}/p^2\Lambda_{n-1}
  \longrightarrow\Lambda_{n-1}/\nu O_n\longrightarrow0,\\
0&\longrightarrow\operatorname{coker}(E_{n-1}\xrightarrow{P}E_n)
 \longrightarrow D_n\longrightarrow O_n/P\Lambda_{n-1}\longrightarrow0 .
\end{aligned}
\] The first correction is killed by \(p^2\). On abelian varieties the canonical map from \(\ker(\nu:C_n^{\rm ab}\to C_{n-1}^{\rm ab})\) to \(A_n\) is an isogeny. The reverse map is induced by \(p^2-P\nu\) and both composites are multiplication by \(p^2\).

\end{proposition}
\begin{proof}
The identification of \(L_n\) uses \(N_n/R_n=O_n\). The equality \(\nu P=p^2\) and torsion-freeness imply \(\nu\) is injective on \(O_n\), so \(K_n\) embeds into \(L_n\). Surjectivity of \(\nu\) gives the first cokernel. Also \(\nu(P\Lambda_{n-1})=p^2\Lambda_{n-1}\), giving the second exact sequence. For the third, the rational overlap theorem, or application of \(\pi_*\) to the rational incidence intersection, gives \[
 S_n\cap R_n=I_n V_n+\pi^!R_{n-1}.
\] The quotient by this intersection supplies the left term and projection to \(\Lambda_n\) gives the right term. The reverse isogeny assertion follows because \(p^2-P\nu\) vanishes on \(\operatorname{im}P\) and has image in \(\ker \nu\). Both composites can be checked on a point or on its period lattice.

\end{proof}
\begin{corollary}\label{e:cor:controlsmith}
If $O_n/P\Lambda_{n-1}$ has $a$ elementary divisors of order $p$ and $b$ of order $p^2$, and $r=\operatorname{rank}\Lambda_{n-1}$, then
\[
 \operatorname{coker}(K_n\longrightarrow L_n)
 \simeq (\Z/p^2)^{r-a-b}\oplus(\Z/p)^a.
\]
\end{corollary}
\begin{proof}
Use the second exact sequence and Smith form for $p^2\Lambda_{n-1}\subset\nu O_n\subset\Lambda_{n-1}$. In a basis diagonalizing the middle lattice, the $a$ factors of order $p$ in $\nu O_n/p^2\Lambda_{n-1}$ contribute $p$ to the quotient, the $b$ factors of order $p^2$ contribute nothing, and the other $r-a-b$ contribute $p^2$.
\end{proof}
For the level-$125$ marking of Section~\ref{e:sec:cubesat} the incidence-only saturation tests give \[
 E_2=0,\qquad E_3\simeq\mathbb Z/5,\qquad
 O_3/P\Lambda_2\simeq(\mathbb Z/5)^6,\qquad \operatorname{rank}\Lambda_2=212.
\] The incidence matrix at level two has rank \(10\) modulo five. At level three it has rank \(81\) modulo five and rational rank \(82\). Dividing one explicit integral kernel numerator by five gives an enlarged matrix with a unit minor of size \(82\), so there is precisely one elementary divisor of valuation one. These are incidence-only calculations in the full compact lattices. For the first control sequence, a six-dimensional subspace of the \(5\)-torsion of \(\Lambda_2/25\Lambda_2\) is removed. A basis change modulo five and lifting it over \(\mathbb Z_5\) give \[
 \operatorname{coker}(K_3\to L_3)
 \simeq(\mathbb Z/25)^{206}\oplus(\mathbb Z/5)^6 .
\] The finite correction in the transition sequence thus measures a different map from \(D_3\). The verification data described in Appendix~\ref{e:app:general-data} include the incidence numerator, the divided column and the pivot rows.

\subsection{Equivariance and descent of the transition maps}
For the full sheet restriction, the last-kernel invariants of the upper pair lattice are the fibre sums. A \(G_n\)-equivariant matrix restricts to them integrally and gives a lower matrix. This defines a unital ring homomorphism preserving valency. On rational sheets, the product of transfer and norm divided by \(p^2\) is the last-kernel averaging projector. Commutation with this projector proves the norm intertwining identity, which is integral because both maps in the identity are integral. Transfer intertwines by definition. Each edge map commutes with the marked permutations and carries invariant faces to invariant faces. Thus the same relations hold in compact and relative homology. The relative sequence has quotient the degree-zero parabolic vertex lattice, on which the boundary maps have the stated coefficients.

For the incidence transition, a normalized integral pair operator preserving the rational line-incidence space acts there through a unique line operator integral over $\Z_p$. On sheets \(I_n y\) has entries \(y_i+y_j\). Three lines with distinct residual lines give \(2y_i=(y_i+y_j)+(y_i+y_k)-(y_j+y_k)\). Since $p$ is odd, division by two proves $p$-adic primitivity and integral recovery over $\Z_p$. The restrictions on the pair and line fibre sums are compatible with incidence by \(I_nb^!=\pi^!I_{n-1}\), so this suborder restricts to the same kind of suborder downstairs. It supplies correspondence equivariance for the connected incidence quotients. Proposition~\ref{e:prop:stability} concerns their \emph{combined} old-plus-incidence image.

The localization at $p$ is necessary for this sheet assertion. At level one, take the equivariant pair matrix $T$ whose row at $\{0,\infty\}$ selects the distinct unordered pairs $\{a,-a\}$ with $a\in\F_p^\times$. The row is invariant under the stabilizer of $\{0,\infty\}$, including scalings and inversion, and thus extends equivariantly under $\PGL_2(\F_p)$. Every nonendpoint occurs once. Writing $\mathbf J$ for an all-ones matrix of the appropriate size and $1$ for the identity on lines, we obtain
\[
 TI_1=\mathbf J-I_1=I_1(\tfrac12\mathbf J-1).
\]
The rational injectivity of $I_1$ makes the half-integral line operator unique. At level two, the integral operator $\pi^!T\pi_*$ induces $p\,b^!(\tfrac12\mathbf J-1)b_*$ on lines, by the incidence identities above. Its entries are still half-integral off the parent diagonal, since $p$ is odd. It lies in the determinant-invariant stabilizer. The all-ones term factors through the genus-zero base on compact Jacobians. This counterexample is to unrestricted integral recovery on sheets, not to preservation of the connected incidence image or the $p$-adic control sequences.

The candidate norm to $A_{n-1}$ has nonzero restriction to the old subvariety whenever \(A_{n-1}\ne0\), by \(\nu P=p^2\). Also the upper pair old operator becomes \(p^2\) times the lower identity on restriction of sheets, although it vanishes on the homology lattice of $A_n$. Thus restriction of sheets cannot induce this transition on the compact orders acting on these quotients. The integral system used here consists of the connected incidence quotients with \(P,\nu\), and the relative lattices with their boundary maps. The stepwise exact sequences record the saturation corrections needed for a future control theorem.

\subsection{Compatible mixed-cusp classes in the arithmetic tower}\label{e:sec:mixed}
The complete-fibre class and the individual mixed-cusp differences have different behaviour under the control maps. The individual classes $c_n=[C_{n,0}-C_{n,1}]$ on the two minus TTV towers are nontorsion and primitive at $11$ under the marked arithmetic hypotheses, by the prime-level primitivity input from \cite[Theorems~3.3--3.4, Corollary~11.2 and \S19.6]{RP11} and the coefficient-one pushforward in the proof of Proposition~\ref{e:prop:mixedsys}. This does not contradict the finite order of the complete reduced-fibre difference, nor imply that their images in the incidence quotients are nontorsion.
\par The following proposition supplies the order assertion used in \cite[Theorem~14.1 and \S17]{RP11}. The normalized flag identity in Section~\ref{e:subsec:individualcube} applies at every level. The exact axis has a single orbit of $p^n$ complementary partners, so the flag has index $p^n$ over the axis and maps with degree one to the mixed branch.

\begin{proposition}[Exact individual cusp order]\label{e:prop:mixedsys}
In the general prime-field system with full image, two primitive parabolics and $p\ge5$, let $C_n^{\rm ab}=J(Y_n)/I_nJ(B_n)$ and $y_n$ be the image of $c_n$. No tameness assumption on third inertia relative to $p$ is needed. Then
\[
 \operatorname{ord}(y_n)=p^n,\qquad \nu(y_{n+1})=y_n,
 \qquad \varprojlim_\nu\langle y_n\rangle\simeq\Z_p.
\]
Under the actual marked arithmetic hypotheses with individually rational parabolic values the points and transitions are defined over the ground field. This applies at both minus TTV markings at eleven under the hypotheses of Appendix~\ref{e:app:arith-input}.
\end{proposition}
\begin{proof}
We use a fixed-line cocycle argument, which requires no saturation assertion at arbitrary levels. Over $D=\Z/p^r\Z$ the edge incidence $I_n:D[U_n]\to D[X_n]$ is split injective as a module map: for three lines with distinct residual lines, $2g_l=(I_ng)_{\{l,m\}}+(I_ng)_{\{l,s\}}-(I_ng)_{\{m,s\}}$. If $I_nb=(1-a_0)f$ for $f\in D[X_n]^t$, its class modulo incidence is fixed by $a_0,t$, hence by $G_n$. For each $g\in G_n$ there is a unique $b_g$ with $I_nb_g=(1-g)f$. These satisfy $b_{gh}=b_g+g b_h$. Evaluation at the exact fixed line $l$ of $a_0$ restricts to an additive homomorphism on its stabilizer. In a chart at $l$, conjugation by $\operatorname{diag}(2,2^{-1})$ sends $a_0$ to its fourth power. Since 3 is a unit in $D$, the value on $a_0$ is zero. Thus the head boundary coefficient of $b=b_{a_0}$ at the exact axis is zero. This proof starts with the actual invariant face witness; no averaging is needed.

Let $R_n^{\rm sat}=\operatorname{sat}_{H_n}(I_nV_n)$. The numerator \eqref{e:eq:individualnum} also represents $y_n$ in $H_n/R_n^{\rm sat}$. Suppose $[v_n]=s+ph$ with $s\in R_n^{\rm sat}$. Clear saturation by $p^m$ so that $p^m s=I_n[z]$ for a closed line chain $z$. With a closed representative of $h$, reduce the resulting compact relation modulo $p^{m+1}$. The term $p^{m+n}\beta_n$ vanishes, leaving, up to sign, the incidence of $p^m\gamma_n^{\rm line}+z$ equal to a face boundary with $t$-invariant witness. Its exact-axis head boundary is $p^m\ne0$ in $\Z/p^{m+1}\Z$, contradicting the preceding argument. Hence $v_n\notin R_n^{\rm sat}+pH_n$ and the order is exactly $p^n$. This includes level one, where the same normalized incidence and path conventions apply directly.

The zero mixed branches reduce to their corresponding lower branches with geometric pushforward coefficient one. Under the marked arithmetic hypotheses they are rational by invariance of the exact axis and its unique mixed orbit under the local normalizer. The maps descend by the incidence identities of this section, so the norm takes $y_{n+1}$ to $y_n$. Identifying each cyclic group with $\Z/p^n\Z$ by its specified generator gives the reduction system and its inverse limit. The proof is independent of the tame prime-cube result.
\end{proof}
The norm maps give an inverse system on the specified cyclic subgroups (or one may use the full rational primary torsion as an ambient system). There is no assertion that every point of $C_{n+1}^{\rm ab}[p^{n+1}]$ maps to $C_n^{\rm ab}[p^n]$. The norm system varies its abelian variety; it is not an arithmetic corestriction system on a fixed abelian target. In particular, the bounded-field obstruction to fixed-target traces in Section~\ref{w:sec:tower-comparison} continues to apply in its stated setting. The nonzero compatible system here is a different phenomenon from the complete-fibre cyclic groups, whose geometric pushforward multiplies the lower complete-fibre generator by $p$ in residue degree one and has zero inverse limit. Neither construction supplies a Heegner-point Euler system.

For comparison, the arithmetic trace of a matched nonzero mixed child difference $r_{n+1}$ over the two rational parabolic values (with full mod-$p$ cyclotomic image) satisfies $\operatorname{Tr}_{F(\zeta_p)/F}(r_{n+1})=\widehat c_n-c_{n+1}$ on the upper Jacobian: the nonzero labels form the cyclotomic orbit, and their sum is the complete lifted mixed-fibre difference minus its zero label (Appendix~\ref{e:app:arith-input}). Thus on the incidence quotients $P y_n=p(y_{n+1}+\operatorname{Tr}(\bar r_{n+1}))$, since $\pi^*c_n=p\widehat c_n$ on the marked divisors. The field trace is on one upper variety; it is not the geometric norm $\nu$. Restricted cyclotomic image requires the actual orbit sums. These distinctions are essential when seeking arithmetic norm relations: Kummer corestriction transports a field-trace relation on fixed coefficients, not a geometric transition between distinct Jacobians.

\section{The marked prime-square quotient at eleven}\label{e:sec:mark}
We return to the split-pair cover at level $121$ over $K=\Q(\sqrt5)$, at the minus marking $(11,\alpha-3)$ with $\alpha=(\sqrt5-1)/2$. Here $A$ is the quotient $A_2$. We ask three separate questions: the exact types of the two geometric augmentation kernels, the membership of the marked rational cusp classes, and their divisibility in the kernels. The primal lattice calculations below are used together with the dual tests.
\begin{theorem}[Marked fixed-level arithmetic invariants]\label{e:thm:main}
Let $A$, $\delta$ and $\eta$ be the quotient and rational cusp classes defined below. Let $\Jd$ and $\Jg$ be the compact augmentation ideals of the full descended and full geometric normalized orders, and put $\Fd=A[\Jd]$, $\Fg=A[\Jg]$. Then:
\begin{enumerate}
\item Both orders have exact boundary--compact congruence modulus $121$. The subgroup $C=\langle\delta,\eta\rangle\simeq(\Z/11)^2$ lies in $\Fg(K)\subset\Fd(K)$.
\item Over $\Kbar$,
\begin{equation*}
\Fd\simeq(\Z/11)^{1071}\oplus(\Z/121)^9,\qquad
\Fg\simeq(\Z/11)^{564}.
\end{equation*}
The intersection $C\cap 11\Fd(\Kbar)$ is $\langle\delta\rangle$. In particular the marked relative extension splits modulo $11$ for the descended order and not for the geometric order.
\item With $L=T_{11}A$ in its marked Betti realization and $L^+$ the lattice of $A/\langle\delta\rangle$, one has $\Jd L^+=\Jd L$ and
\begin{equation*}
 L/\Jd L\simeq(\Z/11)^{1039}\oplus(\Z/121)^8.
\end{equation*}
The corresponding quotient for $L^+$ has one additional cyclic summand of order $11$.
\item The rank-$65$ descended compact order is commutative and has a single $11$-adic block. Its rational algebra has eight field factors, all in the support of this block. The quotient attached to the boundary block is therefore $A$ itself.
\item The arithmetic involution quotient $A^-_\iota$ has dimension $1940$ and preserves the rational-division problem for $\delta$. The marked torsor is soluble at both real places (with $11^{539}$ points at the chosen embedding). A signed $324$-dimensional subquotient gives a sufficient test for a finite-place obstruction. Rational division over $K$ remains open.
\end{enumerate}
\end{theorem}

In Sections~\ref{e:sec:mark}--\ref{e:sec:support}, $A=A_2$, $\delta=\Delta_2$, and the symbols $F_{\rm d},F_{\rm g}$ refer to this marked square. Put $K=\Q(\sqrt5)$, $\alpha=(\sqrt5-1)/2$, $\mathfrak p_1=(11,\alpha-3)$, and $p=11$. The minus TTV system is obtained from the genus-two RM family
\begin{equation}\label{e:eq:family}
 C_T:\quad Y^2=X^5-5X^3+5X+2-4T.
\end{equation}
We use the marked projective torsion covers of \cite{TTV,TiwariRM,TMC}. The Hensel root is $\alpha\equiv36\pmod {121}$. In the convention of \cite[\S12]{TMC}, the two geometric meridians on the upper pair sheets are
\begin{equation}\label{e:eq:mer}
 a_0=\begin{pmatrix}1&1\\0&1\end{pmatrix},\qquad
 a_1=\begin{pmatrix}1&0\\83&1\end{pmatrix}.
\end{equation}
They generate the elementary root groups since $83$ is a unit, and the geometric projective image is full $\PSL_2(\Z/121)$. The third inertia has order five. The arithmetic determinant square class is $\eps=\ch^5$, where $\ch$ is the mod-$11$ cyclotomic character. It is nontrivial since $K\cap\Q(\zeta_{11})=\Q$; hence the arithmetic projective image is $\PGL_2(\Z/121)$. The constant field of the projective frame system is $K'=K(\sqrt{-11})$. In particular the descended orbitals are exactly the determinant-square-class orbit sums of geometric orbitals, with coefficient one on each component.
\par To fix the marking, take the rotation for which $\zeta_5+\zeta_5^{-1}=\alpha$. On the auxiliary cover the symmetric rotation has eigenvalues $\alpha,-1-\alpha$ on the two differentials. At infinity the substitution $T=t^{-10}$, $X=t^{-2}u$, $Y=t^{-5}v$ gives the limiting curve $v^2=u^5-4$. The deck generator acts by $(u,v)\mapsto(\zeta_5u,-v)$ for the generator $t\mapsto e^{\pi i/5}t$ and $\zeta_5=e^{2\pi i/5}$, with the convention of \cite[(11.1), \S12]{TMC}. On the marked constituent the product trace is $-\alpha$. Writing the two unipotents as $1+N_i$ therefore gives $\operatorname{tr}(N_0N_1)=-2-\alpha$, a unit. For a primitive generator $e$ of the second axis, $(N_0e,e)$ gives the displayed matrices. Self-adjoint real multiplication splits the polarized Tate module orthogonally at eleven, so the determinant on either rank-two summand is the cyclotomic multiplier. See also \cite[\S19.1]{RP11}.

\subsection{Compact lattice}
At modulus $m=11,121$ label lines by $[x:1]$ for $0\leq x<m$, followed by $[1:11j]$ for $0\leq j<m/11$. Use lexicographic pairs of labels with distinct reductions (at the lower level, all distinct pairs). The upper reference pair is $(0,121)$, the lower one $(0,11)$. Edges are sheets on the oriented interval from the $a_1$ to the $a_0$ cusp. The vertex map $D_1$ sends an edge to its $a_0$-vertex minus its $a_1$-vertex. A face is an orbit of $a_1a_0$ with boundary $(1-a_0)$ times its orbit sum; write the face map as $D_2$. The line complexes use the same rules.
\begin{center}
\begin{tabular}{lrrrr}
\toprule
Complex & Edges & Vertices at each & Faces & $H_1$ rank\\
\midrule
$Y_1$ & 66 & 6 & 14 & 42\\
$Y_2$ & 7986 & 66 & 1598 & 6258\\
$B_1$ & 12 & 2 & 4 & 6\\
$B_2$ & 132 & 12 & 28 & 82\\
\bottomrule
\end{tabular}
\end{center}
Old transfer pulls an edge coefficient back by $\pi$; line transfer sends a line vector to the sum of its two values on a pair. Their compact intersection has rank six, by $M_2^tb^*=\pi^*M_1^t$ and \cite[Theorem~15.1]{TMC}. The combined image has rank $42+82-6=118$ and is saturated at $11$. A unit minor of this rank is recorded in the marked certificates. With $Z_1=\ker D_1$ and $\mathcal F$ the two transfers on source cycles, the lattice is
\begin{equation}\label{e:eq:lattice}
 L=Z_1/(\im D_2+\im\mathcal F)\quad\text{over }\Zeleven,
 \qquad\rank L=6140.
\end{equation}
Thus $\dim A=3070$. A primal spanning tree gives closed edge representatives; a disjoint dual tree clears a unit face minor; the final transfer pivots give the quotient coordinates. All divisions by $11$ in computations below use the corresponding higher precision on this torsion-free lattice.

\subsection{Two rational classes obtained by reduced lifting}
We specialize \cite[Proposition~20.1 and (20.1)]{RP11}. The two generators below use the same ordering of the parabolic values.

At each parabolic value $i=0,1$ the lower unordered-pair fibre has a unique rational mixed cusp $C_i$ and a sum $S_i$ of five further branches, forming a regular orbit over $K(\zeta_{11}+\zeta_{11}^{-1})$. Write $\widehat D$ for reduced lifting of a lower divisor to the upper cusps. Since $\pi^*D=11\widehat D$ on these fibres, its image in $A$ is killed by $11$. The reduced-lift map on the eleven-dimensional lower degree-zero cusp space over $\Feleven$ has the sole relation
\[
 (C_0+2S_0)-(C_1+2S_1)
\]
by \cite[Proposition~15.8]{TMC} (third inertia of order five). Its image $U_{\rm cusp}$ has dimension ten. The rational subspace before taking the relation has dimension three, and invariants are exact under the order-five Galois group. Hence $U_{\rm cusp}(K)$ has dimension two, generated by
\begin{equation}\label{e:eq:cusps}
 \delta=[\widehat{C_0+S_0-C_1-S_1}]_A,\qquad
 \eta=[\widehat{S_0-5C_0}]_A.
\end{equation}
The second generator is $\tfrac12(C_0+2S_0)$ before reduced lifting, modulo $11$. Its degrees in the two fibres are zero modulo $11$, whereas those of the first are $(6,-6)$. The relation has per-fibre degrees zero; the two classes are independent. Equivalently two explicit compact cochains evaluate the two numerators with matrix $\left(\begin{smallmatrix}5&6\\0&1\end{smallmatrix}\right)$ modulo $11$. For the first numerator use the closed chain $z=11\gamma_2-\pi^!\gamma_1$, where the arcs have the prescribed complete-fibre boundaries, and put $v=[z]$. Then $\delta=v/11\bmod L$.

\subsection{Orbital orders and the arithmetic action}
The stabilizer of the reference pair is monomial. In the arithmetic group its maps are $x\mapsto ux$ and $x\mapsto u/x$, with $u\in(\Z/121)^\times$. In the geometric group the respective conditions are that $u$ and $-u$ be squares. Its orbits give the columns of normalized orbitals at the reference source; transport by simultaneous action reconstructs all columns. The coefficient of $T_i$ in target row $y$, source column $x$ is one on its orbital and zero otherwise. Let $j_i=\rho(T_i-\epsilon(T_i)1)$, where $\epsilon$ is the full valency. These elements span the corresponding compact augmentation ideal additively. The anchored sheet quotient gives the following integral ranks:
\begin{center}
\begin{tabular}{lrrr}
\toprule
Order & Orbitals & Kernel rank & Compact rank\\
\midrule
Geometric & 117 & 12 & 105\\
Descended & 73 & 8 & 65\\
\bottomrule
\end{tabular}
\end{center}
Theorem~\ref{e:thm:stabil} gives stability of both orders; the anchored test is an additional check on the actual marking. The old operator $P_{\rm old}$ has valency $121$ and zero compact action, so $121\cdot1$ belongs to both ideals. Equation~\eqref{e:eq:cong} holds with $Q=11$ for both. The common geometric kernel $\Fg$ descends as a finite subgroup scheme, since Galois preserves the ideal even though its individual geometric generators need not be defined over $K$. Both $\Fd$ and $\Fg$ are finite étale over $K$ and $\Fg\subset\Fd\subset A[121]$.

\subsection{Relative splitting and evaluation on the homology lattice}\label{e:sec:split}
\begin{theorem}\label{e:thm:split}
For the marked system of Section~\ref{e:sec:mark}, $\delta\in11\Fd(\Kbar)$ but $\delta\notin11\Fg(\Kbar)$. Both $\delta$ and $\eta$ are annihilated by $\Jg$ (and hence by $\Jd$). The full descended evaluation $\Jd L^+/\Jd L$ is zero.
\end{theorem}
\begin{proof}
We give the certificate argument, in which every equality is in the lattice \eqref{e:eq:lattice} or in a specified integral edge presentation. Let $s=\rho(S_{\rm row})$ be the row operator of \cite[Section~15]{TMC}, with $s^2=11s$. In the ordered lower-pair graph choose the tree path from the ordered mixed $a_1$-vertex to the ordered mixed $a_0$-vertex, placing the inertia-fixed line first at both ends. Write $\alpha_{ij}$ for its coefficients. On an upper pair $\{a,b\}$ over $\{i,j\}$ form the indicator $y$ with contributions $\alpha_{ij}$ if $a$ is the reference lift of $i$ and $\alpha_{ji}$ if $b$ is the reference lift of $j$. The ordered-path calculation in the proof of \cite[Theorem~15.9]{TMC} gives closure modulo $11$ and the old-transfer identity. Lift $-y/2$ to a closed integral chain $x$ using the tree. Set $z'=(S_{\rm row}+11)x$ (363 nonzero edge coefficients in the recorded representative).

The relative-lift verification data (Appendix~\ref{e:app:lift-data}) record a closed correction $h$ and source/face relations verifying
\begin{align}
 z'-z-11h&\equiv D_2 f+\mathcal F(t)\pmod {121C_1},\label{e:eq:lift1}\\
 j_i z'&\equiv D_2 f_i+\mathcal F(t_i)\pmod {121C_1}\label{e:eq:lift2}
\end{align}
for all 73 descended orbitals (in the second line the notation $j_i$ denotes the augmented sheet action). Every term is closed, so a congruence modulo $121C_1$ of closed chains is one modulo $121Z_1$. It follows that $v'=[z']\equiv v\pmod {11L}$ and $\Jd v'\subset121L$. The point $v'/121\bmod L$ therefore divides $\delta$ and has exact order $121$. This also gives the finite row criterion: $L/(s-22)L$ is killed by $121$, and $[x]\mapsto sx\bmod11L$ has kernel the subgroup killed by $11$, using $(s-22)(s+11)=-2\cdot121$. The common lift is compatible with the full descended ideal, not only the four-generator suborder.

For the negative geometric certificate the following eight zero-based orbital indices are ordered by first occurrence of the stabilizer orbit at the reference source. The certificate contains a compact cochain $a_i$ modulo $121$ for each row.
\begin{center}
\begin{tabular}{rrrr}
\toprule
Index & Valency & Target pair & $a_i(j_i z')\bmod121$\\
\midrule
3 & 10 & $(0,122)$ & 55\\
4 & 10 & $(0,123)$ & 44\\
103 & 5 & $(11,123)$ & 44\\
107 & 5 & $(11,127)$ & 66\\
108 & 5 & $(11,128)$ & 88\\
109 & 5 & $(11,129)$ & 33\\
111 & 5 & $(11,131)$ & 110\\
112 & 5 & $(22,122)$ & 66\\
\bottomrule
\end{tabular}
\end{center}
The cochains kill all faces and their pullbacks to the two sources are vertex coboundaries. The sum $W=\sum_i j_i^ta_i$ is a vertex coboundary modulo $11$; its evaluation on $z$ (and on $z'$) is $22$ modulo $121$. The eight displayed residues also sum to $22$ modulo $121$. Thus for every closed $h_0$,
\[
 \sum_i a_i(j_i(z+11h_0))\equiv22\pmod{121}.
\]
No simultaneous geometric lift can exist. All eight witness orbitals join upper lifts of the same residual pair. This explains how a geometric obstruction can disappear after merging determinant-conjugate orbitals; it does not assert a uniform obstruction for other primes or markings. By Proposition~\ref{e:prop:ob}, the relative extension splits modulo $11$ over the descended order and not over the geometric order. For the descended order, nonsplitting modulo $121$ also follows from Theorem~\ref{e:spl:thm:split} with $p=11$.

The analogous absolute numerator for $\eta$ is checked modulo $11$ against every geometric augmentation, using source/face relations. The same tests for $\delta$ and the independence matrix in Section~\ref{e:sec:mark} prove the asserted rational cusp inclusion.

For the evaluation put $w'=v'/11$, so $L^+=L+\Zeleven w'$. In the evaluation certificate the fourteen indices
\[
 \mathcal S=\{2,3,4,62,63,64,65,66,67,68,69,70,71,72\}
\]
refer to descended orbitals. For every descended $i$ the closed chains $b_{k,i}$ satisfy
\begin{equation}\label{e:eq:eval}
 j_i z'-11\sum_{k\in\mathcal S}j_k b_{k,i}
 \equiv D_2 f_i+\mathcal F(t_i)\pmod{1331C_1}.
\end{equation}
The 1022 chain witnesses, including zero entries, are verified on the 7986 edges. Dividing by $11$ in $L$ gives $j_i w'\in\Jd L+121L=\Jd L$. The smaller witness family is used only for membership, not asserted to generate the ideal. Since the full augmented orbital family spans $\Jd$, equality follows.
\end{proof}

\begin{proposition}\label{e:prop:primal}
The primal coinvariant groups are
\begin{align*}
 L/\Jd L&\simeq(\Z/11)^{1039}\oplus(\Z/121)^8,\\
 L^+/\Jd L^+&\simeq(\Z/11)^{1040}\oplus(\Z/121)^8.
\end{align*}
\end{proposition}
\begin{proof}
The $9984$ sampled image columns give $5093$ unit pivots modulo $121$. In the remaining $1047$ coordinates the rank of the divided residual $11$-columns is $1039$. Conversely the certificate exhibits $1047$ independent mod-$11$ annihilating functionals and eight mod-$121$ functionals with independent reductions, verified on all descended orbitals. Since $121L\subset\Jd L$, these upper and lower bounds determine the first elementary divisors. By Theorem~\ref{e:thm:split} the two image lattices coincide. For the stronger additive splitting, $v'=(s+11)[x]$ and $s-22\in\Jd$, so $v'\equiv33[x]\pmod{\Jd L}$. The class $w'-3[x]$ in $L^+/\Jd L$ has order $11$ and maps to a generator of $L^+/L$. This proves the second formula and the indices $11^{1055}$ and $11^{1056}$.
\end{proof}

\subsection{The complete finite augmentation kernels}\label{e:sec:kernels}
\begin{theorem}\label{e:thm:kernels}
The groups $\Fd(\Kbar)$ and $\Fg(\Kbar)$ have the elementary divisors of Theorem~\ref{e:thm:main}. The ten-dimensional reduced-lift module $U_{\rm cusp}$ is contained in $\Fg$, and
\begin{equation}\label{e:eq:intersect}
 U_{\rm cusp}\cap11\Fd(\Kbar)=\langle\delta\rangle\oplus
 \Feleven(\ch^2)^{\iota=+1}\oplus\Feleven(\ch^2)^{\iota=-1}.
\end{equation}
In particular $C\cap11\Fd=\langle\delta\rangle$ and $11\Fg=0$.
\end{theorem}
\begin{proof}
Use the dual quotient $D_J$ in \eqref{e:eq:dual}, not the primal group of Proposition~\ref{e:prop:primal}. Each sample row in the dual-kernel data of Appendix~\ref{e:app:dual-data} is $j_i^t$ applied to a compact coordinate covector. The covector is extended across the transfer pivots, put in the face-annihilating edge gauge and evaluated on the quotient basis cycles after transposition. The sample spans give the following ranks over $\Z/121$:
\begin{center}
\begin{tabular}{lrrr}
\toprule
Order & Unit pivots & Remaining coordinates & Divided pivots\\
\midrule
Descended & 5060 & 1080 & 1071\\
Geometric & 5576 & 564 & 564\\
\bottomrule
\end{tabular}
\end{center}
Put $k=\Feleven$ and $R=\Z/121$. The sum of the orbitals in the old fibre acts through the removed space and has valency $121$, so the calculation over $R$ suffices. After $u$ unit pivots the residual matrix is divisible by $11$. If the divided matrix has rank $b$ over $k$, the sampled quotient is
\[
 k^b\oplus R^{6140-u-b}.
\]
The full dual quotient is a quotient of this group. For the reverse bound, the solution matrices modulo $11$ have identity minors of sizes $1080$ and $564$. In the descended case nine solutions modulo $121$ have independent reductions. We check the cycles against all $73$ descended or all $117$ geometric generators, respectively. Multiplication by $11$ embeds the mod-$11$ solutions into the kernel modulo $121$. The nine lifts supply nine further independent classes modulo this subgroup. The resulting orders $11^{1080+9}$ and $11^{564}$ attain the two upper bounds. Hence the sampled quotients already have the required elementary divisors.

The reduced-lift module is tested on eleven lower vertex contrasts spanning its domain; each is annihilated by all geometric augmented orbitals. Galois acts on the two affine-pair cusp orbits by cyclotomic multiplication of the difference labels modulo sign and fixes each mixed cusp. The base involution $\iota$ (constructed in Section~\ref{e:sec:support}) interchanges the fibres. On each involution sign, the cusp module contains one copy of $\ch^a$ for $a=0,2,4,6,8$. Exact span tests with the nine independent mod-$121$ reductions show that their intersection with the cusp module consists of the three character lines in \eqref{e:eq:intersect}; the test also shows $11\Fd\subset\Fg$. The trivial plus and minus lines are respectively $\eta$ and $\delta$, proving the claimed rational-line intersection. These are geometric divisibility statements inside the specified kernels, not statements about division in the whole Jacobian.
\end{proof}

\begin{remark}
The geometric order of $\Fd$ is $11^{1089}$, not $11^{1055}$. A perfect integral pairing on the quotient lattice intertwining the ideal with its transposes would identify the primal and dual coinvariants, contrary to these orders. The actual Tate pairing between $A$ and its dual provides a valid comparison below. No prime-to-$11$ polarization of $A$ has been assumed.
\end{remark}

\subsection{An additional rational direction from individual mixed cusps}\label{e:subsec:hi-membership}
We prove the independence assertion used in \cite[Theorem~14.4(1), \S20.2]{RP11}. The passage between the two markings follows \cite[\S19.1]{RP11}.

The reduced-lift module is not the whole rational cuspidal contribution to $A$. In the marked tower, distinguish the exact-axis mixed branch $C_{n,j}$ and the exact inertia-axis line $Q_{n,j}$ over each parabolic value $j=0,1$. Here $C_{n,j}$ denotes an individual point, not the full reduced fibre. With the normalized flag correspondence one has
\[
 I_n[Q_{n,0}-Q_{n,1}]=11^n[C_{n,0}-C_{n,1}].
\]
At level $121$ denote the image of the mixed difference on $A$ by $x_{\rm mix}$. The normalized transpose incidence identity gives $121x_{\rm mix}=0$. Indeed, over an exact inertia-axis line, its $11^n$ complementary partners form one free translation orbit. The normalized flag branch has index $11^n$ over the line, and its pushforward to the mixed branch has geometric degree one. This proves the displayed divisor identity with its ramification multiplicity.

\begin{squareprop}[Individual and reduced cusp classes]\label{ep:square}
At either minus marking $(11,\alpha-3)$ or $(11,\alpha-7)$, the class $x_{\rm mix}$ has order $121$ and $11x_{\rm mix},\delta,\eta$ are independent in $A[11](K)$. In particular
\[
 \langle x_{\rm mix},\delta,\eta\rangle\simeq \Z/121\oplus(\Z/11)^2 .
\]
\end{squareprop}
\begin{proof}
We work first at $(11,\alpha-3)$. Put $\xi=11x_{\rm mix}$.
Use the same $7986$ original oriented pair edges and $132$ line edges as in Section~\ref{e:sec:mark}. For the mixed cusp, use the closed integral numerator
\[
 v_{\rm mix}=121\beta-I_2\gamma,\qquad
 \beta=e_{110},\quad \gamma=e_0-e_1+e_{121},
\]
where the indices are zero-based in the chosen ordering and $\beta$ is the pair $(0,121)$. The edge incidence $(I_2\gamma)_{\{a,b\}}=\gamma_a+\gamma_b$ is the normalized flag convention. The exact source calculation compares the sparse integer numerator, verifies closure and checks all $6140$ quotient coordinates modulo $121$ against the period vector, using the same primitive $118$-direction source image. The period class is $v_{\rm mix}/121\bmod L$ and $\xi$ is $v_{\rm mix}/11\bmod L$, with projection to the quotient lattice understood. Accordingly, testing an augmented orbital on these two points amounts to testing the same numerator modulo $121$ and modulo $11$, respectively.
For each of the two lower divisors $d$ defining $\delta,\eta$, take integral paths $\gamma_1,\gamma_2$ to $d$ and its reduced lift, respectively. The closed numerator $z_d=11\gamma_2-\pi^!\gamma_1$ represents the lifted point after projection and division by $11$. Thus the three numerators to test modulo $11$ are $v_{\rm mix},z_\delta,z_\eta$, in that order. For each cochain $h$ in Appendix~\ref{e:app:mixed-data}, the sum of $h(e)-h(a_0e)$ over each face orbit vanishes. Sum $h$ over the pairs reducing to a given lower pair, and separately over the pairs containing a given upper line. In each source graph the resulting edge values are differences of vertex potentials, obtained along a tree and checked on every other edge. The cochains therefore annihilate both source cycle spaces and descend by saturation. Their evaluation matrix is
\[
 \begin{pmatrix}9&0&0\\7&0&1\\3&5&6\end{pmatrix}\pmod {11},\qquad \det=10\pmod {11}.
\]
The first column is nonzero, and the matrix is invertible. Thus $x_{\rm mix}$ has exact order $121$, and the three order-$11$ directions are independent. Rationality follows from the exact axes and the two rational gap sums. Multiplying any relation by $11$ first forces the coefficient of $x_{\rm mix}$ to be divisible by $11$. Independence then gives the asserted direct sum.

For the second marking use the conjugation of \cite[\S19.1]{RP11}. A lift $\sigma$ taking $\zeta_5$ to $\zeta_5^2$ sends the symmetric rotation $\theta$ to $\theta^2-2=-1-\theta$. It exchanges the coefficient idempotents, hence the line, pair and flag schemes with their level maps. The roots of $X^2+X-1$ lifting $3,7$ modulo $121$ are $36,84$, and the corresponding lower entries are $83,35$. The values $0,1$ are fixed, so the exact axes, the mixed branches and the reduced lifts correspond with their signs. This transports the three classes and their relations.
\end{proof}

For the remaining kernel and signed orbital calculations we return to $(11,\alpha-3)$.

\begin{theorem}\label{e:thm:HI-membership}
In the marked level-$121$ situation of Theorem~\ref{e:thm:main}, put $\xi=11x_{\rm mix}$. Then
\[
 x_{\rm mix}\notin F_{\rm d},\qquad
 \xi\in F_{\rm d}[11](K)\setminus F_{\rm g},\qquad
 \xi\notin 11F_{\rm d}(\Kbar).
\]
In particular the subgroup $C^{(3)}=\langle\delta,\eta,\xi\rangle$ of $F_{\rm d}(K)$ is isomorphic to $(\Z/11)^3$, with
\[
 C^{(3)}\cap F_{\rm g}=\langle\delta,\eta\rangle,\qquad
 C^{(3)}\cap11F_{\rm d}(\Kbar)=\langle\delta\rangle.
\]
\end{theorem}
\begin{proof}
Use the numerator $v_{\rm mix}$ of Proposition~\ref{ep:square} in the same compact coordinates.

The integral checks described in Appendix~\ref{e:app:mixed-data} give the following tests in this lattice. Write $j_i^{\rm d}$ and $j_i^{\rm g}$ for the augmented orbitals in the two orders.
\begin{center}
\begin{tabular}{@{}p{0.36\linewidth}p{0.55\linewidth}@{}}
\toprule
Test & Witness or certified relation\\
\midrule
$x_{\rm mix}\notin F_{\rm d}$ & $j_0^{\rm d}v_{\rm mix}$, coordinate 21, equals $99\bmod121$ (valency 220).\\
$\xi\in F_{\rm d}$ & All 73 augmented columns vanish modulo 11, with source-cycle and face-boundary decompositions.\\
$\xi\notin F_{\rm g}$ & $j_3^{\rm g}v_{\rm mix}$, coordinate 0, equals $9\bmod11$ (valency 10).\\
$\xi\notin11F_{\rm d}$ & The nine columns spanning $11F_{\rm d}$ have rank 9 modulo 11; adjoining $v_{\rm mix}$ gives rank 10.\\
\bottomrule
\end{tabular}
\end{center}
For an explicit minor let $B$ consist of the nine reduced lift columns in the order of the verification data. On rows $0,1,21,23,24,59,70,90,241$ the determinant is $7$ modulo $11$. For $[B,v_{\rm mix}]$, using the projected column and inserting row $27$ after $24$, the determinant is $1$ modulo $11$. These tests distinguish divisibility inside the kernel from the rational equality $\xi=11x_{\rm mix}$ on $A$.

The positive membership calculation tests every augmented orbital; these span the valency-zero ideal additively. In addition to the quotient-coordinate calculation, a second verifier transports a base-row stabilizer orbit along both meridians and evaluates cochains annihilating the old and incidence generators and all compact faces. For the first negative witness its base-row seed is 0 and the value is 99 modulo 121; for the second its seed is 112 and the value is 9 modulo 11. This confirms the two negative tests without using a different marking or rounding a residue before division. The nine columns in the last row form the basis of $11\Fd(\Kbar)$ obtained from the order-$121$ generators in the proof of Theorem~\ref{e:thm:kernels} (see also Appendix~\ref{e:app:mixed-data}). These are exact integral tests, not assertions about the entire rational torsion group.

The independence just established and the known intersection $\langle\delta,\eta\rangle\cap11F_{\rm d}=\langle\delta\rangle$ from Theorem~\ref{e:thm:kernels} imply the stated subgroup and intersections: the geometric kernel contains both reduced-lift classes but not $\xi$, and $11F_{\rm d}\subset F_{\rm g}$. This also shows that rational division of $\delta$ in the descended kernel does not follow from the existence of the rational order-$121$ point.
\end{proof}

\section{Integral blocks, marked factors and arithmetic division}\label{e:sec:support}\label{e:sec:arithmetic}
The marked quotient $A$ of Section~\ref{e:sec:mark} first gives a single local block. For the division equation, the commuting involution provides a different, smaller target. We then study the constrained division fibre and its signed quotient, distinguishing that quotient from the sign submodule used in the ramification argument.
\subsection{Characteristic-zero constituents at level 121}
The compact detection and field calculations of Theorem~\ref{e:gen:thm:main} give
\begin{equation}\label{e:eq:comm}
 \Rd\otimes\Q\simeq\End_{\PGL_2(\Z/121)}(W),\qquad \dim_{\Q}(\Rd\otimes\Q)=65.
\end{equation}
At $p=11$ the weight multiplicities are $10,5,6$ and the weight counts are $120,660,550$, accounting for $\dim W=7800$. The eight fields are four copies of $\Q(\zeta_{11})^+$ together with $\Q(\zeta_{55})^+$, $\Q(\zeta_{22})^+$, $\Q(\zeta_{33})^+$ and $\Q(\zeta_{66})^+$ (degrees $5,5,5,5,20,5,10,10$). The calculation below records the exact marked integral model, including radical ranks and abelian multiplicities, beyond the general proof of locality.

\subsection{A single integral block}
\begin{theorem}\label{e:thm:local}
As an exact marked verification of Theorem~\ref{e:gen:thm:main}, the descended compact order $\Rd$ has rank $65$ and is commutative. In its reduction $S=\Rd/11\Rd$, every $x$ satisfies
\begin{equation}\label{e:eq:frob}
 x^{11}=\bar\chi(x)1,
\end{equation}
where $\bar\chi$ is the residual boundary character. The order has a unique $11$-adic block. The quotient attached to the boundary block in Proposition~\ref{e:prop:block} is $A$.
\end{theorem}
\begin{proof}
The calculation uses the integral compact image, rather than a saturation in its rational endomorphism algebra. For reference pair $b$ and the 73 orbital representatives $r_k$, the product coefficient is
\[
 N_{kij}=\#\{z\in X:\lambda(r_k,z)=i,\ \lambda(z,b)=j\},
\]
with $\lambda$ the orbital label. The anchored removal of the old function and both upper-line summands on lifts gives a map with 6589 distinct rows. Its kernel is the kernel of the action on compact homology by transitivity and detection. The certificate exhibits a $65$ by $65$ minor of determinant $+1$ and an integral projection $W_0:\Z^{73}\to\Z^{65}$ with identity on the selected columns and reproducing every anchored row. This proves the integral presentation with eight relations. Projecting the product tensor gives the exact algebra. Independent reconstruction verifies all $73^3=389017$ product coefficients.

The product tensor commutes integrally, consistently with \eqref{e:eq:comm}. The matrix of eleventh powers of basis elements in $S$ is the outer product of the identity column and the residual valency row. Frobenius is additive in a commutative algebra of characteristic $11$, so this proves \eqref{e:eq:frob}. Every element of $\mathfrak m=\ker\bar\chi$ is nilpotent and every element outside is a unit. As an additional control, the dimensions of its ordinary powers are
\[
 65,64,44,34,24,14,4,3,2,1,0
\]
from $\mathfrak m^0$ through $\mathfrak m^{10}$. The reduction is local. Any central idempotent of the completed order reducing to zero lies in all powers of $11$ and vanishes, and reduction one is treated by its complement. Thus $e=1$ and $c=1$ in Proposition~\ref{e:prop:block}.
\end{proof}

The term ``Frobenius'' in \eqref{e:eq:frob} is the eleventh-power map of a finite commutative algebra, \emph{not} the action of arithmetic Frobenius on a Tate module.

\subsection{Rational factors and row gluing}
The regular multiplication matrix of the primitive element in the computation of the rational correspondence algebra has squarefree characteristic polynomial of degree 65. Factoring over $\Q$ gives eight fields. The rational section orthogonal to the relations acting trivially on compact homology for the orbital trace form kills the old and line seeds. Cellular traces on edges, vertices and faces, with $H_0,H_2$ traces both equal to valency, yield the multiplicities on $H_1(A,\Q)$. Exact Newton-trace identities for sixteen powers and the action of $s$ give:
\begin{center}
\begin{tabular}{rrrrr}
\toprule
Field index & Degree & $H_1$ multiplicity & Abelian dim. & $s$\\
\midrule
1 & 5 & 88 & 220 & 0\\
2 & 5 & 96 & 240 & 11\\
3 & 5 & 88 & 220 & 0\\
4 & 5 & 100 & 250 & 0\\
5 & 5 & 96 & 240 & 11\\
6 & 10 & 88 & 440 & 0\\
7 & 10 & 88 & 440 & 0\\
8 & 20 & 102 & 1020 & 0\\
\midrule
Total & 65 & & 3070 &\\
\bottomrule
\end{tabular}
\end{center}
These are factors for the specified rational correspondence algebra, not asserted simple abelian varieties. All eight are linked by Theorem~\ref{e:thm:local}; none can be discarded in the quotient attached to the boundary block. The two row subvarieties $\im s$ and $\im(11-s)$ have dimensions 480 and 2590. Since $v\bmod11$ belongs to $\im\bar s$, the marked point belongs to their intersection: $sx$ and $-(11-s)x$ represent the same numerator modulo $11$ in the two eigenlattices. Each complementary row quotient therefore kills $\delta$.

\subsection{Constrained division on the anti-invariant quotient}
\begin{proposition}\label{e:prop:invol}
There is a $K$-defined involution $\iota$ covering $T\mapsto1-T$ commuting with the orbital action. The quotient $A^-_\iota=A/\im(1+\iota)$ has dimension $1940$ and its descended ideal kernel is the minus summand of $\Fd$, of geometric type $(\Z/11)^{673}\oplus(\Z/121)^6$. The rational-division problem for $\delta$ is equivalent on $A$ and on this quotient.
\end{proposition}
\begin{proof}
On \eqref{e:eq:family} the isomorphism is $(X,Y)\mapsto(-X,iY)$ over $K(i)$, compatible with the RM correspondence on the cyclic auxiliary family. Conjugation of $i$ changes it by the hyperelliptic involution, which is scalar on torsion; the projective action is therefore defined over $K$. It squares projectively to one and respects both transfers. In the marking \eqref{e:eq:mer}, the sheet matrix is $\left(\begin{smallmatrix}0&1\\83&0\end{smallmatrix}\right)$ with orientation sign $-1$. It interchanges the meridians and commutes with all orbitals. At $T=1/2$ there are no fixed residual lines, since $83$ is nonsquare modulo 11; 66 upper and six lower complementary pairs have their members exchanged. Every third-inertia orbit is fixed at infinity (the fifth power of $a_1t$, with $t$ the displayed matrix, is scalar). The remaining base fibres are exchanged. Thus the fixed point totals are $1664,20,28,4$ on $Y_2,Y_1,B_2,B_1$, respectively. Riemann--Hurwitz gives anti-invariant dimensions $1980,15,27,2$. Taking the saturated quotient and the diagonal overlap gives $1980-15-27+2=1940$.

The idempotents $(1\pm\iota)/2$ are integral at $11$. The exact signed kernel calculation gives the stated minus group. Reduced lifting shows $\iota\delta=-\delta$, $\iota\eta=\eta$. Thus the marked division fibre is a product of its minus fibre and $\Fd[11]^+$, whose rational zero point proves equivalence of rational solubility. This is also the instance of Proposition~\ref{c:integralsummand} obtained by adjoining the commuting involution to the acting algebra and taking $H=\langle\delta\rangle$. The plus generator $\eta$ is killed by the quotient.
\end{proof}

This quotient preserves only the specified division problem, not the full local block. There is no contradiction with Theorem~\ref{e:thm:local}. It is a different selection of arithmetic information.

\subsection{The constrained Kummer class}
By Theorem~\ref{e:thm:split}, the fibre
\[
 \D=\{y\in\Fd:11y=\delta\}
\]
is nonempty geometrically. Set $V=\Fd[11](\Kbar)$ and $P=11\Fd(\Kbar)$, of dimensions $1080$ and $9$. These are $G_K$-modules, and multiplication by 11 gives an exact sequence $0\to V\to\Fd(\Kbar)\to P\to0$. Hence $\D$ is a torsor with class
\begin{equation}\label{e:eq:kummer}
 \kappa_\partial(\delta)\in H^1(K,V).
\end{equation}
Choosing a geometric origin $y_0$ gives the cocycle $c_\sigma=\sigma y_0-y_0$ and the affine action $x\mapsto\rho(\sigma)x+c_\sigma$. Changing the origin adds a coboundary. Vanishing of \eqref{e:eq:kummer} is exactly rational division within $\Fd$. Its image under $V\hookrightarrow A[11](\Kbar)$ is the ordinary Kummer class. The kernel of this map on $H^1$ is the image of the invariant quotient $(A[11]/V)^{G_K}$ under the connecting homomorphism. Ordinary divisibility in $A(K)$ therefore need not imply constrained divisibility. The same statements apply to local fields. Restriction to a finite extension of degree prime to 11 detects vanishing by restriction--corestriction, so the field $K'$ or the full eleventh cyclotomic field can also be used for a vanishing test.

The ordinary class is the mod-$11$ realization of the marked 1-motive $[\Z\to A]$ with generator mapping to $\delta$. The constrained class imposes the additional ideal-kernel condition. This is distinct from the geometric obstruction of Proposition~\ref{e:prop:ob}: the latter must vanish before \eqref{e:eq:kummer} is defined in this way. It is also distinct from splitting the multiplication sequence as an additive sequence, which cannot split on a nonzero image because a lift of a nonzero point in $11\Fd$ has order 121.

\subsection{Integral models and good places}
The arithmetic model is the actual projective complementary-pair cover of $\mathfrak p_1^2$-torsion of \eqref{e:eq:family}. Its RM correspondence is obtained by inversion quotient from the auxiliary curve
\[
 w^2=z(z^{10}+(2-4T)z^5+1).
\]
The rotations and their inverses induce the same RM operator by push--pull. The projective determinant is cyclotomic modulo 121. This determines Galois action on the normalized correspondences through its square class, but not the Galois action on $A[121]$. The latter comes from the relative Jacobians of the arithmetic line and pair schemes.

\begin{proposition}\label{e:prop:good}
The marked line and pair covers at levels 11 and 121, and the quotient $A$, have good reduction at every finite place $v$ of $K$ with residue characteristic not dividing $2\cdot5\cdot11$. The finite augmentation kernels and $\D$ have finite étale models at those places.
\end{proposition}
\begin{proof}
Over the punctured $T$-line both hyperelliptic families are smooth after inverting 2 and 5. For the auxiliary family, the discriminant of the quadratic in $z^5$ is $16T(T-1)$. The integral RM maps and prime-to-residue-characteristic torsion extend there and define the pair and line covers as finite étale schemes. At the horizontal branch sections take a strictly henselian local root chart $t=x^e$ with $e=121,121,5$ respectively at the upper level. The root kills horizontal inertia, and the vertical generic point is already over the punctured base. Purity on the regular chart gives finite étaleness of the normalization on that chart. The cyclic tame stabilizer acts on the root; the descended local branches are smooth power charts. The lower levels have inertia orders dividing these. This proves smooth proper compactification and does not require the whole finite monodromy group to have order prime to the residue characteristic. Good reduction of $A$ follows from the quotient of the Tate module at a prime different from the residue characteristic and the Néron--Ogg--Shafarevich criterion. The finite closed subgroup schemes of prime-to-residue-characteristic torsion, and the marked division fibre, extend by unramified étale specialization.
\end{proof}

For such a place with residue field of order $q$, use arithmetic Frobenius $\operatorname{Fr}_q$ acting on residue coordinates by raising to the $q$th power. The local rationality test is the fixed-point condition on $\D(\overline{k}_v)$. The place above 3 has $q=9$ and determinant sign $+1$; the places above 19 have $q=19$ and sign $-1$. At present the full affine action at these places has not been computed.

\subsection{Real solubility}
At a real place the cohomology of the group of order two with coefficients in the 11-primary module vanishes, so real solubility follows abstractly from geometric nonemptiness. At the chosen embedding the certificate also determines the exact fixed-point count. On the oriented real interval $0<T<1$, complex conjugation $c$ inverts both meridians and acts on sheets through $\operatorname{diag}(-1,1)$. The common projective centralizer of the two unipotents is trivial, and the stabilizer of the reference pair fixes only that pair, so this identifies the marked action. The signed permutation preserves the compact faces and both transfers.
For clarity the joint dimensions, with signs in the order $(c,\iota)$, are
\[
\begin{array}{c|rrrr}
 & (+,+)&(+,-)&(-,+)&(-,-)\\ \hline
 V&200&339&201&340\\
 11F_{\rm d}&2&4&1&2\\
 F_{\rm g}&109&183&99&173
\end{array}
\]
They are obtained by applying $(1\pm c)(1\pm\iota)/4$ to the respective bases over $\Feleven$.

Using the numerator $v'$ from Section~\ref{e:sec:split}, compute
\[
 b=(c(v')-v')/11\bmod11L,
 \qquad c(y_0)=y_0+b,
\]
with the convention identifying $L/11L$ with $A[11]$. The correction $b$ belongs to $V$ and $c(b)=-b$. The point $y_0+b/2$ is fixed. The dimensions of the $+1$ and $-1$ eigenspaces of $c$ on $V$ are 539 and 541, respectively. Consequently
\[
 \#\D(\mathbb R)=11^{539},\qquad
 \Fd(\mathbb R)\simeq(\Z/11)^{533}\oplus(\Z/121)^6
\]
at this embedding. The real minus division fibre has $11^{339}$ points. These counts use the exact signed calculations, including the six-dimensional invariant part of $P$; they are not statements about $K$-rational points.

\subsection{A signed subquotient from a geometric orbital}
\begin{theorem}\label{e:thm:sign}
For the geometric orbital of index 3 in the ordering of Section~\ref{e:sec:split}, write $j=j_3$. Its determinant-conjugate is $j_4$, and its restriction to $\Fd$ satisfies
\[
 j(\sigma x)=\eps(\sigma)\sigma(jx).
\]
There is a $G_K$-stable subgroup $H=j\Fd(\Kbar)\subset\Fg(\Kbar)$ of dimension 525 over $\Feleven$, with kernel of $j|_{\Fd}$ exactly $\Fg(\Kbar)$. If $T_0=jV$, then $\dim T_0=516$. On the minus part, put $E^-=[11]^{-1}(\langle\delta\rangle)\cap\Fd^-$ and $U_0=jE^-$. There is an exact sequence of ordinary Galois modules
\begin{equation}\label{e:eq:sign}
 0\longrightarrow T_0^-\longrightarrow U_0
 \xrightarrow{q_\delta}\Feleven(\eps)\longrightarrow0,
 \qquad \dim T_0^-=323,\quad\dim U_0=324.
\end{equation}
Failure of the finite-place test
\begin{equation}\label{e:eq:test}
 (g-\eps(\operatorname{Fr}_q)1)h=0,
 \qquad q_\delta(h)=1,
 \qquad g=\operatorname{Fr}_q|_{U_0},
\end{equation}
at any good place as in Proposition~\ref{e:prop:good} implies $\D(K)=\varnothing$.
\end{theorem}
\begin{proof}
Since $j_3+j_4$ belongs to the descended ideal, $j_4=-j_3$ on $\Fd$. The determinant character thus gives the displayed signed equivariance. The inclusion $P\subset\Fg$ from Theorem~\ref{e:thm:kernels} implies $j\Fd$ is killed by 11. Apply $j$ to the certified basis of $V$ and the nine mod-$121$ lifts. The first set of images has rank $516$. Expressing the lift images in $11$-torsion coordinates by dividing their representatives by $11$ increases this to $525$. To test containment separately, write $G$ for the geometric solution basis and $I$ for rows with $G_I=1_{564}$. For every image column $y$ one obtains $Gy_I=y$, proving $H\subseteq\Fg$. The geometric kernel has order $11^{564}$; since $\#\Fd=11^{1089}$, the inclusion $\Fg\subset\ker j$ accounts for the entire kernel. In particular
\[
 0\to\Fg(\Kbar)\to\Fd(\Kbar)\xrightarrow{j}H\otimes\Feleven(\eps)\to0,
 \qquad H/T_0\simeq P\otimes\Feleven(\eps).
\]
The quotient map is normalized by $j x\mapsto11x$, with the indicated twist. The signed computation on the minus factor gives $\dim H^-=329$ and $\dim T_0^-=323$. Taking the preimage of the trivial marked line $\langle\delta\rangle$ gives \eqref{e:eq:sign}, with $q_\delta(jx)$ the coefficient of $\delta$ in $11x$ interpreted in the sign module. In particular $q_\delta$ is surjective, and its fibre over the chosen basis element is the projected division torsor with the sign-twisted action.

A rational division point projects to a point of the fibre satisfying \eqref{e:eq:test}. Thus a zero image of the indicated Frobenius eigenspace under $q_\delta$ is a sufficient obstruction. A solution on the projected fibre is not sufficient for a full local solution: lifting requires the remaining fibre under $\Fg^-$. Neither the determinant character nor the quotient character supplies the extension matrix in \eqref{e:eq:sign}.
\end{proof}

The geometric target $U_0$ is specified by an explicit basis in the certificate, whose first 323 columns span $T_0^-$ and whose last column is the image of the chosen minus division point. The missing datum is arithmetic Frobenius on that basis after étale comparison. This reduces the negative test from a $1080$-dimensional affine torsor to a signed linear extension of dimension $324$, but it does not replace the arithmetic computation by permutation of orbital labels. A solution of \eqref{e:eq:test} at one good place does not imply that the original division fibre has a $K$-point. A rational division point would, moreover, produce an anti-invariant $K'$-rational point of the geometric kernel outside the reduced-lift cusp module, whose characters are all even powers of $\ch$.
The same geometric orbital occurring in the signed model of Section~\ref{e:sec:arithmetic} gives an explicit nonzero signed point $t=j_3^{\rm g}\xi$. By signed equivariance on $F_{\rm d}$, $\sigma t=\varepsilon(\sigma)t$, since $\xi$ is rational. It lies in $j_3^{\rm g}F_{\rm d}[11]\subset F_{\rm g}[11]$ and its field of definition as a point is $K(\sqrt{-11})$. The nontrivial reduced-lift cusp characters have even cyclotomic exponent, so this sign line is outside the reduced-lift module. Also $11j_3^{\rm g}x_{\rm mix}=t\ne0$, so $j_3^{\rm g}x_{\rm mix}$ has order $121$. The signed equivariance assertion on the descended kernel applies to $\xi$, not to $x_{\rm mix}$ itself. The involution of Proposition~\ref{e:prop:invol} negates $x_{\rm mix}$ and $\delta$ and fixes $\eta$; since $2$ is a unit at $11$, the anti-invariant quotient retains $\langle x_{\rm mix},\delta\rangle\simeq\Z/121\oplus\Z/11$. None of these assertions determines the full rational torsion or Mordell--Weil rank of that quotient.

\begin{proposition}[A two-dimensional local obstruction certificate]\label{e:prop:twocovectors}
At a good finite place as in Theorem~\ref{e:thm:sign}, fix a basis of the sign line, put $q_0=q_\delta$, and write $a=\varepsilon(\operatorname{Fr}_v)\in\{1,-1\}$ for the chosen place $v$. The projected local test fails if and only if there is a covector $b\in U_0^*$ on the actual arithmetic module such that
\begin{equation}\label{e:eq:twocovectors}
 b(g-a1)=q_0.
\end{equation}
In that event the map with rows $(b,q_0)$ gives a two-dimensional quotient for the cyclic action generated by $g$, with matrix $\left(\begin{smallmatrix}a&1\\0&a\end{smallmatrix}\right)$ and second coordinate the marked quotient.
\end{proposition}
\begin{proof}
The affine condition in \eqref{e:eq:test} is insoluble exactly when $q_0$ vanishes on $\ker(g-a1)$. The annihilator of that kernel is the row space of $g-a1$, proving the criterion. Since $q_0g=aq_0$ and $q_0\ne0$, the two covectors are independent; their transformation equations give the displayed matrix. Conversely the fixed-eigenvalue subspace of this two-dimensional quotient has second coordinate zero, so no point upstairs can satisfy the test.
\end{proof}
This is a criterion at one Frobenius, not a global two-dimensional Galois representation. The characteristic polynomial or a Jordan block on some other subquotient does not identify the marked covector. One can also quotient $U_0$ by the known sign line generated by $j_3^{\rm g}(11x_{\rm mix})\in T_0^-$, which gives a 323-dimensional sufficient negative test. This smaller test may lose the obstruction, since projecting a nonsplit two-dimensional extension to its distinguished quotient alone makes the projected fibre soluble. The full documented target remains $U_0$. A verified pair of covectors satisfying \eqref{e:eq:twocovectors} would suffice without recovering the full matrix, but no such arithmetic pair has yet been constructed. Neither this reformulation nor the tame cube membership theorem settles the rational division of $\delta$.

\subsection{Consequences at the places above 11}
\begin{corollary}\label{e:cor:ram}
The anti-invariant factor $A^-_\iota$ and $A$ are not semistable at either place of $K$ above 11. An extension giving semistable reduction of either must have absolute ramification index $5$ or at least $8$. Moreover $K(\zeta_{11})\subset K(A^-_\iota[11])$.
\end{corollary}
\begin{proof}
The one-dimensional quotient $U_0/T_0^-$ in \eqref{e:eq:sign} is a Galois subquotient of $A^-_\iota[11]$. It is the kernel of the degree-11 isogeny from $A^-_\iota/T_0^-$ to $A^-_\iota/U_0$, distinct from the sign submodule generated by $j_3\xi$ inside $T_0^-$. The completions above 11 are $\Q_{11}$. For a semistable abelian variety over a local field of residue characteristic 11 and absolute ramification index $e<10$, a rank-one mod-11 inertia constituent has level-one tame exponent between $0$ and $e$. This follows from the finite-flat submodule and unramified quotient of semistable torsion, and Raynaud's finite-flat theorem (see \cite[\S4.3, Lemma 4.10 and its proof]{LV}). In the cyclotomic convention used here the least nonnegative exponent of $\ch^a$ on inertia after such an extension is $ae\bmod 10$. In particular the sign quotient has exponent five over $\Q_{11}$, excluding semistability there. The cusp calculation also gives $\ch^2$ on the minus factor; for $1\le e\le4$ its exponent is $2e>e$. The two regular five-branch orbit spaces each contain every nontrivial even cyclotomic character once; the reduced-lift relation and degree condition concern only the trivial character. The arithmetic involution exchanges the two orbit spaces and commutes with Galois. Each nontrivial even character therefore occurs in the minus space, in particular $\ch^8$ and $\ch^4$. At $e=6$ the former has exponent $48\equiv8\pmod {10}$, and at $e=7$ the latter has exponent $28\equiv8\pmod {10}$, both exceeding $e$. Thus the necessary alternative is $e=5$ or $e\ge8$; no extension attaining the bound is constructed. Semistability is invariant under isogeny and passes to factors, giving the same obstruction for $A$. The field of definition of the mod-11 representation must trivialize both $\ch^2$ and $\ch^5$ on the indicated subquotients. These powers generate the cyclotomic character, yielding the field inclusion.
\end{proof}
The conclusion is a local reduction result about the abelian variety, not a local nonsolubility result for the marked division torsor. In particular it cautions against imposing semistable local conditions at 11 without a further arithmetic analysis.

\subsection{The cusp isogeny and dual congruence kernels}\label{e:sec:isog}
Write $H_\delta=\langle\delta\rangle$ and $\varphi:A\to A^+=A/H_\delta$. The kernel is the constant group $\Z/11$, and the kernel of the dual degree-11 isogeny $\varphi^\vee:(A^+)^\vee\to A^\vee$ is its Cartier dual $\mu_{11}$. The descended order acts on both sides since it preserves $H_\delta$. Since multiplication by 11 kills the kernel, there is a unique isogeny $\psi:A^+\to A$ with $\psi\varphi=[11]_A$ and $\varphi\psi=[11]_{A^+}$; its kernel is $A[11]/H_\delta$ of geometric order $11^{6139}$. It should not be confused with the dual isogeny.

\begin{theorem}\label{e:thm:dualiso}
Let $\Jd^\vee$ be the ideal of dual maps on the two dual abelian varieties. There is an exact sequence of finite group schemes over $K$
\begin{equation}\label{e:eq:dualiso}
 0\to\mu_{11}\to(A^+)^\vee[\Jd^\vee]
 \xrightarrow{\varphi^\vee}A^\vee[\Jd^\vee]\to0.
\end{equation}
The middle and last terms have geometric orders $11^{1056}$ and $11^{1055}$, with elementary divisors given by Proposition~\ref{e:prop:primal}.
\end{theorem}
\begin{proof}
Fix an embedding $\Kbar\hookrightarrow\C$ and identify rational $11$-adic Tate spaces via $\varphi_*$. Put $L=T_{11}A$ and $L^+=\varphi_*^{-1}T_{11}A^+$ in this common space. Then $L\subset L^+$ and $L^+/L\simeq H_\delta(\Kbar)$ equivariantly. Functorial Betti--\'etale comparison for the actual descended operators transports the certified lattice equality $\Jd L^+=\Jd L$ to these Tate lattices. The natural Tate pairing gives an isomorphism of Galois modules
\[ A^\vee[\Jd^\vee](\Kbar)\simeq\Hom(L/\Jd L,\mu_{11^\infty}),\]
and similarly for $L^+$. The primal equality in Theorem~\ref{e:thm:split} gives an exact sequence
\[
 0\to L/\Jd L\to L^+/\Jd L^+\to H_\delta(\Kbar)\to0.
\]
Duality is exact on these finite modules, and the dual of the constant quotient is $\mu_{11}$. This proves \eqref{e:eq:dualiso} and its orders without a perfect polarization on $A$.
\end{proof}

The isogeny $\varphi:A\to A^+$ induces a homomorphism $\Fd(A)\to\Fd(A^+)$ with kernel $H_\delta$. For $z\in\Fd(A^+)(\overline K)$ choose $a\in A(\overline K)$ with $\varphi(a)=z$. For all $j\in\Jd$, the value $ja$ belongs to $H_\delta$ and is independent of the preimage. The resulting homomorphism
\[
 \Fd(A^+)\longrightarrow\Hom_{\Feleven}
 (\Jd/(\Jd^2+11\Jd),H_\delta)
\]
has kernel $\varphi(\Fd(A))$ and constant finite image, since the operators and marked kernel are rational. Its image measures the cokernel of the induced homomorphism on augmentation kernels. Equation~\eqref{e:eq:dualiso} does not determine the dimension of this image.

The division torsor admits a further isogeny formulation. Put $E=[11]^{-1}(H_\delta)\cap\Fd(A)$, $W_\varphi=\varphi(E)$ and $W_{\varphi,0}=\varphi(V)\simeq V/H_\delta$. Then $W_\varphi\subset\Fd(A^+)[11]$ and
\[
 0\to W_{\varphi,0}\to W_\varphi\xrightarrow{\psi}H_\delta\to0,
 \qquad \D/H_\delta\simeq\{z\in W_\varphi:\psi z=\delta\}.
\]
For $k=K$ or a completion, constrained division is equivalent to existence of $z$ in this latter fibre over $k$ with zero connecting image under
\[
 \partial_{\varphi,k}: A^+(k)/\varphi A(k)\hookrightarrow H^1(k,H_\delta).
\]
Any preimage of such a $z$ lies in $E$, since it differs from a chosen geometric lift by $H_\delta$. If the indicated fibre has a $k$-point, its connecting images form a coset of $\partial_{\varphi,k}(W_{\varphi,0}(k))$ (using the natural map of this group into $A^+(k)/\varphi A(k)$). Otherwise the image set is empty. The dual connecting map has target $H^1(k,\mu_{11})$. These are the local conditions of the usual two isogeny Selmer groups. One can also pull back ordinary multiplication-by-11 Kummer local images to $H^1(K_v,V)$, or impose vanishing there to ask for local constrained division. Those conditions need not coincide. The finite comparison \eqref{e:eq:dualiso} establishes neither exact Selmer orders nor exhaustion of rational torsion by the cusp classes.

For a number field, finite generation identifies the torsion in the $p$-adic Mordell--Weil completion with the rational $p$-primary torsion. The inclusion $C\subset\Fd(K)$ therefore gives a genuine arithmetic lower bound, but comparing the whole cusp-generated torsion subgroup with that completion requires rational invariants of the relevant group schemes, and may require torsion outside $\Fd$. The inverse-limit Selmer group, the $p$-primary Selmer group and the finite-level Selmer groups also have different torsion conventions; for example the finite Kummer sequence is
\[
 0\to A(K)/p^n A(K)\to\operatorname{Sel}_{p^n}(A/K)
 \to\Sha(A/K)[p^n]\to0.
\]
The finite ideal-kernel structure alone does not compute the last term or the local images.

\section{Integral projectors and the choice of arithmetic quotient}\label{c:bridge}\label{e:subsec:integralsummand}\label{w:sec:integral-summands}

In Proposition~\ref{e:prop:invol}, the $11$-adic lattice splits under
the two projectors of the commuting involution. The marked class is
in the minus summand. The equation in the complementary
augmentation kernel is $11y^+=0$, with rational solution $y^+=0$.
This is why the smaller quotient preserves solubility of the
division equation. The general question is which field-defined
central sums act integrally on the actual Tate lattice. Locality
of the completed correspondence order governs idempotents in
that order. The following proposition tests the specified sums
on $T_pA$, including projectors from a larger commuting algebra.
\begin{proposition}[Least integral summand for marked primary data]\label{c:integralsummand}
Let $A/F$ be an abelian variety over a number field and let $1=\sum_{i\in R}e_i$ be the specified central decomposition of a rational semisimple algebra acting on $A$ up to isogeny. Allow Galois to permute the labels, and let $\mathcal R$ be a Galois-stable order of integral endomorphisms commuting with the central sums. For a prime $p$ put $L_p=T_pA$ and
\[
 \mathcal B_p=\{U\subset R:e_U\text{ is defined over }F,\ e_UL_p\subseteq L_p\}.
\]
For $U\in\mathcal B_p$, let $A_U$ be the connected image of any positive integral multiple of $e_U$ clearing its denominator. Then $\mathcal B_p$ is a Boolean algebra. Its atoms give the finest partition of $R$ obtainable by field-defined $p$-integral sums of these projectors. If $H\subset A[p^\infty](\overline F)$ is a finite Galois-stable subgroup, there is a unique least $U_H\in\mathcal B_p$ such that $H\subset A_{U_H}[p^\infty]$. It is the union of the atoms $U$ for which $e_UH\ne0$, where the action of $e_U$ is the induced integral action on primary torsion.

Let $\mathfrak a$ be a Galois-stable two-sided ideal of $\mathcal R$ and $\delta\in H\cap A[\mathfrak a](F)$. The connected quotient $q:A\to A/A_{U_H^c}$ preserves and reflects existence of a $p$-division point of $\delta$ in $A[\mathfrak a][p^\infty]$, over every extension of $F$. More explicitly, write $Q_H=A/A_{U_H^c}$ and $\mathcal D_B(d)$ for the fibre of multiplication by $p$ over $d$ in $B[\mathfrak a][p^\infty]$. There is an isomorphism over $F$
\[\mathcal D_A(\delta)\simeq\mathcal D_{Q_H}(q\delta)\times A_{U_H^c}[\mathfrak a][p].\]
The projection to the first factor is induced by $q$, and the second factor has its rational zero section. For a geometrically nonempty fibre, this projection is an isomorphism precisely when the complementary group is trivial. If $p^a1\in\mathfrak a$ for some $a>0$, the primary qualification is automatic.
\end{proposition}
\begin{proof}
The products $e_Ue_V=e_{U\cap V}$ and the complements $1-e_U$ preserve $L_p$ whenever their factors do, and these operations preserve definition over $F$. Hence $\mathcal B_p$ is a finite Boolean algebra of subsets of $R$; each member is a union of its disjoint atoms. Their mutually orthogonal idempotents split $L_p$ and the associated module $L_p\otimes_{\Z_p}(\Q_p/\Z_p)$, equivariantly under Galois. The latter is $A[p^\infty](\overline F)$.

For $U\in\mathcal B_p$, the Tate lattice of the connected subvariety $A_U$ identifies with $L_p\cap e_U(L_p\otimes\Q_p)=e_UL_p$. The first equality follows from saturation of the Tate module of a connected abelian subvariety in the Tate module of $A$; the second uses integrality of the projector. Addition $A_U\times A_{U^c}\to A$ is therefore an isogeny of degree prime to $p$. The connected quotient by $A_{U^c}$ realizes the $U$-summand on primary torsion, and the inclusion of $A_U$ followed by the quotient is an isomorphism there. Containment of $H$ in a sum of atoms now amounts to vanishing of its coordinates on all omitted atoms. This proves the least-summand assertion.

The integral order preserves both summands and commutes with the primary projections. It follows that $A[\mathfrak a][p^\infty]$ is the direct product, on geometric points and as a Galois module, of the corresponding ideal kernels on $A_U$ and $A_{U^c}$. These identifications are defined over $F$ on each finite primary group scheme, since the characteristic is zero. Take $U=U_H$. The complementary coordinate of $\delta$ is zero. The equation $py=\delta$ in the ideal kernel consequently has the stated product description: on the first factor it is the division equation over $q(\delta)$, and on the second it is $py'=0$. The second factor has the rational zero section over every extension of $F$. Existence of a solution is therefore equivalent on the two targets, as asserted.
\end{proof}

This universal property concerns the specified family $\mathcal B_p$ and retention of the full embedded coordinates of $H$, not just the order of each member under projection. In particular, for a nonempty geometric division fibre, preserving the entire fibre through projection (including its translation group) requires retaining also every atom with nonzero complementary ideal-kernel $p$-torsion. Existence of a division point does not require this stronger condition. If $H=0$, the least union is empty and the selected quotient is zero. If the retained division fibre is empty, so is the original fibre by the product formula. If a relative extension is described by a class in $\operatorname{Ext}^1_{\mathcal R}(\mathcal R/\mathfrak a,L_p/pL_p)$, the same idempotents give its components, by additivity in the second argument. Indeed, applying $\operatorname{Hom}_{\mathcal R}(-,L_p/pL_p)$ to $0\to\mathfrak a\to\mathcal R\to\mathcal R/\mathfrak a\to0$ describes this extension group by the cokernel of restriction from $\mathcal R$ to $\mathfrak a$; the idempotents commute with this restriction. This assertion concerns extensions with that specified description, not arbitrary relative extensions attached to different lattices.

The criterion must be tested on the actual Tate lattice. For the regular lattice of an order $\mathcal R$ inside its rational algebra, a central projector preserves $\mathcal R\otimes\Z_p$ if and only if it belongs to that completed order (evaluate at $1$). If the latter has local reduction modulo $p$, it has no idempotents other than $0$ and $1$: an idempotent reducing to zero belongs to every power of $p$ by idempotence, and the same argument applies to its complement if it reduces to one. However, its representation on another lattice can have integral projectors outside the order. For instance, $\{(a,b)\in\Z_p^2:a\equiv b\bmod p\}$ is local but both coordinate projectors preserve the split module $\Z_p^2$. Thus the block of the correspondence order alone does not determine the atoms on $T_pA$.

The difference between this theorem and the block criterion is especially clear for the rank-$65$ compact order of Section~\ref{e:sec:support}: the regular lattice has only the trivial integral cuts, but the actual Tate lattice may admit other projectors in a larger algebra. The individual-cusp membership and nondivision tests of Theorem~\ref{e:thm:HI-membership} do not determine those cuts. The general theorem requires retention of the full embedded coordinates, not just the exact order of a class.

On the nonsplit curve of Section~\ref{w:sec:mark}, the specified
minus decomposition has dimensions $4,3,6$. Each nonempty proper sum of these factors meets
its complement in nonzero eleven-primary torsion, so Proposition~\ref{c:integralsummand}
retains all thirteen dimensions for a nonzero marked
eleven-primary subgroup. The next part asks which components
one integral change of relative lift can remove for the specified
cusp. Corollary~\ref{w:cor:integral-comparison} compares the two
answers for this decomposition. The period calculation gives
dimension six and the norm detects the order of the cusp there.
The smaller quotient is not thereby proved to preserve constrained division; the two selection principles retain different data.

\part{Period support and Jacobian quotients}

\section{Least support and its integral obstructions}\label{w:sec:general}
\subsection{The integral support problem}
Let \(\La\) be a full lattice in a rational vector space \(V\). Fix a finite direct sum \(V=\bigoplus_{i\in R}V_i\) with nonzero summands and projectors \(e_i\). The intended decomposition is given by the primitive central idempotents in the faithful image of a finite-dimensional semisimple rational algebra. The lattice results below require only the displayed direct sum. Write \(V_I=\sum_{i\in I}V_i\), \(\La_I=\La\cap V_I\), \(e_I=\sum_{i\in I}e_i\), and \(T_I=V_{I,\R}/\La_I\subset T=V_\R/\La\). For \(x=v+\La\), call \(I\) admissible if \(x\in T_I\). For \(v\in V\) this is equivalent to a rational representative in \(V_I\). In all cases admissibility is upward closed and
\begin{equation}\label{w:member}
 I\text{ admissible}\quad\Longleftrightarrow\quad
 e_{I^c}v\in e_{I^c}\La .
\end{equation}
Indeed \(e_{I^c}(v-\lambda)=0\) says exactly this. A least support means a least element under inclusion. In a finite upward-closed family it exists precisely when there is just one minimal element.

\begin{theorem}[Intersection defect]\label{w:defect}
There is a canonical isomorphism, with the sign fixed by ordering \(I,J\),
\[
 (T_I\cap T_J)/T_{I\cap J}
 \ \xrightarrow{\ \sim\ }\
 G_{I,J}=\La_{I\cup J}/(\La_I+\La_J).
\]
In particular \(T_{I\cap J}\) is the identity component of the intersection. For admissible \(I,J\), the class of \(x\) on the right is zero exactly when \(I\cap J\) is admissible.
\end{theorem}
\begin{proof}
Choose lifts \(u\in V_{I,\R}\), \(w\in V_{J,\R}\) of an intersection point and send it to \(u-w\). Changing lifts adds elements of \(\La_I+\La_J\). A zero difference modulo this sum gives a common lift after subtracting lattice elements. Every element of \(\La_{I\cup J}\) is a difference of two vectors in the indicated rational spaces. These spaces span \(V_{I\cup J}\), hence the quotient lattice has finite index. Connectedness of \(T_{I\cap J}\) finishes the proof.
\end{proof}

\begin{theorem}[Universal primary criterion]\label{w:primary}
Fix a prime \(p\). The following assertions are equivalent.
\begin{enumerate}
\item Every \(p\)-primary torsion coset has a least support.
\item Every coset of order \(p\) has a least support.
\item Every complementary gluing group \(G_{\{i\},R\setminus\{i\}}\) has order prime to \(p\).
\item All \(e_i\) preserve \(\La_p=\La\otimes\Z_p\), or equivalently \(\La_p=\bigoplus_i(\La_i\otimes\Z_p)\).
\item Every \(G_{I,J}\) has order prime to \(p\).
\end{enumerate}
\end{theorem}
\begin{proof}
The first implies the second. If a singleton and its complement glue at \(p\), their intersection contains a point of exact order \(p\) by Theorem~\ref{w:defect}, and their index sets are disjoint. Its only possible least support is empty, which is impossible. This proves the third assertion. For each \(i\), the map \(\lambda\mapsto e_i\lambda\) gives
\[
 G_{\{i\},i^c}\simeq e_i\La/\La_i .
\]
Here and below \(i^c=R\setminus\{i\}\). Tensoring with \(\Z_p\) gives the projector criterion, since intersection with a rational subspace commutes with this base change (write the subspace as a kernel and use flatness). Integral projectors split every localized coordinate sum, so all the defects vanish after localization. Finally a \(p\)-primary point has zero image in a group of order prime to \(p\). Theorem~\ref{w:defect} makes its family of admissible sets closed under intersections, and their finite intersection is its least support.
\end{proof}

Alternatively, the \(p\)-primary points identify with \((V\otimes\Q_p)/\La_p\), by sending a rational vector with \(p\)-power denominator to its local class. This identification is onto by reduction of lattice coefficients modulo \(p^a\), and respects every \(T_I\). In the split case the least support is exactly the set of nonzero coordinates of this local class. For an arbitrary torsion point, admissibility is the simultaneous admissibility of all its primary components, since every primary component is an integer multiple of the point. When all those components have least supports their union is least. Theorem~\ref{w:primary} concerns all torsion classes in the specified torus. Restriction to rational points over a fixed field, or to one subgroup generated by boundary divisors, weakens its converse.

\begin{proposition}[Simultaneous integral membership]\label{w:forced}
For \(x=v+\La\) define
\[
 S=\{i:e_iv\notin e_i\La\},\qquad C=R\setminus S .
\]
Then \(S\) is the intersection of all admissible supports. The least support exists precisely when the element
\[
 \epsilon(x)=[(e_iv)_{i\in C}]
 \ \in\ (\bigoplus_{i\in C}e_i\La)/e_C\La
\]
vanishes, identifying a projected vector with its tuple. In this event \(S\) is the least support. The exponent of the complementary gluing group for \(I,I^c\) is the least positive \(b\) for which \(be_I\La\subset\La\).
\end{proposition}
\begin{proof}
An index can be omitted precisely when its complement is admissible, by upward closure. Apply \eqref{w:member} to that complement and then to \(S\). The tuple changes by the denominator lattice on replacing \(v\) by \(v+\lambda\). Its ambient group is finite by equality of rational spans, and \(mx=0\) implies \(m\epsilon(x)=0\). For the exponent use the same projection isomorphism as in Theorem~\ref{w:primary}, with \(I\) in place of a singleton.
\end{proof}

For a rational input $v\in V$ and proposed support $I$, choose a basis of the full lattice $\La$ and a rational basis of $V_{I^c}$. Form the matrix of $e_{I^c}:V\to V_{I^c}$ in these bases and the column of $e_{I^c}v$ in the target basis. Clear a common denominator in the matrix and column to obtain $B$ and $b$. If \(UBW=\operatorname{diag}(d_1,\ldots,d_t,0,\ldots)\) is Smith form, test \(d_j\mid(Ub)_j\) for \(j\le t\) and zero below. Back substitution yields a single integral correction. For an intersection group take a primitive basis of \(\La_{I\cup J}\) and Smith-reduce the concatenated bases of \(\La_I,\La_J\) therein. Saturating the concatenation before computing its index would erase the desired group.

\subsection{Abelian subvarieties, quotients and descent}
Let \(A/F\) be an abelian variety. First take \(\La=H_1(A,\Z)\) and require the spaces to be rational Hodge substructures. Then \(T_I=A_I(\C)\) for an abelian subvariety; see also \cite{CR,LR}. When the projectors are algebraic, \(A_I=\im(Ne_I)\), with any positive common denominator making the endomorphism integral. Its image is connected and independent of the integer because multiplication by a nonzero integer on an abelian variety is surjective. For an arbitrary Hodge-stable finite-index lattice one instead obtains the isogenous complex abelian variety with that lattice. The distinction is essential in the minus construction. In each quotient and order formula below, use the homology lattice of the abelian variety being quotiented. Arithmetic descent for an auxiliary isogenous complex torus requires a field-defined realization of the lattice and its projectors.

For algebraic projectors the quotient
\[
 q_I:A\longrightarrow Q_I=A/A_{I^c}
\]
has connected kernel and \(H_1(Q_I,\Z)=e_I\La\) in \(V_I\). This follows by projecting the universal cover; the kernel on the torus is exactly the image of \(V_{I^c,\R}\). The restriction \(A_I\to Q_I\) is an isogeny of lattice index \([e_I\La:\La_I]\); its kernel is the complementary gluing group on complex points. An integral multiple of \(e_I\) implements a map into \(A_I\), which can have a larger finite kernel on torsion than \(q_I\).

If Galois preserves \(A_{I^c}\), uniqueness of the quotient and descent give \(Q_I\) over \(F\). A Galois-fixed idempotent is sufficient. For a Galois-stable algebra whose primitive central idempotents are permuted, a stable set of summands gives such a projector. If a point is \(F\)-rational and has a unique least support for the geometric family of subvarieties, that support is stable: conjugating admissibility preserves the family. A rational divisor suffices for rationality of its Abel--Jacobi class. If the relevant object lives on an isogenous cover of \(A\), rationality of the image alone need not give rationality of the lift; check descent there or use a primary part where the isogeny is invertible. For \(M=(1-\iota)H\) the covering torus is canonically isomorphic via scaling to the connected quotient for \(e^-\) when \(\iota\) descends. Restricting the allowed supports to Galois-stable unions can change the least support. Changing the algebra to its invariant algebra may even change its primitive central decomposition.

For descended subvarieties the finite group scheme
\((A_I\cap A_J)/A_{I\cap J}\) is defined over the same field, using scheme-theoretic intersection. In characteristic zero it is finite étale. Theorem~\ref{w:defect} identifies its complex points. Smith invariants alone describe only its abstract geometric group. They provide no trivialization of its Galois action; at a prime \(\ell\) use the same difference-of-lifts construction on the Tate lattices to obtain the equivariant \(\ell\)-primary identification. This follows by applying the construction in \((T_\ell A\otimes\Q_\ell)/T_\ell A=A[\ell^\infty](\bar F)\). Here equivariance is for an ordered pair of individually stable summands. If a Galois element $\sigma$ exchanges the two factors, restoring the order sends the difference of lifts $\sigma(u-w)$ to $\sigma(w-u)=-\sigma(u-w)$. Thus the identification for an exchanged pair includes the permutation sign (or is made over the stabilizer of the ordering). The rational common cusp and the quadratic sign of the exceptional addition kernel in Section~\ref{w:sec:examples} illustrate this point. Arbitrary Galois automorphisms need not act on a fixed Betti chain complex.
For addition $A_I\times A_J\to A_{I\cup J}$ the connected kernel is the anti-diagonal of $A_{I\cap J}$. The remaining finite kernel identifies, on geometric points, with $(A_I\cap A_J)/A_{I\cap J}$ through $z\mapsto (z,-z)$. This recovers the primary part of Theorem~\ref{w:defect} by Proposition~\ref{w:prop:tate-kernel}. When the factors are exchanged by Galois, this ordered description introduces the sign discussed above. For a source defined by old and incidence maps, take the quotient of their source by its connected kernel; the index in the saturated image lattice gives the finite kernel in exactly the same way. This explains the common lattice mechanism without identifying the finite kernels of these different maps. In particular the compact congruence quotient of an order, the finite kernel of addition, and a Selmer group are not interchangeable. A polarization may identify an appropriate primary kernel with a Cartier dual, but this requires a separate pairing and its degree must be controlled at $p$ (as in Lemma~\ref{w:lem:pairing}).

\begin{proposition}[Order under the quotient]\label{w:retain}
Let \(x\) have exact order \(N>1\). Then
\[
 \ord(q_Ix)=N/|\langle x\rangle\cap A_{I^c}| .
\]
In particular exact order is preserved precisely when \(I^c\) is inadmissible for each \((N/p)x\), for all \(p\mid N\). If \(x\) has least support \(S\), then \(q_Ix\ne0\) precisely when \(I\cap S\ne\varnothing\). For \(N=p\), the minimal order-preserving supports are the singletons in \(S\).
\end{proposition}
\begin{proof}
Apply the kernel formula on the cyclic subgroup. A nonzero subgroup contains its order-\(p\) subgroup for some \(p\mid N\). Finally \(q_Ix=0\) is the statement that \(I^c\) is admissible, equivalent to \(S\subset I^c\) when a least support exists.
\end{proof}
For a singleton least support \(S\), exact retention follows if its complementary gluing order is coprime to \(N\), or if a homomorphism factoring through \(q_S\) detects order \(N\). Then every preserving support contains \(S\), giving agreement. More generally, if the order-$p$ point $(N/p)x$ has least support $S_p$ for each $p\mid N$, the sets retaining exact order $N$ are exactly those meeting every $S_p$, by the preceding proposition. For example, in a product of two factors, let $x=(x_1,x_2)$ with both $x_i$ of order $p$. For the product decomposition the least support of $x$ consists of both factors, although projection to either factor preserves its order. This discrepancy persists even with fully split integral projectors.

For one vector \(w\), \(\Ann_B(w)\) in the acting algebra \(B\) is a left ideal. The annihilator of \(Bw\) is its largest two-sided ideal inside that left ideal. In the faithful semisimple image it consists of all simple factors outside the vector's support: any nonzero module for a simple algebra is faithful. For example in \(M_2(\Q)\) the matrices killing the first column basis vector have zero first column and do not form a right ideal. The two-sided annihilator is zero. Quotienting by the sum of the images of the left-annihilating matrices can even kill the vector: a matrix with first column zero can send the second basis vector to the first. The coset problem further varies the representative before selecting factors.

\subsection{Obstructions on polarized varieties}
\begin{example}\label{w:abstract}
In \(\Q^2\) use the coordinate axes and \(\La=\Z^2+\Z\cdot(1/p,1/p)\). Axis lattices are integral, their sum has index \(p\), and \(x=(1/p,0)+\La=(0,-1/p)+\La\) has exact order \(p\). Its admissible singletons have empty intersection. Rank two is minimal for this example of rational vector spaces. A weight-one summand of an abelian variety has even real dimension; the example itself is an abstract lattice.
\end{example}
In the same lattice, $y=(1/p^2,0)+\La$ has the first axis as its least support but its image in the connected quotient by the second axis has order $p$, not $p^2$: the projected lattice is $(1/p)\Z$. Thus even least singleton support is not by itself an exact-order detector.

For any prime, quotient a product of elliptic curves by a diagonal cyclic subgroup of order \(p\), enlarging the field of definition if needed. The two embedded elliptic images meet in that subgroup up to sign, as the kernel of their addition records. The quotient is polarizable, and the rational axis projectors lie in its rational endomorphism algebra. This realizes the obstruction in dimension two.

An explicit principally polarized example is \(C:y^2=(x^2-1)(x^2-2)(x^2-3)\). Its two elliptic maps use \(u=x^2\) and respectively \(y\) and \(xy\), with equations \(y^2=(u-1)(u-2)(u-3)\) and \(z^2=u(u-1)(u-2)(u-3)\). Both degree-two maps ramify by Riemann--Hurwitz, hence pullback on \(\operatorname{Pic}^0\) is injective. Indeed a nontrivial kernel would be a 2-torsion line bundle and its associated connected étale double cover would factor the ramified map. The differences of the branch points over \(u=1,2\) on each elliptic curve are nonzero 2-torsion, by the divisors of \((u-1)/(u-2)\). Their two pullbacks are the very same divisor class. The elliptic images are complementary rationally, since the two deck involutions differ by the hyperelliptic involution acting by \(-1\) on the Jacobian. For the algebra generated by the first deck involution the common nonzero class has no least support. This is a Jacobian correspondence example over \(\Q\), independent of any triangular uniformization.

\subsection{Comparison with classical winding elements}
For \(X_0(p)\), Merel \cite[Section~1 and Proposition~1]{Merel} uses the specific functional given by the negative of integration along \(\{0,\infty\}\). The rational vector \(e\) so defined gives \(I_e=\Ann_{\mathbb T}(e)\) and \(J_e=J_0(p)/I_eJ_0(p)\). The subvariety in the denominator is the sum of the images of the integral endomorphisms. The classical period is tied to the path; the Manin--Drinfeld theorem \cite{Drinfeld,Manin} gives rationality. In a commutative semisimple faithful rational Hecke algebra, with integral order spanning it, \(I_e\otimes\Q\) consists exactly of the factors outside \(\supp(e)\). Clearing denominators shows \(I_eJ=A_{\supp(e)^c}\). Thus the quotient for the \emph{vector} support agrees with the connected Hecke quotient. For the \emph{coset} it agrees with the same kernel precisely when each active \(e_i e\notin e_i\La\), taking the same ambient lattice and same rational factors. Indeed the vector realizes its support already; Proposition~\ref{w:forced} now applies. A different plus/minus lattice requires its own check. In particular, least coset support need not recover Merel's winding quotient. The construction used here is a geometric analogue relative to a specified algebra of correspondences, not a Hecke-annihilator construction with the classical arithmetic consequences.

Mazur's winding homomorphisms \cite[II, sect.~18]{Mazur} concern among other things the Eisenstein ideal and integral homology. Darmon and Merel \cite[Sections~6--8, especially Propositions~7.1--7.2]{DarmonMerel} pass through a Hecke-equivariant isogeny, project a prescribed geodesic to a new quotient, and use the central-value period formula and arithmetic results on modular abelian varieties. Their nonvanishing on the new part is a separate step. In Merel's prime-level theorem \(J_e(\Q)\) is finite. These arithmetic inputs have no formal consequence from a finite-level correspondence decomposition alone. For antecedents on the distinction between geometric intersection and congruence invariants see \cite{ARS}.

\section{The marked nonsplit Cartan curve and its compact algebra}\label{w:sec:mark}
In this marked geometry and its arithmetic appendices we write $Y=Y_{\rm ns}$, $\delta=\delta_{\rm ns}$ and $L=K'=K(\sqrt{-11})$ (the number field denoted $K'$ in the introduction). Here $R$ is the antipodal correspondence, not the coefficient ring of Part I. The involution quotient is the genus-five curve on the $s$-line, where $s=4T(1-T)$.
\subsection{The arithmetic cover and its involution}

Put \(K=\Q(\sqrt5)\), \(\alpha=(\sqrt5-1)/2\), and
\(\mathfrak p=(11,\alpha-3)\). We use the nonsplit Cartan-normalizer cover
\(\pi:Y\to\PP^1_T\) of the actual \(\mathfrak p\)-torsion of the Jacobian of
\(y^2=x^5-5x^3+5x+2-4T\). Its ordered positive parabolic actions are
\[
 U=\begin{pmatrix}1&1\\0&1\end{pmatrix},\qquad
 V=\begin{pmatrix}1&0\\6&1\end{pmatrix}.
\]
Write the \(55\) sheets as \((a,b)\), with \(a\in\F_{11}\) and \(1\le b\le5\),
for the pairs \(\{a+bj,a-bj\}\), \(j^2=2\) in \(\F_{121}\). This is the
coordinate of the orbital calculation in \cite[\S19 and Appendix E]{TMC}.
The two root subgroups generated by \(U,V\) generate \(\SL_2(\F_{11})\).
Thus the geometric projective group is \(G=\PSL_2(\F_{11})\).
The actual real multiplication Weil pairing gives the cyclotomic determinant.
Since \(K\cap\Q(\zeta_{11})=\Q\), the projective arithmetic group is
\(P=\PGL_2(\F_{11})\), and the constants of the projective frame cover are
\(L=K' =K(\sqrt{-11})\). This arithmetic input uses the torsion marking in
\cite[\S4.6]{TMC}.

The family isomorphism over \(T\mapsto1-T\) given by \((x,y)\mapsto(-x,iy)\)
is independent of the choice of \(i\) on projective torsion, and its square there
is the identity. Write \(\iota\) for the resulting involution over \(K\).
On the fibre over the midpoint of the real interval it is represented by
\[
 J_0=\begin{pmatrix}0&2\\1&0\end{pmatrix}.
\]
Here \(J_0UJ_0^{-1}=V\), and \(J_0\) has square determinant class. The quotient
\(\rho:Y\to Z=Y/\iota\) is the marked cover with generators \(U,J_0\) over
\(s=4T(1-T)\), as in \cite[\S4.8]{TMC}. The cycle partitions for \(Y\) are
\((11^5,11^5,5^{11})\). The partitions for \(Z\) are
\((11^5,1^7 2^{24},5^{11})\). In particular \(g(Y)=18\) and \(g(Z)=5\).
For \(\mathscr H=H_1(Y,\Z)\), put \(H=\mathscr H\otimes\Q\) and
\(e^\pm=(1\pm\iota)/2\). The ranks of \(H^+\) and \(H^-\) are \(10\) and \(26\).

\subsection{Integral chains and periods}

Let \(S\) be the ten parabolic points over \(0\) and \(1\). Fix the interval
\(\beta\) oriented from \(1\) to \(0\), and let \(e_x\) denote the lift
through sheet \(x\) with this orientation. The cusp vertices are the \(U\)- and
\(V\)-orbits. If \(O\) is an orbit of \(VU\), the boundary of its face, with
a consistent choice of orientation for the faces, is
\[
 \partial_1 e_x=v_0(x)-v_1(x),\qquad
 \partial_2[O]=\sum_{x\in O}(e_x-e_{Ux}).
\]
Indeed, on the complement of the lifted interval the \(VU\)-orbits index the
discs about \(T=\infty\). The two sides along the interval are joined by \(U\)
at \(0\) and \(V\) at \(1\). This also follows by contracting spokes in the
two-triangle presentation of \cite[Appendix B]{TMC}. One has
\(\iota e_x=-e_{J_0x}\), and the relative group for \(S\) is
\(\Z^{55}/\im\partial_2\). The edge and face boundary ranks are \(9\) and \(10\),
respectively. In particular the compact homology is free of rank \(36\).

Here is an integral choice of coordinates used below. Number sheets by
\(5a+b-1\), starting at zero. Order cycles by their least sheet. Take the primal
spanning tree by adding the edges in increasing order when they join
distinct components. Each edge outside this tree has a fundamental cycle
whose coefficient on that edge is \(1\). On these coordinates choose the dual
tree in the same edge order, using just edges outside the primal tree. Deleting
the last face and restricting to the ten dual tree edges gives a determinant
\(\pm1\) minor. The \(36\) other edges outside the primal tree give compact
coordinates after eliminating the ten face relations. This construction
uses integral changes of basis throughout.

Let \(d=D_0-D_1\), the difference of the complete reduced parabolic fibres.
Write \(\delta=[d]\in\Jac(Y)(K)\), and \(\mathcal T=\pi^!\beta=\sum_x e_x\).
The widths give \(\partial\mathcal T=11d\). For a holomorphic differential
\(\omega\) on \(Y\), the period on \(\mathcal T\) is the integral along
\(\beta\) of \(\operatorname{Tr}_\pi\omega\). The trace is holomorphic on
\(\PP^1\), including at ramified points. This follows locally by summing
a power series in the ramified coordinate over its conjugates. Thus the trace
vanishes. By uniqueness in Proposition~\ref{w:reference},
\begin{equation}
E_d=\mathcal T/11,\qquad
 z_\gamma=11\gamma-\mathcal T\in \mathscr H,\qquad
 w_\gamma=z_\gamma/11,\qquad
 w_\gamma^-=(1-\iota)w_\gamma .
 \label{w:w1eq1}
\end{equation}
The torus classes of \(w_\gamma\) and \(w_\gamma^-\) are \(\delta\) and
\(2\delta\). Both have exact denominator \(11\), since \(\delta\) has
order \(11\) and \(\iota\delta=-\delta\) by \cite[Proposition 7.1]{TMC}.
The compact coordinates also give the order detector below.

The representatives \(w_\gamma^-\) form the affine coset
\(w_{\gamma_0}^-+\Lambda\) with \(\Lambda=(1-\iota)\mathscr H\), denoted also by $M$ in the gluing calculation.
The Smith entries of \(1-\iota\) are \(1^{10},2^{16}\) on its nonzero part.
The quotient \((\mathscr H\cap H^-)/\Lambda\) is \((\Z/2)^{16}\), and
\([\mathscr H:(\mathscr H\cap H^+)+(\mathscr H\cap H^-)]=2^{10}\).
These indices are computed in the compact coordinates above. They also follow
by applying integral cohomology of the lifted triangles as in
Section~\ref{w:sec:verification}.

\subsection{Normalized correspondences on the \texorpdfstring{$T$}{T}-cover}

At the sheet \(x_*=(8,1)\), the geometric stabilizer in \(G\) has order
\(12\). Its nine orbits label normalized correspondences \(A_0,\ldots,A_8\),
taken with coefficient one on each component of \(Y\times_{\PP^1_T}Y\). The raw pull--push from the regular frame has multiplicity \(12/\deg A_i\) on this component.
The action of a matrix is on column vectors, with target sheets indexing
rows. Enumeration of the stabilizer gives
\begin{equation}
\begin{array}{c|rrrrrrrrr}
i&0&1&2&3&4&5&6&7&8\\ \hline
r_i&(0,1)&(0,3)&(0,4)&(1,1)&(1,2)&(1,4)&(2,2)&(5,3)&(8,1)\\
\deg A_i&12&3&6&6&12&6&6&3&1\\
i^{t}&0&7&2&5&4&3&6&1&8\\
\tau i&0&7&6&5&4&3&2&1&8
\end{array}
\label{w:w1eq2}
\end{equation}
Here \(\tau:x\mapsto16-x\) fixes \(x_*\) and has nonsquare determinant.
This is the action of the nontrivial coset of \(P/G\) on the components.
In particular the \(K\)-defined order of normalized correspondences has basis
\[
 (F_0,F_1,F_2,F_3,F_4,F_5)
 =(A_0,A_1+A_7,A_2+A_6,A_3+A_5,A_4,A_8).
\]
Transposition of sheets gives the Rosati adjoint. If \(O_i\) is the
anchored orbit with representative \(r_i\), and \(g_z x_*=z\), the coefficient
of \(A_k\) in \(A_iA_j\) is
\[
 \#\{z\in O_j:g_z^{-1}r_k\in O_i\}.
\]
This counts actual generic intermediate sheets. The finite projections
extend on normalization, so the generic counts give the composition as
curves, including the push--pull action on divisors. The sheet matrices
give the maps on relative edges and their face relations. The induced cusp
multiplicities are the counts into the target orbit for a fixed source
sheet, since both parabolic widths equal \(11\). These actions commute
with \(\iota\), since every \(A_i\) commutes with the action of \(J_0\in G\).

On compact homology, the all-ones matrix is zero by factorization through
\(\Jac(\PP^1_T)\). It generates the entire integral kernel, both on \(H\) and
on each of \(H^+\) and \(H^-\) viewed rationally. The geometric compact image
has rank eight and the descended image, denoted \(\mathcal D_{\Z}\), has
rank five. To specify the decomposition, let \(R:\Jac(Y_s)\to\Jac(Y)\)
be the marked antipodal correspondence: its transpose sends a nonsplit pair to the sum of the six unordered pairs of rational lines exchanged by the associated fixed-point-free involution. Put \(C=RR^t\). In the sheet
coordinate \(j^2=2\), the line involution belonging to \((a,b)\) is
\(x\mapsto a+2b^2/(x-a)\), exchanging \(a\) and \(\infty\).
With \(h(C)=C^2-10C+5\), the compact central projectors are
\begin{equation}
 e_{\rm pr}=\frac{(C-8)(C-2)}{11},\qquad
 e_2=\frac{(C-8)h(C)}{66},\qquad
 e_8=-\frac{(C-2)h(C)}{66}.
 \label{w:eq:projectors}
\end{equation}
Scalar integers in a polynomial in \(C\) stand for scalar multiplication.
The sheet eigenvalues are \(30,8,2\) and the roots of \(h\), with respective
multiplicities \(1,20,10,12,12\). The constant-sheet factor with eigenvalue
\(30\) vanishes on compact homology. The ranks after passing to the compact
complex are as follows.
\begin{equation}
\begin{array}{c|cc|rrr}
 &\text{geometric}&\text{descended}
 &\dim eH&\dim eH^+&\dim eH^-\\ \hline
 e_{\rm pr}&\Q(\sqrt5)&\Q(\sqrt5)&12&4&8\\
 e_2&\Q(\sqrt{-11})&\Q&8&2&6\\
 e_8&M_2(\Q)&\Q(\sqrt3)&16&4&12
\end{array}
\label{w:w1eq4}
\end{equation}
These are the faithful scalar or matrix algebras of the specified correspondences, not assertions about full endomorphism algebras of the factors. The middle block has geometric scalar algebra $\Q(\sqrt{-11})$ and descended scalar algebra $\Q$. On the first block
\(-(A_0+1)\) satisfies \(x^2+x-1\), and on the second block
\(e_2(A_1-A_7)\) has square \(-11e_2\). The descended generator on \(e_8H\)
is \(e_8(A_0-2)/2\), of square \(3e_8\).

The \(M_2(\Q)\) calculation also identifies the exceptional maps.
Use \(Y_s\) for the degree-\(66\) split-pair cover and \(f_i:Y_{s,L}\to W_i\)
for the two quotient maps of degree six in
\cite[\S\S4.7 and 8]{TMC}. They arise from the overgroups of the stabilizer
of \(\{0,\infty\}\) generated respectively by the projective matrices
\((1,1;1,2)\) and \((1,1;1,6)\). They are exchanged by the nonsquare
determinant class and intertwine the marked involutions. Define
\[
 \mathcal B_i=R f_i^* f_{i*}R^t C^{-1}\quad (i=1,2),
\]
where \(C^{-1}\) is rational. These belong to the geometric orbital image.
The calculations give
\[
 e_8\mathcal B_i=\mathcal B_i,\qquad \mathcal B_i^2=6\mathcal B_i,\qquad
 \mathcal B_1\mathcal B_2\mathcal B_1=3\mathcal B_1,\quad \mathcal B_2\mathcal B_1\mathcal B_2=3\mathcal B_2.
\]
Both \(\mathcal B_i\) have rank eight on \(H\), and \(\mathcal B_1+\mathcal B_2\) has rank sixteen.
For \(p_1=\mathcal B_1/6,\ p_2=e_8-p_1\), the off-diagonal elements \(p_1\mathcal B_2p_2\)
and \(p_2\mathcal B_2p_1\) have products \(11p_1/4\) and \(11p_2/4\) in the two
orders. Rescaling one off-diagonal element gives matrix units.
The entire \(e_8\) block has dimension four over \(\Q\) as an algebra.
The element \(\mathcal B_1+\mathcal B_2-6e_8\) is a descended generator of square \(3e_8\).
In particular the connected image of \(e_8\) is the sum of the images of
\(R f_i^*\). On the minus space this identifies the exceptional block
with the part coming from the two genus-three Pryms of \(W_i\).

For completeness, using bases \((1,\vartheta)\), \(1\),
\((1,\sqrt3)\) for the respective fields in \eqref{w:w1eq4}, with
\(\vartheta=-(A_0+1)\) on the first field, the character matrix of
\((F_0,\ldots,F_5)\) is
\begin{equation}
\begin{pmatrix}
 -1&2&-2&2&-2&1\\
 -1&2&2&0&-3&0\\
 -4&-3&4&2&0&1\\
 2&0&1&-4&0&1\\
 2&-1&0&1&-2&0
 \end{pmatrix}.
 \label{w:w1eq5}
\end{equation}
Its first five columns have determinant of absolute value \(363\).
The matrix is obtained on \(Y\) and gives, in particular, the same
normalized order as the faithful action on \(Z\) in \cite[\S19]{TMC}.
The \(H^-\) dimensions in \eqref{w:w1eq4} use the compact \(T\)-cover.
The least positive integers clearing the three projectors in
\(\mathcal D_{\Z}\) are \(11,33,33\); the same integers clear their
respective action matrices on \(\mathscr H\), \(\mathscr H\cap H^-\), and \(\Lambda\).
For example \(33e_8=6F_0+4F_1+5F_2+4F_4+16F_5\).

\section{Two contrasting support theorems at level eleven}\label{w:sec:examples}
\subsection{The least support on the nonsplit curve}

For \(v\in H^-\), its support means the set of the three central factors
of \(\mathcal D_{\Z}\otimes\Q\) on which the projection of \(v\) is nonzero.
The action is faithful and semisimple by \eqref{w:w1eq4}. In the geometric algebra,
the equivalent definition uses the two-sided annihilator of the cyclic
module generated by \(v\). The central factors are the same three; a
one-sided annihilator of \(v\) in \(M_2(\Q)\) is a different object.

For any sum \(a\) of the projectors in \eqref{w:w1eq4}, define \(c=ae^-\).
The connected quotient of \(J=\Jac(Y)\) attached to this support is
\(q_c:J\to Q_c=J/\im(1-c)\). An image of a rational endomorphism means
the image after clearing an integer denominator. It is independent of
the clearing integer. This construction gives a \(K\)-defined abelian
quotient with \(H_1(Q_c,\Z)\) identified with \(c\mathscr H\). Use \(q_6\) for the
quotient corresponding to \(c=e_8e^-\).

\begin{theorem}\label{w:thm:main}
The possible supports of \(w_\gamma^-\), as \(\gamma\) runs through all
integral relative lifts of \(d\), are exactly the four subsets of
\(\{e_{\rm pr},e_2,e_8\}\) that contain \(e_8\). Thus the period coset has
a unique smallest attainable central support. Its quotient \(Q_6\) has
dimension six over \(K\) and \(q_6(\delta)\) has exact order eleven.
It is also the smallest quotient by a central complement of the
anti-invariant part that retains \(\delta\).
\end{theorem}

\begin{proof}
We use the exceptional maps in two directions. The norms detect the
cusp on the exceptional quotient, so every representative must have
an exceptional component. Pullback from one exceptional curve then
gives an integral relative chain in the required coset. Its boundary
is corrected by the full transfer of the base arc. This supplies
one representative whose other two components vanish simultaneously.
Put \(\mathcal W=\Res_{L/K}\Jac(W_1)\), and write
\(N=(f_{1*},f_{2*})\) over \(L\). With $M^t$ denoting incidence from the Borel Jacobian, \cite[Proposition~6.2, \S7 and Corollary~8.3]{TMC} give surjectivity of $N$, $NM^t=0$ and $\im M^t+\im R^t=J(Y_s)$. Thus $NR^t$ is onto. Put $\mathcal W^-=(1-\iota_{\mathcal W})\mathcal W$.
The descended map
\begin{equation}
F_-=(1-\iota_{\mathcal W})NR^t:J\longrightarrow\mathcal W^-
 \label{w:w1eq6}
\end{equation}
has image of dimension six, since \(W_i\) has genus four and its quotient
by the involution has genus one. This is the map $h$ of the proposition on exceptional norms following \cite[Corollary~21.3]{TMC}. By the calculation of \(\mathcal B_i\), it sees
exactly \(e_8H^-\). Over \(L\), put \(c_i=[P_{i0}-P_{i1}]\), where
\(P_{it}\) (also denoted \(C_{i,t}\) below) is the unique parabolic point of \(W_i\) over \(t\). The identities $R^t\delta=5\delta_s$, $f_{i*}\delta_s=6c_i$ and $\iota c_i=-c_i$ give $F_-\delta=(60c_1,60c_2)$ of order eleven.
Consequently the class of \(F_-w_\gamma^-\) in the target torus is \(2F_-\delta\), of exact order eleven, for every lift. Since
\((\ker F_-)^0=\im(1-e_8e^-)\), the map factors through \(q_6\) by an
isogeny and \(q_6(\delta)\) has order \(11\).

To realize just \(e_8\), take any integral relative path \(\eta\) on \(W_1\) from its cusp over \(1\) to its cusp over \(0\). Write \(d_1=P_{10}-P_{11}\) and let \(E_{d_1}\) be its zero-period
lift. On the parabolic divisors \(f_1^*d_1=d_s\), with \(d_s\) the split
full-fibre difference, and \(R d_s=6d\). Both maps preserve the relative
period construction by trace and pullback. As \((1-\iota)d_1=2d_1\), the
chain
\begin{equation}
\gamma_8=R f_1^*(1-\iota_{W_1})\eta-\mathcal T
 \label{w:w1eq7}
\end{equation}
has boundary \((12-11)d=d\). It is anti-invariant. Functoriality and
uniqueness of zero-period lifts show
\[
 w_{\gamma_8}=R f_1^*(1-\iota_{W_1})(\eta-E_{d_1})\in e_8H^- .
\]
This solves the two complementary vanishing conditions with the same integral lift. In terms of Proposition~\ref{w:forced}, the norm makes the exceptional index unavoidable while the displayed lift satisfies the joint equation on its complement. For each of \(e_{\rm pr}\) and \(e_2\), the intersection
of \(\Lambda\) with its minus space is a full lattice in that space.
Adding a nonzero vector in either or both of these lattices realizes
the other three supports.

Finally \(\delta\) lies in the subvariety \(\im(e_8e^-)\) itself.
In fact \(R f_i^*c_i=6\delta\), and \(c_i\) is in the connected minus image
since \((1-\iota)c_i=2c_i\) and \(c_i\) has odd order.
Multiplication by six is invertible on \(\langle\delta\rangle\).
A central quotient omitting \(e_8\) kills this subvariety. Every central
quotient containing \(e_8\) maps onto \(Q_6\) and therefore retains \(\delta\).
\end{proof}

The joint lattice condition behind the theorem is useful independently.
If \(b\) is the sum of the omitted projectors multiplied by \(e^-\), all
these components can vanish simultaneously precisely when
\begin{equation}
b w_\gamma^- \in b\Lambda=2b\mathscr H
 \qquad\Longleftrightarrow\qquad q_b(\delta)=0 .
 \label{w:w1eq8}
\end{equation}
The first equivalence uses the fact that a translation must come from
\(\Lambda\) and \(b\Lambda\) is its actual image. The last follows from
\(b w_\gamma^-=2b w_\gamma\) and the quotient lattice \(b\mathscr H\).
For an isogenous target with a disconnected kernel one uses the image
lattice of the actual map. Equations \eqref{w:w1eq7}--\eqref{w:w1eq8} resolve the joint
integrality issue even though the denominators in \eqref{w:eq:projectors}
are divisible by \(11\). For the fixed-line symbol below, the least
positive integer sending \(e_8w_\gamma^- - w_\gamma^-\) into \(\Lambda\)
is \(33\). The rational projection alone therefore gives a different
affine coset.

\subsection{Complementary gluing groups}
The least denominators of the three central projectors on \(M\) are \(11,33,33\) by the compact matrix computation in Section~\ref{w:sec:mark}. By Proposition~\ref{w:forced} these are the exponents of the three singleton complementary gluing groups. There exist order-eleven cosets without least support in this very lattice, and order-three ones for the latter two cuts. This inference uses the action denominators on the lattice itself. It does not assert that these other cosets come from the prescribed cusp divisor.

The respective complementary groups on this lattice have invariant factors
\[
\begin{array}{c|c|c}
  \text{minus factor} & \dim A_i & G_{\{i\},i^c}\\ \hline
  \text{principal} &4 &(\Z/11)^6\\
  \text{middle ($RR^t=2$)} &3 &(\Z/3)^4\oplus(\Z/33)^2\\
  \text{exceptional}&6 &(\Z/3)^2\oplus(\Z/33)^4 .
\end{array}
\]
Indeed the group is the image of $de_i M$ in $M/dM$, where
$d$ is the projector denominator and $M_i=M\cap e_iH^-$. Send $e_i z$ modulo $M_i$ to
$de_i z$ modulo $dM$. In the chosen translation basis compute the
Smith diagonal $s_j$ of $de_i$. The cyclic orders are
$d/\gcd(d,s_j)$, with trivial factors suppressed and factors arranged
in divisibility order. Since these denominators are squarefree, Gaussian
elimination separately modulo $3$ and $11$ checks each primary rank.
Appendix~\ref{w:sec:verification} describes the two constructions of the matrices; the underlying verification data include rational lifts for nonzero primary intersection points. A second calculation constructs the saturated integer kernels of $de_i$ and $d(1-e_i)$ and presents the defect by the sum of their lattice bases. The two calculations give the same invariant factors; see Appendix~\ref{w:sec:verification}. These are geometric invariant factors
for the torus with lattice $M$.

\begin{corollary}\label{w:cor:integral-comparison}
For the three descended central factors of the nonsplit minus part, the algebra $\mathcal B_{11}$ of Proposition~\ref{c:integralsummand} consists only of the empty and full sets. Thus the least field-defined $11$-integral summand containing any nonzero marked $11$-primary subgroup is the full thirteen-dimensional minus part. The least period support of the distinguished cusp nevertheless has dimension six.
\end{corollary}
\begin{proof}
Every singleton cut has a nonzero $11$-primary complementary gluing group by the calculation above, so its projector does not preserve $M\otimes\Z_{11}$. The complementary projector fails for the same reason. Since there are three factors, these are all proper nonempty sums. By the odd-primary comparison in Section~\ref{e:sec:general}, the translation lattice and actual minus Tate lattice have the same $11$-primary projector-integrality tests. The last assertion is Theorem~\ref{w:thm:main}.
\end{proof}
This comparison does not assert that a particular division point is lost on passing to $Q_6$. It shows that universal primary splitting and preservation of constrained division by the integral-summand argument cannot justify that particular selection. Its smaller dimension comes instead from the marked simultaneous lift and independent order detector.

\subsection{The split curve: two distinct one-factor supports}
On $Y_s$ both exceptional maps pull their marked cusp differences
back to the same divisor $d_s$. Each pullback gives an integral
lift in the corresponding Prym image. For the algebra selecting
their sum this gives one block. For the specified algebra over
$L$ separating the two images the same nonzero class has two
disjoint one-factor supports.
Put $d_i=P_{i0}-P_{i1}$ on $W_i$. Its class $c_i=[d_i]$ has order eleven. For either degree-six map of Section~\ref{w:sec:mark}, we have $f_i^*d_i=d_s$. Let $P_i$ be the minus Prym of $W_i$ and put $B_i=f_i^*P_i$ and $B=B_1+B_2$. The exceptional addition and incidence ranks give a finite intersection and dimension \(6\) for \(B\). The point \(x_s=[d_s]\) belongs to both images, and \(f_{i*}x_s=6c_i\) proves its exact order eleven. The pullbacks of an integral path on either \(W_i\) give two integral lifts of \(d_s\). Their antisymmetrized periods lie in the respective \(B_i\), by functoriality. This works with the actual image lattice, before saturation. In the embedded minus Jacobian the intersection is exactly \(\langle x_s\rangle\): the full Jacobian pullback images already meet in this cyclic group by \cite[Thm.~8.2]{TMC}, and \(c_i\) belongs to \(P_i\) since \(2c_i=(1-\iota)c_i\) and \(c_i\) has odd order. Thus the 11-primary geometric gluing on these two summands is cyclic of order eleven, also on the image lattice by the 2-primary comparison.

For the rational algebra of the projector onto \(B\) along its polarization complement on the minus part, this support is a single central factor. The sum \(B\) descends to \(K\); the two factors are exchanged. The restrictions of \(f_{i*}\) kill the polarization complement by adjointness, so the class survives with order eleven on the connected quotient. This gives a natural split-level least support relative to this two-block algebra (or to \(B\) alone if there is no complement). Over \(L\) one can specify instead the commuting projectors onto \(B_1,B_2\) in their isogeny sum and onto the remaining complement. They are algebraic rational correspondences: invert the addition isogeny in the isogeny category and use the polar complement. In the algebra generated by these projectors the two singleton supports are admissible and disjoint. The empty support fails by the norm detection. Thus one and the same marked split coset gives a triangular example of failure for a specified refinement. These projectors need not be central in a larger orbital algebra. Neither deduction classifies the primitive factors of the full descended split orbital order. The kernel of addition on the two ordered Prym factors is generated by $(c_1,-c_2)$ in their source coordinates; exchanging the factors sends this element to its negative. The common point $\delta_s$ on the split Jacobian is rational. These are consistent statements: the identification by a difference of ordered lifts includes the sign described in Section~\ref{w:sec:general}.

\subsection{A prescribed path and its integral modifications}\label{w:sec:symbols}

The two parabolic fixed lines \(0,\infty\) give a projective involution
fixing both lines, \(x\mapsto-x\). The nonsplit pairs fixed by this
involution are exactly \((0,b)\) for \(1\le b\le5\).
They give one edge at each cusp over \(0\). Since \(J_0\) preserves this
set and exchanges the two vertex sets, they give one edge at each cusp
over \(1\) as well. This defines
\[
 \gamma_{\rm fix}=\sum_{b=1}^5 e_{(0,b)},\qquad
 \iota\gamma_{\rm fix}=-\gamma_{\rm fix}.
\]
The rule uses the fixed lines in the common fibre along \(\beta\).
It is equivariant for simultaneous projective relabelling and for
isotopic transport of the marked interval. Equivalently it is the
antipodal image of the single split-pair edge labelled \(\{0,\infty\}\).

In the integral compact coordinates of Section~\ref{w:sec:mark}, the coordinate indexed
by edge \(10\) of \(z_{\gamma_{\rm fix}}\) is \(-1\). The same coordinate
of \(11e_{\rm pr} w_{\gamma_{\rm fix}}^-\), \(11e_2w_{\gamma_{\rm fix}}^-\)
and \(11e_8w_{\gamma_{\rm fix}}^-\) is respectively
\[
 -4,\qquad 2/3,\qquad 4/3 .
\]
Hence this symbol has full minus support. 

For the unsigned five-edge matchings of the same boundary, the exact census in Appendix~\ref{w:sec:verification} gives 7,421 of full support and 70 with support $\{e_{\rm pr},e_8\}$; none reaches the least support. Thus the least-support theorem depends on allowing integral signed changes of relative lift, not simply a more convenient choice of unsigned edges.

\section{The six-dimensional quotient and its Prym models}\label{w:sec:pryms}
For the marked nonsplit $T$-cover $Y$, the norm map
$F_-$ of \eqref{w:w1eq6} factors through the selected quotient
$q_6$. Its target over $L$ is the product of the two connected
Prym varieties of the involutions on $W_1,W_2$. The two factors
are conjugate over $K$. We compute the degree of the comparison
on the primitive target lattice. Together with the kernel character, this degree controls the
comparison of the $11$-primary torsion. Since the degree is prime
to $3$, the cotangent test at $3$ can be made on the Pryms. The marked models and the
complementary isogenies on the Pryms then give the maps for the
descent in Appendix~\ref{w:sec:descent}.
\subsection{The comparison isogeny}

The homology image of \(F_-\) in the actual Prym lattice of
\(\mathcal W^-\) has Smith entries
\begin{equation}
2,\,2,\,4,\,4,\,4,\,4,\,4,\,4,\,8,\,8,\,8,\,88.
 \label{w:w1eq9}
\end{equation}
Thus the isogeny \(Q_6\to\mathcal W^-\) induced by \eqref{w:w1eq6} has degree
\(2^{26}\cdot 11\). At \(11\), the antipodal isogeny and Borel
splitting in \cite[Proposition 6.2]{TMC} have inverses up to integers
prime to \(11\). The two norms are dual to the addition map of the two
exceptional embeddings, whose kernel is the cyclic sign subgroup
\(\langle(c_1,-c_2)\rangle\) by \cite[Theorem 8.2]{TMC}. This subgroup is
anti-invariant. Since \(1-\iota_{\mathcal W}\) acts on the minus part as
\(2\), the \(11\)-primary kernel of the isogeny in \eqref{w:w1eq9} is the Cartier
dual of this sign subgroup. In particular the \(11\)-part is geometric
of order \(11\), with character \(\bar\chi_{11}\epsilon\), where \(\epsilon\)
is the quadratic character of \(L/K\). The order-eleven part has character $\bar\chi_{11}^6$, since the determinant-sign character is $\bar\chi_{11}^5$; it has no nonzero $K$-rational point. This factor of the isogeny degree coexists with the explicit survival of the cusp in both targets. The Smith computation uses the primitive target lattice in the connected minus subvariety; it is not the Smith computation of the three complementary gluing groups. The certificate and the independent comparison calculation are described in Appendix~\ref{w:sec:verification}.

\subsection{Marked arithmetic models}
Here is a function-field construction using finite algebra over \(L(T)\).
Start with \(C_T:y^2=D_5(x)+2-4T\), where \(D_5(x)=x^5-5x^3+5x\).
The symmetric real multiplication correspondence \(\theta=\alpha\) on
\(\Jac(C_T)\) is
\begin{equation}
y'=y,\qquad x^2+x'^2-\alpha xx'=4-\alpha^2.                 \label{w:w2eq1}
\end{equation}
Indeed \(x=z+z^{-1}\) on the auxiliary curve, and the two images are
\(\zeta_5^{\pm1}z+\zeta_5^{\mp1}z^{-1}\), where
\(\zeta_5+\zeta_5^{-1}=\alpha\). Pushforward of these two branches after
pullback gives \eqref{w:w2eq1}, including the degree-zero normalization at infinity.
On the marked Jacobian the correspondence satisfies
\(\theta^2+\theta-1=0\) \cite[\S\S2--4]{TMC}. In particular
\((\theta-3)(-\theta-4)=[11]\).

One can construct the projective frame algebra by the following finite
operations.
\begin{enumerate}
\item In the three Mumford charts \(\deg u=0,1,2\), use \(u\) monic,
\(\deg v<\deg u\) and \(u\mid v^2-D_5(x)-2+4T\). Impose \((\theta-3)D=0\)
by the push--pull \eqref{w:w2eq1} and Cantor addition. This is the finite étale
rank-two \(\F_{11}\) group scheme \(\Jac(C_T)[(11,\alpha-3)]\).
For example on a chart \(u=x^2+a x+b\) the correspondence eliminates
\(x\) by
\[
 x=\frac{x'^2-b-(4-\alpha^2)}{a+\alpha x'} .
\]
The numerator of \(u(x)\) after this substitution, with \(v(x)\)
substituted for the ordinate, gives the composed divisor. A chart on
which the denominator vanishes uses the normalized finite correspondence,
or addition of a generic divisor followed by subtraction of its image.
\item Take ordered independent pairs \((A,B)\) in this group scheme and
use invariants under \((A,B)\mapsto(kA,kB)\) for \(k\in\F_{11}^{\times}\).
Choose $s_0\in L$ with $s_0^2=-11$, and take the connected component on which
\[
 \sum_{j=1}^{10}\left(\frac{j}{11}\right)e_{11}(A,B)^j=s_0.
\]
The distinguished summand is nondegenerate for the restricted Weil
pairing. The Gauss sum is preserved by simultaneous scalar multiplication
and its square is \(-11\). It distinguishes the two components over \(L\).
The ordered positive generators in the marking act projectively by
\(U=\bigl(\begin{smallmatrix}1&1\\0&1\end{smallmatrix}\bigr)\) and
\(V=\bigl(\begin{smallmatrix}1&0\\6&1\end{smallmatrix}\bigr)\).
They generate \(\PSL_2(\F_{11})\). The Weil determinant gives the
arithmetic group \(\PGL_2(\F_{11})\) over \(K(T)\).
\end{enumerate}
Write \(M_{\rm fr}\) for the resulting field of degree \(660\) over \(L(T)\).
Use the split-pair stabilizer
\[
 H=\langle(1,0;0,3),(0,1;2,0)\rangle,\quad
 H_1=\langle H,(1,1;1,2)\rangle,\quad
 H_2=\langle H,(1,1;1,6)\rangle .
\]
Thus \(H_i\cong A_5\) and \(H_1\cap H_2=H\).
The explicit fields of \(W_i\) and \(Y_s\) are \(M_{\rm fr}^{H_i}\) and \(M_{\rm fr}^H\).
The degree-six projections \(f_i\) are the given field inclusions.
To compute coordinates in any invariant field, take orbit sums of
monomials in the finite coordinate algebra and retain a basis by
linear elimination. These operations also specify the action and
inclusions when a primitive polynomial for the entire frame has
impractical degree. The basis convention is the displayed positive
monodromy marking. The determinant coset exchanges \(H_1,H_2\)
and the two fields.
Changing $s_0$ to $-s_0$ thus interchanges the exceptional covers. For the frame and its descent see \cite[\S\S4.6--4.8 and 12]{TMC}.

The projective involution is induced by
\((T,x,y)\mapsto(1-T,-x,iy)\). Its square and its ambiguity in \(i\)
are simultaneous scalars. It preserves the Gauss-sum component,
commutes with changes of frame, and at \(T=1/2\) acts on the sheets
by \(J_0:x\mapsto2/x\) in this marking. Thus the field of \(E_i\) is
\(M_{\rm fr}^{\langle H_i,\iota\rangle}\). With \(s=4T(1-T)\) and \(w=1-2T\),
the map \(\rho_i:W_i\to E_i\) is \(w^2=1-s\).
The exact function fields use the actual torsion family. They are marked fixed-field presentations, not expanded Weierstrass equations for the $E_i$ and the maps $s$.
The permutations alone would specify only geometric covering data.

The branch partitions of \(s:E_i\to\PP^1\) are
\((11;\,1^3 2^4;\,5^2 1)\). Write \(O_i\) for the unique point
over \(s=0\). Over infinity write \(A_i,B_i,C_i\) for the two
index-five points and the index-one point. Let \(R_i\) be the
reduced divisor of degree three of the unramified points over
\(s=1\), and \(D_i\) the reduced divisor of degree four of the
index-two points. Then
\begin{equation}
\operatorname{div}(1-s)=R_i+2D_i-5A_i-5B_i-C_i .            \label{w:w2eq2}
\end{equation}
The branch divisor of \(\rho_i\) is \(R_i+A_i+B_i+C_i\).
The genus of \(E_i\) is one and that of \(W_i\) is four.
The pointed curve \((E_i,O_i)\) is its Jacobian.
The unique cusps \(C_{i,0},C_{i,1}\) over \(T=0,1\) on \(W_i\)
are \(L\)-rational. Their sum is \(\rho_i^*O_i\), and their
difference has exact order eleven in the Prym. The divisor of
\(T/(T-1)\) is eleven times that difference. A nonzero difference
of two points cannot be principal on the genus-four curve.

\subsection{Polarizations and complementary isogenies}

Let \(P_i=\ker(\rho_{i*})\). This kernel is connected because the
double cover is ramified. Its dimension is three, and $P_i=(1-\iota)\Jac(W_i)$. Thus $\mathcal W^-=\Res_{L/K}P_1$. Write \(\lambda_i\)
for the restriction of the principal polarization of \(\Jac(W_i)\).
The complementary elliptic curve is \(\rho_i^*E_i\), with restricted
polarization \([2]\). Since the pullback is injective and
\(\rho_{i*}\rho_i^*=[2]\), the kernel of \(\lambda_i\) is
\(\rho_i^*E_i[2]\). Thus \(\lambda_i\) has type \((1,1,2)\).
For example, connectedness and injectivity follow from the fact
that a ramified double cover has no nontrivial étale intermediate
cover, together with duality of norm and pullback.

The actual correspondence \(Y_s\) induces
\(n=f_{1*}f_2^*:P_2\to P_1\) and \(m=f_{2*}f_1^*:P_1\to P_2\).
It intertwines the two involutions. The established incidence
identities give \(nm=[3]\), \(mn=[3]\) and degrees \(27\)
\cite[\S\S6--8]{TMC} together with the calculation in Section~\ref{w:sec:mark}. Transposition on the two Jacobians gives
\begin{equation}
n^\vee\lambda_1=\lambda_2m,\qquad
 n^\vee\lambda_1 n=3\lambda_2 .                             \label{w:w2eq3}
\end{equation}
Hence \(\lambda_1\) induces an isomorphism
\(G_m=\ker m\to\ker n^\vee=G_n^D\). The degree-four polarization
acts invertibly on the \(3\)-primary torsion. The two kernels are maximal isotropic in the respective polarized $3$-torsion. The pairing between the complementary kernels must be expressed through a lift, as follows.
Conjugation in \(L/K\) exchanges \(m,n\).
There is an exact sequence
\(0\to G_m\to P_1[3]\xrightarrow{m}G_n\to0\).

\begin{lemma}[Complementary-kernel pairing]\label{w:lem:pairing}
For $u\in G_n$ and $g\in G_m$, choose $t\in P_1[3]$ such that $mt=u$. With compatible Weil-pairing conventions the Cartier pairing is
\[
 \langle u,g\rangle_n=e_3(t,\lambda_1g),
\]
up to simultaneous inversion if the opposite convention is used. It is independent of the choice of $t$ and is perfect.
\end{lemma}
\begin{proof}
The exact sequence $0\to G_m\to P_1[3]\xrightarrow{m}G_n\to0$ dualizes to an inclusion of $G_n^D$ in $P_1^\vee[3]$. Under the prime-to-three polarization $\lambda_1$ this inclusion is the image of $G_m$, by the adjoint identity and equality of orders. The image annihilates the kernel of $m|_{P_1[3]}$ for the perfect Weil pairing. This proves both independence of the lift and perfectness after passing to the quotient. In particular one must not evaluate the internal Prym pairing directly on two elements of $G_m$: that restriction is trivial.
\end{proof}

\section{Arithmetic of the Pryms and complementary kernels}\label{w:sec:arithmetic}
The following reduction data have three uses: they constrain geometric endomorphisms, bound rational torsion, and provide elements of the complementary kernel representations. Each use requires its own argument and the marked arithmetic identification of the covers.
\subsection{Good reduction and Frobenius data}

The marked covers have good reduction away from \(2,5,11\).
Indeed over the integral open \(s\)-line they come from the étale
torsion of the smooth descended genus-two family
\(y^2=v^2x^5-5vx^3+5x+2\), \(v=1-s\). After \(w^2=v\), the
change \(X=wx,\ Y=\sqrt w\,y\) gives the \(T\)-pencil. Its scalar
twist ambiguity disappears on projective torsion and the RM
correspondence becomes \eqref{w:w2eq1}. Both families therefore give the same
marked projective pullback. The correspondence reduces on the
integral open base. At the three missing sections take
regular strict henselian root charts of respective degrees \(11,2,5\).
Their generic tame monodromy is killed on the charts. Purity
and finite étale descent yield smooth compact charts, as in
\cite[Appendix D]{TMC}. Horizontal correspondences use the same
construction. The branch divisors in \eqref{w:w2eq2} have disjoint reductions.
Double-cover normalization and the abelian norm then give the
assertion for \(W_i\) and \(P_i\). This argument applies in residue
characteristic three.

Let \(F_q\) denote \(q\)-power Frobenius. The needed residue fields have
sizes \(9\) and \(31\), at places of \(K\) split in \(L\). At \(31\) the
second column below labels the residue of \(\alpha\). There are two places
of \(L\) above each indicated place of \(K\), with the same polynomial
for the isogenous \(P_1,P_2\).
\begin{equation}
\begin{array}{c|r|rrr|r}
 q&\text{residue of }\alpha&\#W_i(\F_q)&\#W_i(\F_{q^2})&
                 \#W_i(\F_{q^3})&\Tr(F_q\mid E_i)\\ \hline
 9&\text{either root}&15&113&708&-2\\
 31&12&18&942&29862&10\\
 31&18&44&1036&29234&-5
\end{array}                                               \label{w:w2eq5}
\end{equation}
For the invariant elliptic comparison see \cite[Theorem~24.1]{M2}. The elliptic traces in \eqref{w:w2eq5} agree with \cite[\S24.2, pp.~102--103]{M2}.

We compute the genus-four point counts in \eqref{w:w2eq5}.
On an ordinary fibre of \(C_T\) let \(A\) be the total trace and \(B\)
the trace of \(\theta F_q\) on \(H^1\). The trace on the marked RM
factor in \(\Z[\alpha]\) is \(u+v\alpha\), where
\[
 u=(3A+B)/5,\qquad v=(A+2B)/5.
\]
This follows by using the two conjugate traces, since the two
RM factors each have determinant \(q\).
Put
\[
 g(X)=X^{2q}+X^2-\alpha X^{q+1}-(4-\alpha^2).
\]
The affine intersections of \eqref{w:w2eq1} with the Frobenius graph are counted
by the roots of \(g\) together with the rational ordinates. If
\(X=z+z^{-1}\), the condition is
\(z^{q-1}\in\{\zeta_5,\zeta_5^{-1}\}\) or
\(z^{q+1}\in\{\zeta_5,\zeta_5^{-1}\}\).
A common element of the two sets would satisfy \(z^2\in\mu_5\).
Since \(q\equiv\pm1\bmod5\), one of the powers would then be \(1\),
so the sets are disjoint. They exclude \(z=\pm1\) and give \(2q\) distinct roots of \(g\).
Their \(D_5(X)\) values are in \(\F_q\).
At the affine graph points the source projection of \eqref{w:w2eq1} is
unramified, since \(X=\pm2\) is excluded. The two branches at infinity
are also unramified and contribute one intersection each.
Taking the Lefschetz trace gives
\[
 A=-\sum_{X\in\F_q}\chi(D_5(X)+2-4T),\qquad
 B=-\sum_{g(X)=0}\chi(D_5(X)+2-4T) ,
\]
where the last sum ranges in the algebraic closure, and \(\chi\) is
the quadratic character of \(\F_q\) extended by zero.
The histogram for \(B\) was computed both by the two norm conditions
on \(z^5\) and by gcds modulo each \(D_5(X)-k\).

The numbers of fixed cosets of \(A_5\) for projective orders
\(1,2,3,5,6,11\) are \(11,3,2,1,0,0\). Away from a repeated
residual eigenvalue the order is determined by \((u+3v)^2/q\bmod11\).
At a repeated eigenvalue the scalar and nontrivial Jordan cases have eleven and zero fixed letters respectively. They agree modulo eleven. We therefore impose only the fibre count modulo eleven as a necessary condition on elliptic models with the prescribed ramification. Appendix~\ref{ep:counts} gives the enumeration. Counting on the normalization for every surviving model yields the same three counts within each marking, proving \eqref{w:w2eq5} without choosing between the two repeated-root cases.

Subtracting the elliptic traces and applying Newton's identities to
the three traces gives the characteristic polynomials on \(P_i\):
\begin{align*}
 f_9(X)&=X^6+3X^5+13X^4+38X^3+117X^2+243X+729,\\
 f_{31,12}(X)&=X^6-4X^5+17X^4+527X^2-3844X+29791,\\
 f_{31,18}(X)&=X^6+7X^5+43X^4+114X^3+1333X^2+6727X+29791 .
\end{align*}

\subsection{Endomorphisms, fields of moduli and torsion}
\begin{proposition}\label{w:prop:arith}
Both Pryms are absolutely simple and have geometric rational
endomorphism algebra \(\Q\). The quotient $Q_6$ is \(K\)-simple
with \(\End_K^0(Q_6)=\Q(\sqrt3)\).
The torsion of \(P_i(L)\) has order dividing \(88\), with eleven-primary part exactly the marked cusp line.
The torsion of \(Q_6(K)\) has order dividing \(704\), and its
eleven-primary part is the order-eleven cusp subgroup.
\end{proposition}

\begin{proof}
The two degree-six polynomials at \(31\) are irreducible (the certificate checks irreducible reductions at auxiliary primes $5$ or $17$).
Their distinct roots have no root-of-unity ratio.
The check uses \(\operatorname{Res}_X(f(X),f(ZX))\) and cyclotomic
polynomials of degree at most \(30\), the number of ordered
ratios of distinct roots. Thus all powers of Frobenius have
degree six and distinct eigenvalues. Good specialization at
\(31\) bounds the geometric endomorphism algebra by the corresponding
sextic Frobenius field. It proves absolute simplicity, since the
characteristic polynomial stays irreducible on every extension.

At \(9\), \(f_9=(X^2+X+9)(X^4+2X^3+2X^2+18X+81)\).
The cross resultant has no cyclotomic factor. Thus there is no
cross homomorphism between the two factors even after extension.
The elliptic factor is ordinary with endomorphism field
\(\Q(\sqrt{-35})\). Good specialization followed by projection
onto this factor injects any subfield of geometric endomorphisms
of \(P_i\), because it is a unital map from a field.
The sextic field at \((31,\alpha-18)\) has a residue-degree-one
prime at \(43\), where the characteristic polynomial is squarefree
and has roots \(6,41\) modulo \(43\).
The prime \(43\) is inert in \(\Q(\sqrt{-35})\).
It follows that the geometric endomorphism field is \(\Q\).
The two conjugate isogenous factors give
\(\End^0_{\overline K}(Q_6)=M_2(\Q)\).
Conjugation interchanges the two Prym components, with transition
\(mn=[3]\), so its fixed algebra is the centralizer of a nonscalar
matrix with square \(3\), namely \(\Q(\sqrt3)\).

The three point orders are \(1144,26488,38016\).
At the primes above \(3\) the completions of \(L\) are unramified.
For a good abelian variety at an unramified odd prime the reduction
kernel is torsion-free. For example, modulo the prime the
multiplication-by-prime formal series factors through Frobenius.
On the maximal ideal its linear term raises the least valuation by
one and all higher terms have greater valuation. At the other
places prime-to-residue-characteristic torsion injects.
This gives the bound \(88\) for the Pryms; the marked cusp has order eleven, and the bound contains only one factor of eleven. For \(Q_6\) use the
squares of the three orders and refine the eleven-primary part
using its isogeny to the Weil restriction.
The eleven-primary kernel has no nonzero rational point and the cusp survives.
\end{proof}

\begin{corollary}
The unmarked curves \(E_i,W_i\) and the individual Pryms \(P_i\)
have field of moduli \(L\), and are defined over it.
\end{corollary}

\begin{proof}
The geometric endomorphism ring of \(P_i\) is \(\Z\).
If the two conjugate Pryms were isomorphic, the degree-\(27\) map
between them would therefore have degree a sixth power. On the
elliptic factors the mixed map has degree three, by conjugation
and the same composition identity on the invariant Jacobians.
The ordinary elliptic reductions at \(9\) and \((31,\alpha-18)\)
have endomorphism fields \(\Q(\sqrt{-2})\) and \(\Q(\sqrt{-11})\).
Thus each elliptic curve is non-CM. An isomorphism between the
two would make the degree of the mixed map a square.
An isomorphism between the genus-four curves would induce an
isomorphism of their unique simple three-dimensional subvarieties.

An automorphism of \(L/\Q\) nontrivial on \(K\) instead exchanges
the two residue markings at \(31\). The two Prym reductions have
different \(p\)-ranks, respectively two and three, by the
unit-root degrees of their polynomials. The two elliptic reductions
are ordinary with distinct geometric endomorphism fields
\(\Q(\sqrt{-6})\) and \(\Q(\sqrt{-11})\).
The genus-four Jacobians have different \(p\)-ranks as well.
Isomorphism of any conjugate pair is therefore impossible in
each of these cases. Since the models are defined over \(L\), this proves the field-of-moduli assertion.
\end{proof}

\subsection{The Galois representations of the kernels}

\begin{theorem}\label{w:thm:galois}
The image on each of \(G_n,G_m\) is \(\GL_3(\F_3)\).
Their splitting fields \(M_n,M_m\) over \(L\) share the projective
splitting field \(M_0\) of group \(\PSL_3(3)\). They are distinct
quadratic extensions of \(M_0\), with
\(M_nM_m=M_n(\mu_3)=M_m(\mu_3)\).
The local rational kernels at the two places above \(3\), and the
global rational kernels, are zero.
\end{theorem}

\begin{proof}
The polynomial at the place \(\alpha=12\bmod31\) reduces as
\[
 f_{31,12}\equiv(X^3-X+1)(X^3-X^2+1)\pmod 3 .
\]
These distinct irreducible cubics have roots of order \(26\) in
\(\F_{27}^\times\). A three-dimensional kernel submodule has one
of these characteristic polynomials, so the determinant-one group
contains an element of order \(13\).

At a place over \(3\) the reduction is ordinary, since the middle
coefficient of \(f_9\) is a unit. The geometric étale \(3\)-torsion
has Frobenius polynomial \((X+1)(X^2-X-1)\), whose quadratic roots
have order eight. Choose a Frobenius lift trivial on \(\mu_3\),
possible because the base is unramified at three.
The multiplicative piece then has the reciprocal eigenvalues by
polarization. The two irreducible quadratics are distinct, and
the remaining line eigenvalue \(-1\) occurs twice in the whole
\(3\)-torsion. Any stable submodule of dimension three contains
one quadratic constituent and one \(-1\) constituent. It therefore
has an element of order eight and determinant one in its image.

The normalizer of an order-thirteen subgroup of \(\SL_3(3)\) has
order \(39\) by linearizing the action on \(\F_{27}\). An
order-thirteen subgroup is a Sylow subgroup of any subgroup
containing it. Enumerating the divisors of \(5616\) divisible by
\(104\), the Sylow congruence permits only \(1872\) and \(5616\).
The index-three case is impossible. Elementary matrices of order
three generate \(\SL_3(3)\) and are commutators, so an index-three
coset action would give a nontrivial map from this perfect group
to the solvable group \(S_3\). This proves containment of
\(\SL_3(3)\). If \(D=\det G_n\), then conjugate duality gives
\(D^\tau D=\bar\chi_3\) for \(\tau\ne1\) in \(\Gal(L/K)\).
Since \(\bar\chi_3\) is nontrivial over \(L\), \(D\) is nontrivial.
The image is full.

Projective duality with scalar twist gives the common field.
For \(\GL_3(3)\) the determinant gives its unique quadratic
character. The characters \(D,D^\tau\) are distinct and their
product is \(\bar\chi_3\). Thus \(\mu_3\) is disjoint from each
splitting field over \(L\), and twisting the dual representation
gives the displayed compositum. The rational kernel assertion
at \(3\) also follows directly from the point order \(1144\) and
injective torsion reduction at those places.
\end{proof}

\section{The point over \texorpdfstring{$T=1/2$}{T=1/2} and local isolation}\label{w:sec:local}
\subsection{The quotient map and its differential}

At $T=1/2$ the projective automorphism has the nonsplit eigenpair, which is invariant under arithmetic Galois because conjugation changes the linear automorphism by at most a scalar. It supplies a $K$-rational point $P_*\in Y(K)$ fixed by $\iota$. The map $\Phi_6(P)=q_6([P-P_*])$ generates $Q_6$ and satisfies $\Phi_6(\iota P)=-\Phi_6(P)$. The following formula gives its differential space.

A nonzero invariant differential \(\eta_i\) on \((E_i,O_i)\)
gives the three-dimensional minus space of \(W_i\) as
\begin{equation}
\rho_i^*(h\eta_i)/w,\qquad
  h\in H^0\!\left(E_i,\mathcal O(3A_i+3B_i+C_i-D_i)\right).
                                                               \label{w:w2eq7}
\end{equation}
This follows from pole orders in \eqref{w:w2eq2}. At the four index-two
points over \(s=1\) the cover is unramified and \(h\) must vanish.
At the other three points the pulled-back \(\eta_i\) cancels the
simple zero of \(w\). At the points over infinity the allowed
poles have orders \(3,3,1\) on \(E_i\).
The divisor in \eqref{w:w2eq7} has degree three.
Trace along the normalized antipodal correspondence after
pullback by \(f_i\), multiplied by \(2\), gives the
two coordinates of \(q_6^*H^0(Q_6,\Omega^1)\) over \(L\).
They span that six-dimensional space by the established isogeny.

\begin{theorem}\label{w:thm:formal}
At the place of \(K\) above \(3\), the map
\(\Phi_6(P)=q_6([P-P_*])\) is a formal immersion at the
reduction of the point over $T=1/2$, denoted by \(P_*\).
Every other point of \(Y(K_v)\) in its residue disc has
nontorsion image in \(Q_6(K_v)\).
\end{theorem}

\begin{proof}
All covers of the \(T\)-line are unramified at \(T=1/2\).
The nonsplit eigenpair at \(P_*\) has antipodal involution \(J_0\).
Its six associated split pairs are fixed by \(J_0\).
The images in each \(W_i\) are the three fixed points over
\(T=1/2\), with multiplicity two each.
Indeed the centralizer of the involution acts transitively on
the three fixed cosets because the involutions in \(A_5\) form one
conjugacy class. The correspondence is equivariant.
The common local parameter is \(w\).
Since the isogeny \(Q_6\to\Res P_1\) has degree prime to \(3\),
it suffices to show that the sum of evaluations in the parameter
\(w\) at these three points is nonzero on the space \eqref{w:w2eq7} in the
special fibre. The multiplicity two and the factor \(1-\iota\)
are units there.

We give a finite criterion for the possible vanishing.
If the functional vanished on the minus space, it would vanish
on the whole canonical space, since all invariant differentials
vanish at the three branch points. By Serre duality for principal
parts there would be a function on \(W_i\) with principal part
\(1/w\) at each of the three points and no other poles.
Taking its anti-invariant part and multiplying by \(w\) gives a
function \(g\) on \(E_i\) such that
\begin{equation}
\operatorname{div}(g)=D_i-2A_i-2B_i,\qquad
 g=1\ \text{on }R_i .                                         \label{w:w2eq8}
\end{equation}
The four zeros and the pole bounds \(2,2,0\) follow by using
\(w^2=1-s\) at the ramified and unramified points.
With \(\varkappa=1/s\), the divisor of \(d\varkappa/\eta_i\)
is \(4A_i+4B_i+D_i-12O_i\). Thus \eqref{w:w2eq8} requires
\(6(A_i+B_i)=0\) in the elliptic group and \(g\) proportional to
\((d\varkappa/\eta_i)/j\), where
\(\operatorname{div}(j)=6A_i+6B_i-12O_i\).

We test this necessary condition over $\F_9$ using all the pointed models in Appendix~\ref{ep:counts}, without imposing the marked trace filter. Write $\varkappa=K_0/c$, $c\ne0$, and $D$ for differentiation with respect to the invariant differential. The group condition $6(A+B)=0$ and the derivative test there leave $24$ scaled presentations. Nonvanishing on this larger set suffices for the cotangent test. For each, construct $j$ by the same vanishing conditions in $H^0(E,12O)$. Constancy of $DK_0/j$ on the three simple points would imply, for some $\lambda\in\F_9$,
\[
 K_0-c\ \mid\ (DK_0)^2(DK_0-\lambda j)
\]
in the affine coordinate ring. Indeed, the square supplies the double zeros and the common value on the Galois-stable triple belongs to the base field. Multiply the right side by the conjugate of $K_0-c$ under $y\mapsto-y$ and reduce both coefficients in the basis $1,y$ modulo the norm of $K_0-c$. For each of the $24$ presentations and each of the nine scalars at least one remainder is nonzero. This excludes \eqref{w:w2eq8}.

The resulting nonzero cotangent evaluation gives formal immersion
over the good integral model. Choose an integral invariant
differential on \(Q_6\) with unit pullback value at \(P_*\).
On the disc \(w\in3\mathcal O_{K_v}\) the centered logarithm is
a power series with unit linear coefficient and only odd terms,
because \(\Phi_6(\iota P)=-\Phi_6(P)\).
The coefficient of \(w^j\) has valuation at least
\(-\operatorname{ord}_3(j)\), by integrating the integral
pullback differential. For \(j\ge3\) its term has larger valuation
than the linear term at any \(w\ne0\) in the disc.
The log annihilates torsion, proving the asserted restriction.
\end{proof}

\subsection{The rank formula and logarithmic criteria}
For the point sequence in this paragraph only, put $A=P_1(L)$ and $B=P_2(L)$, $c_n=\dim_{\F_3}A/nB$ and $c_m=\dim_{\F_3}B/mA$. The point sequence for the composite $nm=[3]$ is
\[
0\longrightarrow B[n]/m(A[3])\longrightarrow B/mA
\xrightarrow{n}A/3A\longrightarrow A/nB\longrightarrow0.
\]
Both rational kernels vanish by Theorem~\ref{w:thm:galois}; in particular $A[3]=0$. Conjugation exchanges the maps, so $c_n=c_m$. Since $Q_6$ is isogenous over $K$ to $\Res_{L/K}P_1$, this gives
\begin{equation}\label{w:eq:rank}
 \operatorname{rank}Q_6(K)=\operatorname{rank}P_1(L)=2c_n
 \leq 2\dim_{\F_3}\operatorname{Sel}^{n}(P_2/L).
\end{equation}
The complementary-isogeny descent in Appendix~\ref{w:sec:descent} identifies the finite cohomological conditions needed for such a bound. It does not determine the rank; even a positive Selmer dimension would not by itself determine it.

The genus-five invariant quotient and the Borel Jacobian do not solve this problem through the known maps. The antipodal incidence kills the Borel image ($M_{\rm Bor}R^t=0$ for the Borel incidence $M_{\rm Bor}$ on $Y_s$), and the invariant exceptional surface lies in $e_8H^+$ and maps to zero in $Q_6$. Thus existing rank information on those factors does not bound the six-dimensional quotient by these correspondences. There is also a local reason to distinguish the targets. At a smooth fixed point of a nontrivial involution in characteristic different from two the action on the tangent line is $-1$: in a suitable local parameter the quotient map is given by its square. Pullbacks of invariant differentials from the genus-five quotient consequently vanish on this tangent. This applies at the marked half-fibre, including the good reduction at three. In contrast, Theorem~\ref{w:thm:formal} exhibits an anti-invariant cotangent coefficient which is a unit there. This unit coefficient makes $Q_6$ suitable for the residue disc of $P_*$. Moreover, $\End^0_K(Q_6)=\Q(\sqrt3)$ has no nontrivial idempotents, so there is no further proper $K$-isogeny factor of $Q_6$ to substitute in the descent. The action of $\Q(\sqrt3)$ on $Q_6(K)\otimes\Q$ also forces even rank; the stronger identity in \eqref{w:eq:rank} identifies the specific complementary index responsible for the rank. Conjugation permits the two complementary global indices to be computed from one of them.

The arithmetic question is whether the logarithms of the global Mordell--Weil group leave enough equations on the local image of the curve. Let $\ell$ be a rational prime of good reduction that splits in $K$, and write $v_1,v_2$ for the places above it. The two local parameters vary independently on the product of residue discs, whose tangent space has dimension two over $\Q_\ell$. The target Lie spaces together have dimension twelve. A point of $Y(K)$ gives a pair of local points whose images under $\Phi_6$ come from a single element of $Q_6(K)$. A finite reduction sieve and coverage of all surviving discs would still be required for global point exhaustion.

The following logarithmic criterion applies equally to an arbitrary map from a curve to an abelian variety over a number field, with its target and actual global logarithmic span in place of $Q_6$ and $W_\ell$. We state it in the notation of this example, independently of the rank bound. At a collection of good places $v\mid\ell$, put
\[
 V_\ell=\bigoplus_v\operatorname{Lie}(Q_6)(K_v),\qquad
 W_\ell=\operatorname{span}_{\Q_\ell}
 \{(\log_v b)_v:b\in Q_6(K)\} .
\]
Both are viewed over $\Q_\ell$. Logs on all rational points can be defined using a common multiple of the reduction orders. At a product of discs about the rational base point, invariant linear forms annihilating $W_\ell$ yield analytic functions vanishing on all global curve points in the product. Their differentials are the composition of the differential of the normalized curve map with $V_\ell\to V_\ell/W_\ell$. If this composition is injective on the product tangent space, independent annihilating equations can be chosen with invertible derivative over $\Q_\ell$. This gives isolation on a sufficiently small neighbourhood. To obtain uniqueness on the entire integral product disc, it suffices in addition that after scaling and a choice of integral parameters the derivative matrix be invertible modulo $\ell$, with higher terms strictly contracting relative to its linear part. Indeed a displacement from the centre with first nonzero digit at order $k$ gives a nonzero linear term at order $k$ and higher terms of larger valuation. Alternatively one can certify a root bound for the equations. The argument at the place above $3$ in Theorem~\ref{w:thm:formal} is a torsion-image test, not a determination of $W_3^\perp$. Finding some independent rational points only bounds $W_\ell$ from below; it does not certify an annihilator of the entire global group.

In terms of the complementary descent index, $c_n=0$ would suffice for the local isolation theorem to give unconditional isolation in the rational residue disc. The bound $c_n\le2$ would yield at least two independent annihilating invariant differentials at a good degree-one completion; $c_n\le5$ would allow the joint tangent test at two split completions. In either positive-rank situation, a suitable nonvanishing restriction of the actual annihilator and control of the higher terms are still necessary. A certified logarithmic-span bound can be useful even without a sharp numerical rank bound.

\section{Arithmetic implications and limits}\label{e:sec:points}\label{e:sec:outlook}\label{w:sec:tower-comparison}
The arithmetic of the prime level provides a distinct, complementary application. We state the transfer principle independently of the example; it also explains why the complete-fibre torsion and individual nontorsion classes are compatible.
For the incidence identity over number fields and the minus example at eleven see \cite[Proposition~2.1 and Corollary~11.2]{RP11}. Here $Y$ denotes a line cover.
\begin{proposition}\label{e:prop:transfer}
Let $k_0$ be a field of characteristic zero. Suppose a connected marked degree-$(p+1)$ cover $Y\to\mathbb P^1_{k_0}$, for odd prime $p$, has one $p$-cycle and one fixed sheet at each of two rational branch values 0 and 1. Assume the unordered off-diagonal fibre-square cover $Y_s$ is geometrically connected. Write $P_i,Q_i$ for the line branches of widths $p,1$, and $C_i$ for the unique mixed pair branch over $i$. Let $D=[P_0-P_1]$, $d_s$ the difference of the two complete reduced pair fibres, and $M_s$ the flag incidence correspondence. Then
\begin{align*}
 M_sM_s^t&=[p-1],& M_s[C_0-C_1]&=(1-p)D,\\
 M_s[d_s]&=0,& p[d_s]&=0.
\end{align*}
If $D$ is nontorsion, or not divisible by $p$ in $J(Y)(k_0)$, the same holds for $[C_0-C_1]$ in $J(Y_s)(k_0)$. The incidence projector is integral on the $p$-adic Tate module.
\end{proposition}
\begin{proof}
The indicated branches descend by uniqueness of their types. On an ordinary fibre each line belongs to $p$ pairs, and two distinct lines to one pair. The Gram matrix is $(p-1)I+\mathbf 1$, where the all-ones term factors through the base Jacobian and vanishes. At the marked branch the mixed pair limits to $P_i+Q_i$ and each remaining pair branch to $2P_i$. The odd-order inertia cannot interchange the two flag members. The weighted principal relation is $pD+[Q_0-Q_1]=0$. Thus the individual and total incidence formulas follow. All pair branches have width $p$, so the complete reduced difference is killed by $p$. The multiplier $1-p$ is a unit modulo $p$; the nontorsion and nondivisibility statements follow by applying incidence, and $(p-1)^{-1}M_s^tM_s$ is the desired $p$-integral projector. Under the additional hypotheses of \cite[Theorem~10.5]{TMC}, the class $[d_s]$ has exact order $p$.
\end{proof}

If the cyclotomic image modulo sign is full, the remaining pair branches above each marked value form a regular orbit over $k_1=k_0(\zeta_p+\zeta_p^{-1})$. Indeed the moving sheets form a $\F_p$-torsor, and conjugation of tame inertia gives affine multipliers through the cyclotomic character; unordered-pair difference labels are taken modulo sign. For one such branch $R_i$ above each value the orbit sums yield
\[
 \operatorname{Tr}_{k_1/k_0}[R_0-R_1]=[d_s]-[C_0-C_1].
\]
The image under incidence is $(p-1)D$, giving another nontorsion and nondivisibility test. This is an arithmetic trace on a fixed Jacobian, not a norm relation between levels. For higher residue degree a primitive cyclic unipotent has multiple moving orbits, so the prime-field cusp argument cannot be applied by replacing $p$ with $Q$.

We use the following external arithmetic results from \cite[Theorems~3.1--3.4, Corollary~11.2 and \S19.6]{RP11} as hypotheses for the applications below. In the marked minus TTV setting, the genus-three line curve has Jacobian of rank two and torsion-free Mordell--Weil group over $K$. The complementary Prym surface has rank one and trivial $2$-torsion subgroup $\Sha(P/K)[2]$. The independent cusp classes span the Mordell--Weil group rationally, and their index is $8m$ with $m$ odd and $11\nmid m$. These exclusions suffice here without determining $m$. The incidence identity at 11 supplies a nonzero Chabauty annihilator on the genus-21 split curve without computing the full rank of its Jacobian. A degree-two norm sieve, Prym reduction and a quotient Chabauty calculation determine exactly four rational points on that curve at both minus markings. The mixed cusp difference maps to $-10D$ and is nontorsion and not 11-divisible. By contrast its complete-fibre difference has exact order 11. These facts illustrate the simultaneous presence of torsion and free cuspidal directions.

The prime-level Borel arithmetic does not transfer its rank or saturation data to $A$. Both the old pullback and the upper-line incidence images are removed; the upper incidence Gram factors include $110$ and $121$, so the prime-level projector cannot simply be made integral at 11 by division. Reduced lifting, rather than ordinary pullback, supplies the finite module in Section~\ref{e:sec:mark}.

\begin{proposition}\label{e:prop:pointtower}
Assume the prime-level classification of \cite[Theorem~3.2]{RP11} for the marked minus tower, in particular that all four $K$-points lie above $0,1,\infty$, and the marked parabolic action of Appendix~\ref{e:app:arith-input}. At level 121, there are no rational points above smooth base parameters. The parabolic fibre above each of 0 and 1 consists of Galois orbits of sizes $1,10,55$, and there is exactly one $K$-rational point in each such fibre.
\end{proposition}
\begin{proof}
Projection to prime level preserves the base parameter, so \cite[Theorem~3.2]{RP11} excludes smooth parameters. By \cite[Theorem~14.2, \S16 and \S19.2, Table~11]{RP11}, at either parabolic the zero mixed label is fixed, the nonzero mixed labels transform by the inverse cyclotomic character modulo $11$, and the unit gaps modulo sign by the cyclotomic character modulo $121$. Since $K\cap\Q(\zeta_{121})=\Q$, these give orbits of lengths $1$, $10$ and $\varphi(121)/2=55$, accounting for all $66$ branches.
\end{proof}

In any compatible tower with a $k_0$-defined map to a lower level having only boundary rational parameters, smooth-parameter exclusion lifts to the higher level. Boundary decomposition must be determined separately. For the two minus TTV eleven-power towers, \cite[Theorem~14.3 and \S\S19.1--19.5]{RP11} gives exactly four rational line-cover points at every level, four split-pair points at level one and three at each higher level. The width-one branch at infinity persists. The exclusion of rational lifts of the width-five branch uses the diagonal ratio on the limiting curve in \cite[Proposition~19.1 and \S19.5]{RP11}. The new saturation theorem applies to these towers at level $p^3$, but is not needed for that rational-point count. A more general incidence--Chabauty theorem would require control of degree-two equal-parameter effective divisors on the associated line curve, together with Mordell--Weil information, finite reduction tests and local differential conditions. The finite congruence kernels established here do not by themselves supply those inputs. This approach does not require a rank-zero factor.

The joint logarithmic criterion of Section~\ref{w:sec:local} uses the same global coefficient vector at every completion. The positive-rank Borel example from \cite{RP11} illustrates why a useful quotient need not have rank zero. The nonsplit quotient $Q_6$ is a different arithmetic target, not a consequence of the Borel annihilator or the congruence kernels of Part I.

\subsection{Period support at higher levels and arithmetic traces}

The local order and the regular-lattice comparison in Sections~\ref{e:sec:support} and \ref{c:bridge} do not decide whether the projectors preserve $T_{11}A_2$. The marked $x_{\rm mix}$ has exact order $121$ and hence denominator $121$ in that quotient, with the membership and nondivision properties of Theorem~\ref{e:thm:HI-membership}. At level $p^3$ with tame third inertia, Theorem~\ref{e:thm:cubemembership} determines the two augmentation-kernel intersections. Lemmas~\ref{e:lem:individualfactor} and \ref{e:lem:individualboundary} show that the determinant-invariant augmentation ideal annihilates $p^{n-1}x_n$. This does not establish nonvanishing at every level. These are statements about augmentation on the indicated quotients, not about least period support. A higher-level quotient selected by period support would require the primitive projector action on the same saturated lattice and the simultaneous test of Proposition~\ref{w:forced}, followed by the order test of Proposition~\ref{w:retain}.
Finally, compatibility of primary classes under norm maps on varying connected incidence quotients does not by itself produce a norm-compatible system of classes on a fixed abelian variety. A field trace is taken on one fixed variety over an extension of its field of definition; Kummer corestriction uses a fixed Galois representation. The relative transfer and norm identities on varying Jacobians have different sources and targets. To apply the selection principle along a tower one must first identify a diagram whose maps intertwine the projectors on the indicated lattices. For a fixed abelian variety over a number field in a $\Z_p$-extension, a trace-compatible sequence contained in one finitely generated group over a fixed finite extension consists of prime-to-$p$ torsion points \cite[Proposition~22.1]{RP11}. Its image in the $p$-adic completion vanishes. This obstruction does not apply to the varying incidence quotients.

\subsection{Finite-level Hecke algebra versus auxiliary-prime operators}
At a fixed level the normalized double cosets of the finite reduction image give genuine algebraic pull--push correspondences, as do the line--pair and level transfers. For non-arithmetic cofinite triangle lattices, the commensurator dichotomy makes the orientation-preserving commensurator discrete and the defining finite-index subgroup has finite index in it. The ordinary uniformizing double-coset method therefore supplies only finitely many double cosets at a fixed congruence level. It cannot supply the usual infinite family of classical auxiliary-prime Hecke correspondences by that construction.

A modular embedding into a Hilbert modular or quaternionic Shimura variety suggests a different approach; cf. \cite{CV,CW,Darmon}. For an actual arithmetic map $i:X\to S$ and ambient correspondence $T_{\mathfrak l}^S$, a necessary geometric step is to find a one-dimensional component of $(i\times i)^{-1}(T_{\mathfrak l}^S)$ with both projections dominant. The intersection may instead be zero-dimensional. Even if such a component exists, one must establish arithmetic descent and its action on the fixed Jacobian, and then an appropriate Frobenius relation. The algebraic power map of Theorem~\ref{e:thm:local} is not that relation. No auxiliary-prime arithmetic operator with an Eichler--Shimura-type identity is established here. For arithmetic triangle groups the commensurator obstruction need not apply.

\subsection{Requirements for a deformation-theoretic comparison}
The finite descended algebra and its residual boundary character provide a precise congruence setting. The Tate representation of the fixed Jacobian, however, is different from the rank-two projective monodromy of the varying RM system. The rational cusp classes give constant lines in the mod-11 representation, and the dual isogeny gives cyclotomic kernels. The sign construction further gives a specific extension in characteristic 11 and ramification restrictions. This does not establish a rank-two residual representation of type $1\oplus\ch$, a trace-generating arithmetic Hecke algebra or a comparison map from a deformation ring. A meaningful $R=\mathbb T$ formulation would require identifying the actual representation or pseudorepresentation, specifying local and ramification conditions, and constructing a compatible $\mathbb T$-valued representation so that a universal comparison map exists. The classical results in \cite{WW} use these ingredients. No such comparison map is constructed here.

\subsection{Open problems and scope}
An integral congruence between the boundary and quotient actions leaves open whether an individual cusp class is divisible in the augmentation kernel. The action on the saturation defect is given in Proposition~\ref{e:prop:stability}; Theorem~\ref{e:thm:cubemembership} determines the marked intersections at level $p^3$ with tame third inertia. The all-level annihilation statement does not prove nonvanishing beyond the cube. These results do not determine the full rational Mordell--Weil group.
\begin{question} Determine the full defect at level $p^3$ when the third inertia has a $p$-part, using the actual invariant-face liftability condition. Is the lower bound of Section~\ref{e:sec:lowerbound} sharp? When does the complete reduced-fibre class survive beyond the tame cube? At the tame cube, does the ordered-path construction at the square give a simultaneous solution of the splitting criterion in Section~\ref{e:sec:cubesur}? \end{question}
\begin{question} Determine the integral conormal elementary divisors and the full radical filtration in general, and characterize the remaining geometric simultaneous lifting obstruction in Section~\ref{e:sec:gensplit}. A uniform negative result for the geometric order is not supplied by the finite examples. \end{question}
\begin{question} Compute the actual arithmetic Frobenius on the signed extension of Section~\ref{e:sec:arithmetic} at a good finite place. A zero image of the Frobenius eigenspace under $q_\delta$, equivalently a certificate \eqref{e:eq:twocovectors}, proves failure of constrained rational division of $\delta$; a nonzero image only proves solubility of the projected local problem. The rational order-$121$ point discussed above does not answer this question. \end{question}
\begin{question} For the incidence quotients, Proposition~\ref{e:prop:mixedsys} gives a compatible cyclic subgroup of order $p^n$ at level $n$. Construct a compatible relative congruence module for these quotients. The ordinary norm does not descend to the successive quotients $A_n$. A control theorem for congruence ideals would require additional operator and lattice comparisons. \end{question}
\par The exact order of the individual class $x_n$ after both removals and its independence from reduced lifts for $n\ge2$ are studied separately in \cite{CT}. These questions are distinct from the survival of the complete reduced-fibre class and the construction of compatible congruence modules.

At level eleven the incidence map and a sieve contribute to the
point theorem of \cite{RP11} and its higher-level arithmetic applications (Appendix~\ref{e:app:arith-input}). In a different signature one must check the two primitive parabolic hypotheses separately.
Even when a simultaneous logarithmic calculation isolates points in their product residue discs, a global classification requires control of the remaining discs.

A quotient method needs information on the Mordell--Weil group of
its target and a local test.

For the nonsplit $T$-cover, Theorem~\ref{w:thm:formal} isolates
the marked point above $3$ among points of its residue disc whose
image in $Q_6$ is torsion. Equation~\eqref{w:eq:rank} and
Appendix~\ref{w:sec:descent} specify the complementary descent
needed for global rank control. Numerical descent still requires
the marked kernel algebra, the expansion of $\kappa$, and the
mixed pull--push evaluation. The local isolation theorem does not
itself bound the rank. At the split square the open
arithmetic question is the constrained division fibre studied in
Section~\ref{e:sec:arithmetic}, with the projected local test of
Proposition~\ref{e:prop:twocovectors}.

\appendix

\section{Exact integral verification in Part I}\label{e:sec:cert}
The numerical invariants arise from finite integral calculations on the marked compact complex. The proofs specify the decisive identities and their mathematical implications; this appendix describes the data and verification methods. The matrices are formed from the marked permutations, with the integral homology quotient and coefficient conventions specified below. 

The computational data, certificates and verification programs supporting the results of this article may be requested from the author.
\subsection{Relative lift and evaluation}\label{e:app:lift-data}
The relative-lift data contain the fixed marked data \path{level121_certificate.npz}, the eight-cochain obstruction, the evaluation and primal-index witnesses, together with a verifier. The script \path{verify_certificate.py} independently enumerates monomial stabilizers and propagates orbital columns along the two meridians. It checks closure and source relations, the 73 lift identities \eqref{e:eq:lift2}, the eight functional equations and the pairing 22, the cusp annihilation, and the 1331-precision evaluation identities \eqref{e:eq:eval}. The rank computation in \path{reproduce.sh} gives the upper bound for the primal index; the cochains give its lower bound. The separate scripts in \path{scrutiny/} rebuild the graph or orbital model. These checks distinguish the primitive homology quotient from the ambient sheet space.
\subsection{Dual kernels and arithmetic support}\label{e:app:dual-data}
Here are coordinate conventions and one row of the dual calculation. All indices start at zero. In each graph take the minimum spanning tree with edge weights equal to the index plus one, then do the same on the dual graph omitting the primal tree. Order the remaining edges by index. Write $S_0$ for the resulting compact cycle section and $C$ for projection after face elimination, so $CS_0=1$. In the two transfer families the six lower line relations give the rank bound $42+82-6=118$ over $\Q$. Scanning the compact coordinates in increasing order of the remaining edge indices gives $118$ unit pivots at eleven, attaining this bound and proving primitivity there.

Let $I$ be the pivot rows and $K_0$ their complement. Normalize the selected transfer columns to the identity on $I$ and write $B$ for their restriction to $K_0$. Set
\[
 Qz=(Cz)_{K_0}-B(Cz)_I,\qquad S=(S_0)_{*,K_0},\qquad QS=1.
\]
Number the orbits of the reference stabilizer by least target index, separately before and after fusion by $\operatorname{diag}(2,1)$. Transport the reference targets by the meridians. For $J_i=T_i-\epsilon(T_i)1$ on edges use $S^tJ_i^tQ^te_c$ for the dual relations and $QJ_iSe_c$ for the primal ones.

For the descended orbital $63$ of valency $10$, take $c=5$. The free edge is $859$, the transfer correction is $-e_{829}^*$, and face elimination gives
\[
 Q^te_5=e_{702}^*-e_{706}^*-e_{829}^*+e_{859}^*.
\]
This cochain kills faces and transfers modulo $121$. Its transform by $J_{63}^t$ has $44$ nonzero entries. Evaluation on $S$ gives $124$ nonzero coordinates, beginning with
\[
 (5,111),\ (19,120),\ (78,120),\ (82,120),\ (102,120),\ (132,120).
\]
The descended and geometric samples contain $9958$ and $8960$ rows. The row pairs are recorded in the verification data. For the primal sample, permute the $6140$ indices with NumPy \texttt{default\_rng(400)} and take twelve successive blocks of $96$. Order the nonidentity orbitals by placing valencies prime to eleven first, then sorting within each part by valency and index. Use the first six orbitals on each of the first eight blocks and the first fourteen on each remaining block. The choice of samples affects only the upper bounds. For the primal lower bound the functionals are tested on the images of all $6258$ compact cycles under each descended generator.

The dual-kernel calculations use the same marked inputs as the relative-lift calculations. The script \path{dual_kernel.py} and the two dual witness files verify actual compact transposed rows and full-orbital kernel vectors. The two-stage upper/lower-bound argument determines the elementary divisors. \path{cusp_modules.py} checks reduced lifts and their character intersections. The real-and-marked-involutions script verifies the signed permutations and fixed-space ranks. The sign-quotient and signed-Frobenius-target scripts check the signed extension and its precise target, not finite-place Frobenius. In \path{support/}, \path{audit_support.py} verifies the orbital product tensor, anchored determinant-one quotient, and locality identity. A second script reconstructs the same products and anchors independently, and \path{rational_factors.py} verifies the characteristic-zero fields and multiplicities.

The reproduction scripts are run with assertions enabled and use Python, NumPy, SciPy, SymPy and a C++17 compiler as documented in their README files. Finite matrix arithmetic is modulo 11 or 121, and before relevant divisions modulo 1331. For the dot products with canonical residues the bound for $6140$ terms is $6140\cdot120^2$ at precision $121$, and at precision $1331$ the transfer correction is bounded by $1330+118\cdot1330^2$. A panel of width $128$ at precision $121$ needs at most $120+128\cdot120^2$ before reduction. For other integer-valued binary64 products one checks the inner dimension times the two entry bounds against $2^{50}$ before multiplication. These bounds control all partial sums. No floating-point numerical rank estimate is used for a theorem. The anchored projection identities, commutativity, identity and character relations, and all 65 eleventh-power identities can be checked on the integral compact tensor. These checks are distinct from the reconstruction of the tensor from the sheets.

\subsection{General prime-square and tame cube certificates}\label{e:app:general-data}
The uniform conclusions of Sections~\ref{e:sec:genorder}--\ref{c:source-control} follow from theoretical proofs; the finite examples test those proofs and provide additional marked invariants. The prime-square data record the small-prime radical ranks, common invariant-order lifts and geometric dual witnesses for three level-$25$ markings. The prime-cube data record the two cellular reconstructions at level $125$, source Smith data and compact cochains, the divided line generators and incidence-only correction. The two vertex contrasts in the main proof test the actual saturated image. 
\subsection{The individual mixed-cusp class}\label{e:app:mixed-data}
The order calculation uses the closed numerator and three independent cochains on the compact quotient. Two integral checks compare the marked coordinates and the ideal actions. With the zero-based indexing of the matrices, the negative witnesses have values $99$ modulo $121$ and $9$ modulo $11$; the positive membership test reconstructs all $73$ descended relations modulo $11$ from source cycles and faces. The nine columns of height two span $11F_{\rm d}$ by the dual-kernel theorem; appending the new numerator raises their rank to ten. These calculations do not compute arithmetic Frobenius on the division torsor. 

\subsection{Proof of the intersection formulas at level \texorpdfstring{$p^3$}{p cubed}}
The proof of Theorem~\ref{e:thm:cubemembership} uses the integral source presentation, Lemma~\ref{e:lem:affineprofile}, and Theorem~\ref{e:sat:theorem:main} on the divided generators. It requires no numerical reconstruction at level 1331.

In the marked square, coordinates and signs are as in Section~\ref{e:sec:mark} and Appendix~\ref{e:app:mixed-data}; in the cube the symbolic proof uses the boundary profiles of Section~\ref{e:sec:cubesur}. These are distinct from the nonsplit sheet and Prym coordinates of Appendix~\ref{w:sec:verification}.

\subsection{Additional marked arithmetic input}\label{e:app:arith-input}
For the marked towers, \cite[Theorem~14.2 and \S16]{RP11} gives the rational exact mixed branch, cyclotomic action modulo sign on gap labels and inverse cyclotomic action on slope labels. In restricted image one takes orbits under the actual character image. The two minus markings and their conjugacy are described in \cite[\S19.1]{RP11}. Once the branches are identified, Proposition~\ref{e:prop:mixedsys} proves the coefficient-one pushforward. The prime-level point lists used in Section~\ref{e:sec:points} are those of \cite[Theorems~3.1--3.2]{RP11}. The displayed minus line model there is at $(11,\alpha-7)$ and its conjugate at $(11,\alpha-3)$. The limiting CM calculation in \cite[\S\S19.3--19.5]{RP11} enters only the classification above infinity.

\section{Exact verification in Part II}\label{w:sec:verification}
The computations on relative chains, integral homology and the arithmetic covers use the marking of Section~\ref{w:sec:mark}. They have separate scripts for the compact action, the primary gluing groups, the comparison isogeny, Frobenius and repeated-eigenvalue checks, and the local test at the point over $T=1/2$. The two lattice computations share the marked compact input; the cotangent tests share the same exhaustive special-fibre candidates. They are independent calculations of the stated outputs, not independent reconstructions of all the input curves.

\subsection{Compact action and comparison lattices}
The calculation uses the ordered generators, integral edge and face
matrices, primitive compact bases, orbitals and their multiplication,
the projector and norm matrices, and exact support witnesses. The construction
uses the lifted interval and dual tree elimination. An independent calculation constructs
the sheet action from irreducible binary quadratics and obtains orbitals
by simultaneous iteration of the parabolic permutations on ordered pairs.
It lifts both oriented triangles of the sphere, with \(01,1\infty,0\infty\)
seams glued by \(1,V^{-1},U\), respectively. An integral cohomology basis
is obtained by fixing a primal tree and solving the face equations on
a dual tree. Cup product on the two triangles gives the Rosati check.
Evaluation on the compact interval cycles has determinant \(\pm1\).
An independent calculation constructs the projectors using the three coprime
polynomials of \(A_0\), checks the support calculations and the simultaneous lift, and recomputes the comparison Smith entries in the dual integral basis.

For the complementary cuts write $M=(1-\iota)\mathscr H$. In the chosen translation basis $B$ compute $E$ from $BE=e_iB$. With $d$ the least denominator, $dE$ is integral. The image of $dE$ modulo $d$ presents $e_iM/(M\cap V_i)$; its elementary cyclic orders are $d/\gcd(d,s_j)$ from the Smith entries $s_j$. Alternatively take a primitive basis of each integral kernel of $dE$ and $d(1-E)$ and concatenate them. The cokernel of the concatenation is the desired defect, killed by $d$. Here $d=11,33,33$ is squarefree, so the ranks modulo $3$ and $11$ recover all elementary divisors. Both calculations give the table in Section~\ref{w:sec:examples}. The comparison matrix for $F_-$ instead uses primitive target bases of the actual Pryms; its nonzero Smith entries have product $2^{26}\cdot11$. A separate matrix calculation checks the two cusp detectors and the integral lift numerator. These data describe geometric invariant factors; arithmetic characters require the additional descent argument in Section~\ref{w:sec:pryms}.

\subsection{The unsigned matching calculation}
\begin{proposition}\label{w:prop:matching}
Among nonnegative integral edge chains over \(\beta\) with boundary \(d\),
there are \(7421\) with full minus support and \(70\) with support
\(\{e_{\rm pr},e_8\}\). Of the chains stable as edge sets under \(J_0\),
the two counts are \(145\) and \(2\), respectively.
The corresponding connected quotients have dimensions thirteen and ten.
\end{proposition}

\begin{proof}
The boundary condition forces exactly one chosen edge at every vertex
on each side. List one edge from each \(U\)-orbit and keep precisely
the lists whose \(V\)-orbits are distinct. If \(X\) is the resulting
set of five sheets and \(P\) is the compact coordinate map after face
elimination, the test for block \(a\) is
\[
 a(1-\iota)P\!\left(11\sum_{x\in X}e_x-\mathcal T\right)\ne0 .
\]
Equivalently, for the rows \(r\) of
\(a(1-\iota)P\) after clearing denominators, test whether any
\(11\sum_{x\in X}r_x\) differs from \(\sum_x r_x\).
This integer test gives the displayed counts.
The independent calculation uses the same boundary condition
by first choosing a bijection between the two sets of cusps and then
choosing an edge for each matched pair. For example the sheets
\((0,1),(3,2),(4,3),(5,4),(2,5)\) give support \(\{e_{\rm pr},e_8\}\).
\end{proof}

\subsection{Counting on the marked reductions}\label{ep:counts}
Let $E$ be the elliptic quotient with origin $O$ over $s=0$. The passport gives
\[
 (\varkappa)=5A+5B+C-11O,\qquad
 \varkappa=1/s,\qquad w^2=1-1/\varkappa .
\]
The last equation fixes the twist since $w=1-2T$. For $q=9,31$ the determinant class is square modulo eleven. The order-five inertia in the degree-eleven action has two five-cycles and a fixed letter. Its centralizer in the projective special linear group has order five. At $31$ Frobenius centralizes inertia. At $9$ it inverts inertia, so it is an involution in the dihedral normalizer with three fixed letters. Exchanging the two cycles would give at most one. Thus $A,B,C$ are rational in both cases.

Write $y^2=f(x)=x^3+ax^2+Lx+b$. Over $\F_9$ use $a\ne0,L=0,b\ne0$ after translation, or $a=0,L\ne0$ and arbitrary $b$. Over $\F_{31}$ use nonsingular short models up to $(L,b)\mapsto(u^4L,u^6b)$. These lists have $136$ and $66$ equations. For unordered distinct affine $A,B$ set $C=-5(A+B)$ and discard pairs for which $C\in\{O,A,B\}$. This leaves $3692$ and $28085$ pairs. In $H^0(E,11O)$ use the monomials $x^i,x^iy$ of pole order at most eleven. Imposing the zeros $5A+5B+C$ leaves one dimension by the group law. Compute the jets in $x-x(P)$ if $y(P)\ne0$, and in $y$ otherwise. Choose a generator $K_0$ and try $\varkappa=K_0/c$ for every nonzero $c$.

For $D$ dual to $dx/(2y)$ we have $D(u+yv)=2fv'+f'v+2yu'$. Put $U=K_0-c$. The fibre over $s=1$ has four double and three simple points. Hence $(U,DK_0)$ has colength four in the affine ring. Test this by taking the degree of the gcd of the maximal minors of the two-row matrix with columns $U,yU,DK_0,yDK_0$ in the basis $1,y$ over $\F_q[x]$. This computes the length by Smith reduction, including coincidences of abscissae.

For $T\in\F_q\setminus\{0,1,1/2\}$ compare the number of points of $E$ over $\varkappa=1/(4T(1-T))$ modulo eleven with the fixed-letter count in Section~\ref{w:sec:arithmetic}. For $(u+3v)^2/q$ congruent to $0,1,3,5,9$ the counts are respectively $3,2,0,1,1$. When $(u+3v)^2/q\equiv4\pmod{11}$, the scalar and nontrivial Jordan cases fix eleven and zero sheets respectively. Both give residue zero modulo eleven. The coefficient $3$ specifies the prime above eleven even when the residue of $\alpha$ at the counting prime varies. The derivative and fibre tests leave $16$ presentations for each root over $\F_9$ and four per marking over $\F_{31}$.

Count on each normalization over the extensions of degrees one through three. The origin contributes two points. At an affine point with $K_0=m\ne c$ the contribution is $1+\chi(m(m-c))$, including the odd zeros at $m=0$. At $m=c$ a simple zero contributes one and a double zero with leading term $d_2t^2$ contributes $1+\chi(d_2/c)$. All retained models for each marking give the corresponding row of \eqref{w:w2eq5}. For the cotangent test of \eqref{w:w2eq8} we instead use all $136$ equations over $\F_9$ and impose the group and derivative conditions alone.

\section{Complementary-isogeny descent}\label{w:sec:descent}
This appendix records the cohomological description of the descent and the exact local condition at three, which do not depend on computing the characteristic-zero kernel algebra. The additional inputs needed for a numerical Selmer bound are described at the end of this appendix.
\subsection{The global evaluation algebra}
For $V=G_m$ on $W_1$, use an effective divisor $D$ of degree four representing $[D-4C_{1,0}]$. The conditions are
\[
3D\sim12C_{1,0},\quad \rho_{1*}D\sim4O_1,\quad
 f_{2*}f_1^*D\sim24C_{2,0}.
\]
Take classes up to linear equivalence and remove zero. Riemann--Roch supplies effective representatives, and each test is exact in the marked function fields. Thus this specifies the nonzero dual kernel scheme for descent by $n$; the conjugate construction gives the other kernel. It does not supply its arithmetic multiplication table.
The evaluation-algebra formalism is standard in explicit descent (see \cite{BPS,PS}); the true-image and local-injectivity tests here depend on the actual dual kernel. For descent by $n$ put \(U=G_n\) and \(V=G_m\).
Let \(\mathcal A\), \(\mathcal A_0\) and \(\mathcal B\) be the étale
algebras of the nonzero vectors of \(V\), the lines of \(V\), and
the ordered independent pairs in \(V\), respectively.
They are fields of degrees \(26,13,624\) over \(L\), and the marked divisor conditions above specify the nonzero-vector scheme; the other two schemes are obtained from it by taking lines and independent pairs. Let \(p_1,p_2,p_+\) denote the three
maps from the pair scheme to the nonzero vector scheme, given
by first vector, second vector, and sum.
Evaluation against \(V\) using Lemma~\ref{w:lem:pairing} identifies \(U\) with the
linear characters in \(\mu_3^{V\setminus0}\).
In the odd part of this function module, the defining relations are
\(h(x+y)=h(x)h(y)\) for independent pairs. These and oddness imply
the same relation on dependent pairs after setting \(h(0)=1\).

There is an element of \(\Gal(\overline L/L)\) acting trivially on
\(V\) and as inversion on \(\mu_3\), by Theorem~\ref{w:thm:galois}.
It kills the invariants of every quotient of these function
modules. In particular the two maps on \(H^1\) associated to the
inclusion of \(U\) and to the image of the relation map are
injective. Shapiro's lemma and Kummer theory now give the exact
description
\begin{equation}
H^1(L,U)=
 \left\{\xi\in\mathcal A^\times/\mathcal A^{\times3}:
 \Nm_{\mathcal A/\mathcal A_0}\xi=1,\quad
 p_+^*\xi=p_1^*\xi\,p_2^*\xi
           \ \text{in }\mathcal B^\times/\mathcal B^{\times3}\right\}.       \label{w:w2eq6}
\end{equation}
Indeed the odd part is the quadratic norm kernel on cubic classes.
The absence of the global fake kernel here uses the disjointness
proved above. The global argument is not automatically valid at a completion; we prove injectivity above three below.

Away from the exceptional places above $2,3,5,11$, the unramified condition is equivalently valuation divisible by three. Outside this set \(U,V\)
and \(\mu_3\) are unramified. On inertia the inclusion of coefficient
modules is an injection between trivial modules, so it induces
an injection on \(H^1\) there. This proves the supported criterion
in both directions.

The connecting map for \(n\) sends \(a\in P_1(L_v)\) to
\(\sigma\mapsto\sigma b-b\) for \(nb=a\).
It is the multiplication-by-three Kummer cocycle followed by \(m\).
For the local evaluation obtained by base change of the pairing and evaluation algebra in \eqref{w:w2eq6}, one can use functions with divisor $3D_g$, where $D_g$ represents $g\in G_m\subset P_1[3]$.
By Lemma~\ref{w:lem:pairing}, this is the polarized Jacobian $[3]$-pairing on a lift, so the usual divisor and function evaluation on $W_1$ applies. For a moved divisor representing $a$, evaluate a function with divisor $3D_g$ on it. Switching the pairing convention inverts all coordinates.
A rational cusp makes each rational divisor class over the relevant
field representable by a divisor over that field.
At good primes of residue characteristic different from three
the local Kummer image is the unramified group. It has dimension zero at \((31,\alpha-12)\) and one at \((31,\alpha-18)\), at either place of \(L\) in each case. This follows from the kernel
polynomials and the exact sequence on \(3\)-torsion.

\subsection{A smaller norm test for the addition relations}
The ordered-pair algebra in \eqref{w:w2eq6} can be avoided. Let $\mathcal C$ be the field of unordered triples $\{x,y,-x-y\}$ for $x,y$ independent in $V$, and let $\mathcal D$ be its distinguished-vertex field. Their relative degrees over $L$ are $104$ and $312$: the $624=26\cdot24$ ordered pairs are grouped six at a time and the triple has three possible distinguished vertices. The evaluation at the distinguished vertex defines $p:\operatorname{Spec}\mathcal D\to\operatorname{Spec}\mathcal A$, hence a pullback $p^*$ on cubic classes. For an odd cubic class $\xi$, the addition condition is equivalent to
\begin{equation}\label{w:eq:compressed}
 \Nm_{\mathcal D/\mathcal C}(p^*\xi)=1
 \quad\text{in }\mathcal C^\times/\mathcal C^{\times3}.
\end{equation}
Indeed its pullback to the ordered-pair field is the product at $x,y,-x-y$, which is the addition relation by oddness. The ordered-pair field over the triple field is $S_3$-Galois and neither contains $\mu_3$, by the disjointness in Theorem~\ref{w:thm:galois}. Inflation--restriction gives injectivity of restriction on $H^1(\mathcal C,\mu_3)$, even though the degree is divisible by three: $H^1(S_3,\mu_3(\mathcal B))=0$. Thus the pullback condition is equivalent to \eqref{w:eq:compressed}. The geometric relation matrix on the thirteen odd coordinates has rank ten, which is a check of additivity, not a Selmer dimension.

\subsection{Local evaluation and the ordinary Kummer image at three}
Fix $F=L_w$, $w\mid3$, an unramified quadratic extension of $\Q_3$, with integer ring $\mathcal O_F$. Write $U=G_n$, $V=G_m\simeq U^D$. The good abelian schemes are ordinary by the polynomial $f_9$. For the finite-flat $n$-kernel write $0\to C\to G_n\to E\to0$, where $C$ is of multiplicative type and $E$ is \'etale. Thus $E^D$ is the connected subgroup of the dual kernel, whose generic points we denote by $V^0$.

\begin{proposition}\label{w:prop:localdescent}
Evaluation on $V\setminus0$ is injective on $H^1(F,U)$. For a class in $H^1(F,U)$ represented by $\xi$ in the local cubic evaluation algebra, membership in the $n$-Kummer image is equivalent to trivial cubic evaluation on the nonzero points of $V^0$. Every Kummer class evaluates to units on every factor of the evaluation algebra. If $d=\dim_{\F_3}V^0$, the complementary local Kummer dimensions are $2(3-d)$ and $2d$ respectively.
\end{proposition}
\begin{proof}
First consider injectivity. Let $M$ be the odd functions on $V\setminus0$ with values in $\mu_3$. The kernel of the map on $H^1$ is the cokernel of $M^{G_F}\to(M/U)^{G_F}$. On the associated graded of the ordinary filtration inertia acts through the cyclotomic sign on the connected part and trivially on the \'etale part. A Frobenius lift acting trivially on $\mu_3$ has one minus-one line and one irreducible order-eight plane, by the calculation of Theorem~\ref{w:thm:galois}. The kernel of the cyclotomic inertia action is a subgroup of the additive shears $\operatorname{Hom}(V/V^0,V^0)$. In mixed height this two-dimensional space is irreducible under Frobenius, so the shear subgroup is either trivial or the entire group of order nine. In pure height it is trivial. The quotient by shears has a prime-to-three complement by Schur--Zassenhaus; on it the Frobenius of order eight and the tame sign commute.

The Frobenius-fixed odd functions have dimension one: negation preserves the pure-line and pure-plane orbits, while the sixteen mixed vectors give two size-eight orbits exchanged by negation. Linear characters have no Frobenius invariants. Averaging over the order-eight group therefore identifies the possible fixed line in $M/U$ with this odd-function line. For connected height zero or two tame inertia negates it; for height three, or height one without shears, the line itself is invariant. In the remaining height-one case write a vector as $(a,b)$ on the line and plane. A representative of the fixed line is $h(a,b)=a\varepsilon(b)$ for $b\ne0$, extended by zero, where $\varepsilon$ alternates in sign along the order-eight orbit. A nonzero shear $a\mapsto a+\ell(b)$ changes this function by $\ell(b)\varepsilon(b)$ up to sign. This is not linear: a linear form with the same zero set as $\ell$ must be proportional to $\ell$, whereas both signs occur off that zero set. Thus the putative fixed quotient class disappears. This proves that every invariant quotient class lifts to an invariant function. The finite matrix verification checks both possible plane polynomials and every ordinary case. It follows that local evaluation on $H^1(F,U)$ is injective.

For the Kummer image, properness and the flat Kummer sequence identify it with the image of $H^1_{\mathrm{fppf}}(\mathcal O_F,G_n)$, using Lang's theorem and smooth lifting for the abelian schemes (compare \cite{Cesnavicius}). The \'etale modules $E_F$ and $C_F^D$ have no Frobenius invariants. Hence $H^0(\mathcal O_F,E)=H^1(\mathcal O_F,E)=0$ and the integral group comes from $H^1(\mathcal O_F,C)$. Over the unramified splitting extension of degree dividing eight, the quotient of field Kummer classes for $C$ by unit classes is the valuation vector modulo three. Its descended part is $\operatorname{Hom}(C_F^D,\F_3)^{\mathrm{Frob}}=0$, where the valuation codomain is untwisted. Prime-to-three descent is exact, so $H^1(\mathcal O_F,C)=H^1(F,C_F)$. As $E_F(F)=0$, the Kummer image is exactly the kernel of $H^1(F,U)\to H^1(F,E_F)$.

Evaluation on the nonzero points of $E^D$ detects this projection. Indeed the \'etale module splits over an extension of degree dividing eight; adjoining $\mu_3$ is still of prime-to-three degree. Over that field character evaluation on a basis separates the classes, and restriction--corestriction is injective. This proves the cubic triviality test on $V^0$. Since the original class comes from $H^1(\mathcal O_F,C)$, evaluation extends over the integers of each point field through its image in $C^D$ and gives unit classes, including on ramified factors. Finally the multiplicative kernel of height $3-d$ gives $2(3-d)$ dimensions by the local unit computation (equivalently by the local Euler characteristic with vanishing dual invariants). The complementary point sequence and the absence of rational $3$-torsion give total dimension $3[F:\Q_3]=6$, so the second dimension is $2d$.
\end{proof}

Consequently the global cubic valuation support can be restricted to primes above $2,5,11$. The conditions at three are still necessary: unit classes there need not be cubes. The actual connected heights at the two places and the local images at $2,5,11$ have not been computed. Conjugation exchanges the complementary indices at the conjugate places; it does not imply their equality at a fixed place. For the global Selmer computation one first imposes the global image condition in (C.1) and then localizes; the proposition does not claim a global-style addition test describes every arbitrary local cubic class.

\subsection{Inputs required for numerical descent}
To identify the marked degree-$26$ kernel algebra in characteristic zero, one needs explicit multiplication and evaluation in the marked fields. First expand $\kappa=1/[4T(1-T)]$ in the marked Weierstrass basis $1,X,\ldots,X^5,Y,XY,\ldots,X^4Y$ of $L_{E_1}(11O_1)$. Pole orders alone do not determine the coefficients. Using a common exact representation and a local parameter $t$ at $O_1$, compare Laurent coefficients from $t^{-11}$ through $t^0$, equivalently $t^{11}f\bmod t^{12}$. This map is injective since a function in its kernel is regular everywhere and vanishes at $O_1$. Second, the third divisor condition requires evaluating $f_{2*}f_1^*$ on the normalized correspondence $Y_s$ with the correct multiplicities and checking invariance under linear equivalence. An unmarked residue algebra at $31$ cannot replace these steps. Even the smaller norm test \eqref{w:eq:compressed} requires compatible arithmetic evaluation maps between the two fields, beyond their degrees. No numerical Selmer or Mordell--Weil bound is claimed here.

\subsection*{Acknowledgments and statement on AI use}
The author organized the year-long program \href{https://sites.google.com/view/bms2021/home}{\emph{Triangle Groups, Belyi Uniformization, and Modularity}} at Bhaskaracharya Pratishthana, Pune, in 2021--22. The lectures and discussions helped shape the questions pursued here. The author thanks the participants for discussions. ChatGPT assisted with checking mathematical arguments, developing computational checks and editing the exposition. The author takes responsibility for the mathematical claims, computations and presentation.

\end{document}